\documentclass[11pt,a4paper,reqno,oneside]{amsart}

\usepackage[T1]{fontenc}
\usepackage{amssymb,mathtools,mathpazo,microtype,booktabs}
\usepackage[hmargin=26mm,vmargin=22mm,headheight=14pt,headsep=7mm]{geometry}
\usepackage[
linktocpage=true,colorlinks,citecolor=magenta,linkcolor=blue,urlcolor=magenta]{hyperref}

\hypersetup{
  pdftitle={A uniqueness theorem for a mean field equation on the two-sphere},
  pdfauthor={Zhijie Chen, Changfeng Gui, Amir Moradifam, Shihong Zhang}
}

\allowdisplaybreaks[3]
\numberwithin{equation}{section}

\newtheorem{theorem}{Theorem}[section]
\newtheorem{lemma}[theorem]{Lemma}
\newtheorem{prop}[theorem]{Proposition}
\newtheorem{cor}[theorem]{Corollary}
\theoremstyle{remark}
\newtheorem{remark}[theorem]{Remark}

\newcommand{\sph}{\mathbb S^2}
\newcommand{\dd}{\mathrm{d}}
\newcommand{\II}{\mathrm{II}}

\DeclareMathOperator{\Ric}{Ric}

\DeclareMathOperator{\arsinh}{arsinh}
\newcommand{\op}{\mathcal L}

\newcommand{\arxiv}[1]{\href{https://arxiv.org/abs/#1}{arXiv:#1}}
\newcommand{\doi}[1]{\href{https://doi.org/#1}{doi:#1}}

\title[The mean field equation and rigidity of stable CMC spheres]
{Uniqueness for the mean field equation on $\sph$ and rigidity of stable CMC spheres }

\author{Zhijie Chen}
\address{Department of Mathematical Sciences, Yau Mathematical Sciences Center,
Tsinghua University, Beijing, 100084, China }
\email{zjchen2016@tsinghua.edu.cn}

\author{Changfeng Gui}
\address{Department of Mathematics, University of Macau, Taipa, Macau}
\email{changfenggui@um.edu.mo}

\author{Amir Moradifam}
\address{Department of Mathematics, University of California, Riverside, California, USA}
\email{amirm@ucr.edu}

\author{Shihong Zhang}
\address{Yau Mathematical Sciences Center,
Tsinghua University, Beijing, 100084, China}
\email{shihong-zhang@tsinghua.edu.cn}

\date{}



\begin{document}

\begin{abstract}
We prove that every smooth solution of the mean field equation
$\Delta u+6(e^u-1)=0$ on $\sph$ is identically zero.
As a consequence, we show that any stable CMC sphere  in a Riemannian
three-manifold $(M^3,g)$ with nonnegative scalar curvature  and vanishing Hawking mass  is totally umbilic and isometric to a round sphere.
\end{abstract}

\maketitle

\section{Introduction}

Let $g_0$ be  the standard metric on $\sph$, with area element
$\dd A_{g_0}$ and normalized area measure
$\dd\omega_{g_0}=(4\pi)^{-1}\,\dd A_{g_0}$.
On $\sph$, we write $\nabla$, $\operatorname{div}$, and
$\Delta=\operatorname{div}\nabla$ for the corresponding differential
operators with respect to $g_0$.
For $\alpha>0$, consider the mean field equation
\begin{equation}\label{pde-alpha}
 \frac{\alpha}{2}\Delta u+e^u-1=0\quad\text{on }\sph.
\end{equation}
The associated functional
\[
 J_\alpha(u)=\frac{\alpha}{4}\int_{\sph}|\nabla u|^2\,\dd\omega_{g_0}
 +\int_{\sph}u\,\dd\omega_{g_0}
 -\log\int_{\sph}e^u\,\dd\omega_{g_0},
 \qquad u\in H^1(\sph),
\]
is invariant under the addition of constants. Its Euler--Lagrange
equation reduces to \eqref{pde-alpha} upon normalizing
$\int_{\sph}e^u\,\dd\omega_{g_0}=1$.
By integration and the Kazdan--Warner identity
\cite{KazdanWarner1974,sstw}, every solution of \eqref{pde-alpha}
with $\alpha\ne1$ satisfies
\begin{equation}\label{center}
 \int_{\sph}e^u\,\dd\omega_{g_0}=1,\qquad
 \int_{\sph}\xi e^u\,\dd\omega_{g_0}=0,
\end{equation}
where $\xi$ denotes the position vector on $\sph\subset\mathbb R^3$. There are many beautiful results concerning the uniqueness and non-uniqueness of solutions to \eqref{pde-alpha}, which naturally divides into the following two cases.

\textbf{$\alpha\geq 1/2$:} For $\alpha>1$, C.-S.~Lin \cite{LinOnsager} proved that $u\equiv0$ is the only solution of \eqref{pde-alpha}. When $\alpha=1$, equation \eqref{pde-alpha} is equivalent to the conformal metric $e^u g_0$ having Gaussian curvature $1$. In this case, all solutions are generated by conformal automorphisms $\varphi$ of $\sph$, i.e., $e^u g_0=\varphi^*g_0$. For $1/2\le\alpha<1$, uniqueness for axially symmetric solutions was proved independently by the second author and J.~Wei \cite{GuiWei} and by Lin \cite{LinOnsager}. In the general case, Ghoussoub and Lin \cite{GhoussoubLin} proved uniqueness for $2/3\le\alpha<1$ without any symmetry assumption. Using the sphere covering inequality, the second and third authors \cite{GuiMoradifam} established uniqueness throughout the range $1/2\le\alpha<1$. This confirmed the conjecture of Chang and Yang \cite{ChangYang1987,ChangYang1988} that $J_\alpha(u)\ge0$ for $\alpha\ge1/2$ whenever $\int_{\sph}\xi e^u\,\dd\omega_{g_0}=0$.

\textbf{$0<\alpha< 1/2$:} In this range, uniqueness fails in general. Lin \cite{LinDegree} constructed nonconstant axially symmetric solutions to \eqref{pde-alpha} for $1/3<\alpha<1/2$, while Dolbeault, Esteban, and Tarantello \cite{DET} obtained similar solutions for $0<\alpha<1/3$. Thus, the only value in $(0,1/2)$ for which uniqueness can hold is $\alpha=1/3$. At this value, \eqref{pde-alpha} becomes
\begin{equation}\label{pde}
 \Delta u+6(e^u-1)=0\quad\text{on }\sph.
\end{equation}
The question of uniqueness or non-uniqueness for \eqref{pde} is nontrivial, since the kernel of the linearized operator $\Delta+6$ at $u=0$ consists of the spherical harmonics of degree two.
This equation is closely related to the rigidity problem for stable constant mean curvature (CMC) spheres with vanishing Hawking mass \cite{sun} (see Section~\ref{Sec 1.1} for further discussion). Our main result confirms uniqueness for $\alpha=1/3$.
\begin{theorem}\label{analytic}
Every smooth solution of \eqref{pde} is identically zero.
\end{theorem}

Here, we collect some recent results on \eqref{pde}.
Sun \cite[Lemma~10]{sun} proved local uniqueness for \eqref{pde} near the trivial
solution. Shi, Sun, Tian, and Wei \cite{sstw} established uniqueness
for axially symmetric solutions and for even solutions of \eqref{pde},
as well as under the upper bound $e^u\leq 2$. In joint work with
Hang and Wang, the second and third authors
\cite[Theorems~1.1 and 1.2]{ghmw} obtained uniqueness when $u$ has
an umbilical critical point or when every great circle divides
$(\sph,e^u g_0)$ into two regions of equal area. X.~Chen and the fourth author \cite{ChenZhang} established a uniqueness criterion near $\alpha=1/3$.   More recently,
the second and third authors \cite[Theorem~1.5]{gm} proved uniqueness
when the normal derivative of $u$ vanishes somewhere on each great circle.

\subsection{Geometric consequences}\label{Sec 1.1}

Let $\Sigma$ be a smooth two-sided immersed sphere in a Riemannian
three-manifold $(M^3,g)$. Write $g_\Sigma$ for the metric induced by $g$ on $\Sigma$,
$\dd A_{g_\Sigma}$ for its area element, and
$|\Sigma|=\int_\Sigma \dd A_{g_\Sigma}$ for the area of $\Sigma$.
We denote the gradient and Laplacian of $g_\Sigma$ by
$\nabla_\Sigma$ and $\Delta_\Sigma$.
Let $\nu$ be a unit normal along $\Sigma$. Whenever $\Sigma$ is
considered as the boundary of a region $\Omega$, we take $\nu$
to be the outward unit normal to $\Omega$.
Let $\II(V,W)=\langle\nabla^M_V\nu,W\rangle$ be the second fundamental form,
$H=\operatorname{tr}_{g_\Sigma}\II$ the mean curvature, and
$\II^\circ=\II-\tfrac12 H g_\Sigma$ the trace-free part of $\II$.
The Hawking mass of $\Sigma$ is
\[
 m_H(\Sigma)=\left(\frac{|\Sigma|}{16\pi}\right)^{1/2}
 \left(1-\frac{1}{16\pi}\int_\Sigma H^2\,\dd A_{g_\Sigma}\right).
\]
Recall that a CMC sphere is stable under
volume-preserving variations if
\begin{equation}\label{stable}
 \mathcal Q(f):=\int_\Sigma\big\{|\nabla_\Sigma f|^2-
 (|\II|^2+\Ric_g(\nu,\nu))f^2\big\}\,\dd A_{g_\Sigma}\ge0
\end{equation}
for all smooth real functions $f$ satisfying
$\int_\Sigma f\,\dd A_{g_\Sigma}=0$.
Throughout this paper, stability of a CMC sphere is understood in this sense.

Christodoulou and Yau \cite{cy} proved that any stable CMC sphere $\Sigma$ in a
three-manifold $(M^3,g)$ with $R_g\geq 0$ has nonnegative Hawking mass
$m_H(\Sigma)$. A natural question is whether $\Sigma$ must be a round sphere when
equality holds. Theorem~\ref{analytic} answers this question under the
weaker assumption that $R_g$ is nonnegative along $\Sigma$.

\begin{cor}\label{geom}
Let $\Sigma$ be a stable CMC sphere in $(M^3,g)$. Suppose that the
scalar curvature $R_g$ is nonnegative along $\Sigma$ and $m_H(\Sigma)=0$.
Then $\Sigma$ is totally umbilic and isometric to a round sphere of
radius $\sqrt{|\Sigma|/(4\pi)}$.
\end{cor}

For a related geometric criterion involving the sign of
$\Ric_g(\nu,\nu)$, see Pe\~nuela Diaz \cite[Theorem~2.4]{pd}.

Motivated by Bartnik's discussion of rigidity
\cite[pp.~234--235]{bartnik}, we next consider the case in which
$\Sigma$ bounds a compact region $\Omega$ with $R_g\ge0$ in $\Omega$
and $H>0$ on $\Sigma$. In complete three-manifolds of nonnegative
scalar curvature, Sun \cite[Theorem~1]{sun} proved that $\Omega$ is isometric
to a Euclidean ball when
$\Sigma$ is nearly round. Shi, Sun, Tian, and Wei \cite{sstw}
established the same conclusion when $\Sigma$ has even
symmetry. Combining Corollary~\ref{geom} with the equality
case of the Shi--Tam inequality \cite[Theorem~1]{st},
we obtain the following corollary without either of these
additional assumptions.

\begin{cor}\label{ball}
Let $\Sigma$ be as in Corollary~\ref{geom}. If $\Sigma$ is the entire
boundary of a smooth compact connected region $\Omega$ with
$R_g\ge0$ in $\Omega$ and $H>0$ on $\Sigma$, then $\Omega$
is isometric to the closed Euclidean ball of radius
$\sqrt{|\Sigma|/(4\pi)}$.
\end{cor}

In 2018, Sun \cite[Proposition~9 and (3-15)--(3-19)]{sun} observed
that this rigidity problem can be reduced to the uniqueness of
solutions of \eqref{pde}. Sun assumed that $M$ is complete and
$R_g\ge0$ throughout $M$. As we show in Lemma~\ref{reduction}, the
same reduction applies under the hypotheses of Corollary~\ref{geom}.
After normalizing $|\Sigma|=4\pi$, one can choose conformal coordinates
in which $g_\Sigma=e^u g_0$ and $u$ satisfies \eqref{pde}.

The geometric stability inequality \eqref{stable} provides additional
information about the solution arising from $\Sigma$.
We call a smooth solution $u$ of \eqref{pde} \emph{stable} if, for
every smooth real-valued function $f$ on $\sph$,
\begin{equation}\label{constraint}
 \int_{\sph}|\nabla f|^2\,\dd\omega_{g_0}
 \geq 2\int_{\sph}f^2\,\dd\omega_{g_0}
 \quad\text{whenever}\quad
 \int_{\sph}fe^u\,\dd\omega_{g_0}=0.
\end{equation}
In the conformal coordinates above, \eqref{stable} reduces to
\eqref{constraint}, so the solution arising from $\Sigma$ is stable.

\subsection{Outline of the proof}

Let $u$ be a smooth solution of \eqref{pde}. In
Section~\ref{estimate}, we apply the maximum principle to
\[
 \Phi=(\Delta+10)e^{-u/2}
\]
and show that $e^u\ge1/20$ implies $\max_{\sph}\Phi<32$.
On the other hand, the weighted integral estimate in
Section~\ref{divergence} implies that $\max_{\sph}\Phi>32$
for every nonconstant solution. Thus it suffices to prove that
$\min_{\sph}e^u>1/20$.

For stable solutions this lower bound has a simple proof. Set
\[
 w=u-\int_{\sph}u\,\dd\omega_{g_0},\qquad
 s=\int_{\sph}we^u\,\dd\omega_{g_0}.
\]
Testing \eqref{constraint} with
$f=w-s=u-\int_{\sph}ue^u\,\dd\omega_{g_0}$ and using \eqref{pde},
we obtain
\[
 2\int_{\sph}w^2\,\dd\omega_{g_0}+2s^2
 \le\int_{\sph}|\nabla w|^2\,\dd\omega_{g_0}=6s.
\]
Combining this estimate with the elementary inequality \eqref{scalar},
we obtain $\int_{\sph}e^w\,\dd\omega_{g_0}<88/25$. The Green
representation formula then yields $\min_{\sph}e^u>1/20$
(see Lemma~\ref{lower}). Thus the estimates in Sections~\ref{estimate}
and~\ref{divergence} already suffice for the geometric applications.
We give the details in Appendix~\ref{geometry}.

It remains to establish the same lower bound without the stability
assumption. For this purpose, let $v=e^{-u/2}$ and suppose that
$\max_{\sph}v\ge\sqrt{20}$. In Section~\ref{sec:comparison}, we
derive a representation formula for the trace-free Hessian of $v$
and prove a comparison principle for its circular means.
In Section~\ref{sec:mean}, we estimate the average of $\log v$
in two ways. The Green representation formula at a maximum point
of $v$ gives a lower bound. The comparison principle gives an
upper bound in terms of the value of $v$ at any local minimum.
Comparing the two bounds, we find that $v<0.285$ at every local
minimum.

In Section~\ref{sec:cap}, we show that the basin of attraction
of each such minimum under the flow of $-\nabla\log v$ contains
more than one third of the total mass of $e^u\,\dd\omega_{g_0}$.
Hence there are at most two local minima. We also estimate
$|\nabla v|$ in each basin. In Section~\ref{sec:total-mass},
we use this estimate on $\{v<13/10\}$ and the convexity of
$t\mapsto e^{-2t}$ on the remaining part of the sphere to obtain
$\int_{\sph}e^u\,\dd\omega_{g_0}<1$, contradicting the integral of \eqref{pde}.

\section{A pointwise estimate}\label{estimate}
The construction of divergence identities with proper tensors has a long history in geometric analysis,
going back to the work of Obata \cite{Obata1971} and
Jerison and Lee \cite{JerisonLee1988}.
For a systematic approach to the construction of such
identities using invariant tensors, see
\cite{MaWu2024,MaOuWu2024}.

Let $u$ solve \eqref{pde}. In this section and the next, all
norms, traces and contractions are taken with respect to $g_0$.
We use $g_0$ to identify vectors and covectors, write $T^\circ$
for the symmetric trace-free part of a tensor $T$, and use $\langle \cdot, \cdot\rangle$
to denote full tensor contraction. Set
\begin{equation}\label{h-Phi}
 h=\big(\nabla^2u-\tfrac12\,\dd u\otimes \dd u\big)^\circ,\qquad
 \Phi=e^{-u/2}\left(7+3e^u+\tfrac14|\nabla u|^2\right).
\end{equation}
The weighted trace-free Hessian $h=-2e^{u/2}(\nabla^2 e^{-u/2})^\circ$
is twice the Schwarzian tensor of Osgood and Stowe
\cite{OsgoodStowe1992} for the conformal change $g_0\mapsto e^u g_0$.
The same tensor appears in the work of Dolbeault, Esteban and
Jankowiak on the Onofri inequality \cite{DEJ2015,dej}.

To construct $\Phi$, roughly speaking, we would like $\Phi$ to serve as the trace of $h$, finally we  choose $\Phi=(\Delta+10) e^{-u/2}$. The constant $10$ is chosen to cancel the gradient term in \eqref{lap-Phi}; replacing $10$ by a general constant $c$ would leave an extra term $\tfrac14(c-10)|\nabla u|^2$ in $e^{u/2}\Delta\Phi$. For a related auxiliary function, see Wang \cite[Section~2]{Wang2022}.

\begin{lemma}\label{positive}
At every maximum point of $\Phi$ we have $\nabla u=0$ and $u\le0$.
In particular, if $e^u\ge1/20$ on $\sph$, then $\max_{\sph}\Phi<32$.
\end{lemma}

\begin{proof}
The Ricci identity on $(\sph,g_0)$ and $\Ric_{g_0}=g_0$ give
\[
 \operatorname{div}\big((\nabla^2u)^\circ\big)
 =\tfrac12\nabla\Delta u+\nabla u,\qquad
 \operatorname{div}\big((\dd u\otimes\dd u)^\circ\big)
 =(\Delta u)\nabla u.
\]
 It follows from \eqref{pde} that
\begin{equation}\label{divh}
 \operatorname{div}h
 =\tfrac12\nabla\Delta u+\nabla u-\tfrac12(\Delta u)\nabla u
 =-2\nabla u.
\end{equation}
Differentiating $\Phi$ and substituting $\Delta u=6(1-e^u)$ gives
\begin{align}
 e^{u/2}\nabla\Phi
 &=\tfrac12\nabla^2u(\nabla u)
   +\big(-\tfrac72+\tfrac32e^u-\tfrac18|\nabla u|^2\big)\nabla u\notag\\
 &=\tfrac12 h(\nabla u)-2\nabla u,\label{grad-Phi}
\end{align}
where $h(\nabla u)$ denotes contraction in one index. Multiplying
by $e^{-u/2}$ and taking the divergence gives
\begin{align}
 e^{u/2}\Delta\Phi
 &=\tfrac12\langle\operatorname{div}h,\nabla u\rangle+|\nabla u|^2
   +\tfrac12 \big\langle h,\nabla^2u-\tfrac12\,\dd u\otimes\dd u\big\rangle
   -2\Delta u\notag\\
 &=\tfrac12|h|^2+12(e^u-1).\label{lap-Phi}
\end{align}
The first two terms cancel by \eqref{divh}, and $h$ is trace-free.
At a maximum point of $\Phi$, if $\nabla u\ne0$, then
$h(\nabla u)=4\nabla u$. Since $h$ is trace-free, its eigenvalues
are $4$ and $-4$. Hence $e^{u/2}\Delta\Phi=4+12e^u>0$, a
contradiction. Thus $\nabla u=0$ and $e^u\le1$ at this point.

If $e^u\ge1/20$, then $-\log 20\le u\le0$ at such a point.
The function $7e^{-t/2}+3e^{t/2}$ is decreasing for $t\le0$, so
\[
 \max_{\sph}\Phi\le7\sqrt{20}+\frac3{\sqrt{20}}
 =\frac{143}{\sqrt{20}}<32.\qedhere
\]
\end{proof}

The following lower bound, proved in
Sections~\ref{sec:comparison}--\ref{sec:total-mass}, will allow us
to apply Lemma~\ref{positive} to every smooth solution.

\begin{prop}\label{general-lower}
Let $u$ be a smooth solution of \eqref{pde}. Then
$\min_{\sph}e^u>1/20$.
\end{prop}

\section{The weighted integral estimate}\label{divergence}

For symmetric trace-free tensors $S,T$, write
\[
 S\ast T=(S\otimes T)^\circ.
\]
Recall from \eqref{h-Phi} that
\[
 h=(\nabla^2u)^\circ-\tfrac12(\dd u\ast\dd u),
 \qquad
 \Phi=e^{-u/2}\left(7+3e^u+\tfrac14|\nabla u|^2\right).
\]
By \eqref{divh} and the definition of $h$,
\[
 \operatorname{div}\big(e^{-u/2}h(\nabla u)\big)
 =e^{-u/2}\big(|h|^2-2|\nabla u|^2\big).
\]
The negative gradient term prevents us from concluding that $h$
vanishes by integration. We therefore pass to the symmetric
trace-free derivative $J=(\nabla h)^\circ$ and establish the
following integral estimate.

\begin{theorem}\label{tensor}
Every smooth solution of \eqref{pde} satisfies
\begin{equation}\label{integral-estimate}
\begin{aligned}
 \int_{\sph}(\Phi^2-32^2)
 \left(7\big|J-\dd u\ast h\big|^2+37|J|^2\right)
 \,\dd\omega_{g_0}\ge\frac{13}{2}
 \int_{\sph}e^{-u}|J|^2\,\dd\omega_{g_0}.
\end{aligned}
\end{equation}
\end{theorem}

We first deduce the following consequence of the integral estimate.

\begin{prop}\label{key}
Every nonconstant solution of \eqref{pde} satisfies
$\max_{\sph}\Phi>32$.
\end{prop}

\begin{proof}
If not, then we have $\Phi\le32$. Since $\Phi>0$, the left-hand side of
\eqref{integral-estimate} is nonpositive. Hence $J\equiv0$. Using the commutation formula \eqref{comm} below and
$\operatorname{div}h=-2\dd u$ (see \eqref{divh}), we obtain
\begin{equation}\label{third}
 \operatorname{div}J
 =(\nabla\operatorname{div}h)^\circ+2h
 =-2(\nabla^2u)^\circ+2h
 =-(\dd u\ast\dd u).
\end{equation}
Thus $\dd u\ast\dd u=0$. Its squared norm is
$\tfrac12|\nabla u|^4$, so $u$ is constant.
\end{proof}

Together with Lemma~\ref{positive}, Proposition~\ref{key} reduces
Theorem~\ref{analytic} to Proposition~\ref{general-lower}.

To prove Theorem~\ref{tensor}, we first establish the product and commutation formulas for symmetric trace-free tensors, and then use \eqref{pde} to construct a fourth-order tensor $U$ satisfying $\operatorname{div}U=3e^uJ$. Through a lengthy computation involving $J$ and $U$, integration by parts yields \eqref{integral-estimate}.

\subsection{Product and commutation formulas}

Write $\nabla^\circ T:=(\nabla T)^\circ$ for the symmetric trace-free
part of $\nabla T$. The proof below uses the identification of
symmetric trace-free tensors of rank $k$ with the Fourier modes
$\pm k$ on each unit tangent circle \cite[Proposition~6.3.8]{PSU2023}.

\begin{lemma}\label{tensor-identities}
Let $u\in C^\infty(\sph)$ and let $S,T$ be smooth symmetric
trace-free tensors of ranks $m,k\ge1$ on $(\sph,g_0)$.
The product $\ast$ is commutative and associative, and
\begin{equation}\label{products}
\begin{aligned}
 \langle\dd u\ast S,\dd u\ast T\rangle
 &=\tfrac12|\nabla u|^2\langle S,T\rangle
 && m=k,\\
 \langle\dd u\ast S,T\rangle
 &=\langle S,T(\nabla u)\rangle
 && k=m+1.
\end{aligned}
\end{equation}
For $k\ge2$,
\begin{equation}\label{comm}
 |T(\nabla u)|^2=\tfrac12|\nabla u|^2|T|^2,\qquad
 \operatorname{div}\nabla^\circ T=\nabla^\circ\operatorname{div}T+kT.
\end{equation}
Moreover,
\begin{subequations}\label{tensor-product-rules}
\begin{align}
 \nabla^\circ(S\ast T)
 &=(\nabla^\circ S)\ast T+S\ast(\nabla^\circ T),\label{nabla-product}\\
 \operatorname{div}(S\ast T)
 &=(\operatorname{div}S)\ast T+S\ast(\operatorname{div}T)
 \qquad m,k\ge2,\label{div-product}\\
 \operatorname{div}(\dd u\ast T)
 &=\tfrac12(\Delta u)T+\dd u\ast\operatorname{div}T
 \qquad k\ge2,\label{div-du-product}
\end{align}
and, for $m\ge2$,
\begin{equation}\label{div-du-power}
 \operatorname{div}\bigl(
 \underbrace{\dd u\ast\cdots\ast\dd u}_{m\text{ factors}}\bigr)
 =\tfrac m2(\Delta u)
 \underbrace{\dd u\ast\cdots\ast\dd u}_{m-1\text{ factors}}.
\end{equation}
\end{subequations}
\end{lemma}

\begin{proof}
In an oriented orthonormal frame, the trace-free condition gives
$T_{22i_3\ldots i_k}=-T_{11i_3\ldots i_k}$ for $k\ge2$.
Together with symmetry, this shows that $T$ is determined by
$T_{1\ldots1}$ and $T_{21\ldots1}$.
For $k=1$ this is immediate. Set
\[
 z(T)=\tfrac12(T_{1\ldots1}+iT_{21\ldots1}).
\]
For $e_\theta=(\cos\theta,\sin\theta)$, the binomial formula gives
\begin{align}\label{fourier-expansion}
 |T|^2=2^{k+1}|z(T)|^2,\qquad
 T(e_\theta,\ldots,e_\theta)
 =2\operatorname{Re}\big(z(T)e^{-ik\theta}\big).
\end{align}
Since $S\ast T$ is the symmetric trace-free part of $S\otimes T$,
we may write
\[
 \operatorname{Sym}(S\otimes T)
 =S\ast T+\operatorname{Sym}(g_0\otimes R),
\]
where $R$ is a symmetric tensor of rank $m+k-2$.
Since all the arguments are equal to $e_\theta$, symmetrization
does not change the value of either tensor. Thus
\[
\begin{aligned}
 (S\ast T)(e_\theta,\ldots,e_\theta)
 &=S(e_\theta,\ldots,e_\theta)
   T(e_\theta,\ldots,e_\theta)-g_0(e_\theta,e_\theta)
   R(e_\theta,\ldots,e_\theta)\\
 &=S(e_\theta,\ldots,e_\theta)
   T(e_\theta,\ldots,e_\theta)
   -R(e_\theta,\ldots,e_\theta).
\end{aligned}
\]
Since $e_\theta=(\cos\theta,\sin\theta)$,
$R(e_\theta,\ldots,e_\theta)$ is a homogeneous polynomial
of degree $m+k-2$ in $\cos\theta$ and $\sin\theta$.
Hence its Fourier modes have order at most $m+k-2$, and
\[
 \int_0^{2\pi}R(e_\theta,\ldots,e_\theta)
 e^{i(m+k)\theta}\,\dd\theta=0.
\]
In particular, taking the symmetric trace-free part preserves
the highest Fourier modes of $S\otimes T$.
By the second formula in \eqref{fourier-expansion},
\[
 T(e_\theta,\ldots,e_\theta)
 =z(T)e^{-ik\theta}+\overline{z(T)}e^{ik\theta}.
\]
Applying this formula to $S\ast T$, $S$ and $T$, we obtain
\[
\begin{aligned}
 z(S\ast T)
 &=\frac1{2\pi}\int_0^{2\pi}
 (S\ast T)(e_\theta,\ldots,e_\theta)
 e^{i(m+k)\theta}\,\dd\theta\\
 &=\frac1{2\pi}\int_0^{2\pi}
 S(e_\theta,\ldots,e_\theta)
 T(e_\theta,\ldots,e_\theta)
 e^{i(m+k)\theta}\,\dd\theta\\
 &=\frac1{2\pi}\int_0^{2\pi}
 \big(z(S)+\overline{z(S)}e^{2im\theta}\big)
 \big(z(T)+\overline{z(T)}e^{2ik\theta}\big)\,\dd\theta\\
 &=z(S)z(T),
\end{aligned}
\]
where the last equality follows from the orthogonality
of the Fourier modes and $m,k\ge1$.

By the first formula in \eqref{fourier-expansion}, for any two symmetric
trace-free tensors $T_1,T_2$ of rank $k$, we have
\[
 |T_1-T_2|^2=2^{k+1}|z(T_1)-z(T_2)|^2.
\]
Thus $z$ is injective on symmetric trace-free tensors of each
fixed rank. Let $U$ be such a tensor of arbitrary positive rank. Since
\[
\begin{aligned}
 z(S\ast T)
 &=z(S)z(T)=z(T)z(S)=z(T\ast S),\\
 z((S\ast T)\ast U)
 &=z(S\ast T)z(U)
 =z(S)z(T)z(U)\\
 &=z(S)z(T\ast U)=z(S\ast(T\ast U)),
\end{aligned}
\]
by the injectivity of $z$, we obtain
\[
 S\ast T=T\ast S,\qquad
 (S\ast T)\ast U=S\ast(T\ast U).
\]

For $k\ge2$, symmetry and trace-freeness give
\[
\begin{aligned}
 z(T(\nabla u))
 &=\tfrac12\sum_{j=1}^2\dd u(e_j)
 \big(T_{j1\ldots1}+iT_{j21\ldots1}\big)\\
 &=\tfrac12\dd u(e_1)
 \big(T_{1\ldots1}+iT_{21\ldots1}\big)+\tfrac12\dd u(e_2)
 \big(T_{21\ldots1}-iT_{1\ldots1}\big)\\
 &=\big(\dd u(e_1)-i\dd u(e_2)\big)z(T)=2\overline{z(\dd u)}z(T).
\end{aligned}
\]
Since $|z(\dd u)|^2=\tfrac14|\nabla u|^2$, it follows that
\[
\begin{aligned}
 |\dd u\ast T|^2
 &=2^{k+2}|z(\dd u)|^2|z(T)|^2
 =\tfrac12|\nabla u|^2|T|^2
 \qquad k\ge1,\\
 |T(\nabla u)|^2
 &=2^k\big|2\overline{z(\dd u)}z(T)\big|^2
 =\tfrac12|\nabla u|^2|T|^2
 \qquad k\ge2.
\end{aligned}
\]
Polarizing the first identity gives the first formula in
\eqref{products}. For $k=m+1$, the second follows from
\[
 \langle\dd u\ast S,T\rangle
 =\langle\dd u\otimes S,T\rangle
 =\langle S,T(\nabla u)\rangle.
\]

Choose a local oriented orthonormal frame $\{e_1,e_2\}$ with
$\nabla_{e_i}e_j=0$ at the point under consideration, and let
$\{e^1,e^2\}$ be its dual frame. Write $\nabla_i=\nabla_{e_i}$ and
\[
 \nabla_i z(T):=z(\nabla_i T),\qquad
 \nabla_i\nabla_j z(T):=z((\nabla^2T)_{ij}).
\]
By definition,
$
 z(e^1)=\tfrac12, z(e^2)=\tfrac i2.
$
Since
\[
 \nabla T=e^1\otimes\nabla_1T+e^2\otimes\nabla_2T,
\]
taking the symmetric trace-free part gives
\[
 \nabla^\circ T=e^1\ast\nabla_1T+e^2\ast\nabla_2T.
\]
Thus, by the product formula, for $k\ge1$,
\[
\begin{aligned}
 z(\nabla^\circ T)
 &=z(e^1\ast\nabla_1T)+z(e^2\ast\nabla_2T)\\
 &=z(e^1)z(\nabla_1T)+z(e^2)z(\nabla_2T)\\
 &=\tfrac12 z(\nabla_1T)+\tfrac i2 z(\nabla_2T)\\
 &=\tfrac12(\nabla_1+i\nabla_2)z(T).
\end{aligned}
\]
Similarly, since
\[
 \operatorname{div}T
 =(\nabla_1T)(e_1)+(\nabla_2T)(e_2),
\]
the contraction formula gives, for $k\ge2$,
\[
\begin{aligned}
 z(\operatorname{div}T)
 &=z((\nabla_1T)(e_1))+z((\nabla_2T)(e_2))\\
 &=2\overline{z(e^1)}z(\nabla_1T)
   +2\overline{z(e^2)}z(\nabla_2T)\\
 &=z(\nabla_1T)-i z(\nabla_2T)\\
 &=(\nabla_1-i\nabla_2)z(T).
\end{aligned}
\]
Since projection and contraction commute with parallel transport,
for $k\ge2$ we obtain
\[
\begin{aligned}
 z\big((\operatorname{div}\nabla^\circ
       -\nabla^\circ\operatorname{div})T\big)
 &=i(\nabla_1\nabla_2-\nabla_2\nabla_1)z(T)\\
 &=i\,z([\nabla_1,\nabla_2]T)=kz(T).
\end{aligned}
\]
Here the derivatives of $z(T)$ are understood in the covariant
sense defined above. For the last equality, the Ricci identity
on the unit sphere gives
\[
\begin{aligned}
 ([\nabla_1,\nabla_2]T)_{1\ldots1}
 &=kT_{21\ldots1},\\
 ([\nabla_1,\nabla_2]T)_{21\ldots1}
 &=-T_{1\ldots1}+(k-1)T_{221\ldots1}
 =-kT_{1\ldots1}.
\end{aligned}
\]
Thus $z([\nabla_1,\nabla_2]T)=-ikz(T)$.
By the injectivity of $z$, this proves the second identity in \eqref{comm}.

Applying the product rule to $z(S\ast T)=z(S)z(T)$, we obtain
\[
\begin{aligned}
 z(\nabla^\circ(S\ast T))
 &=\tfrac12(\nabla_1+i\nabla_2)(z(S)z(T))\\
 &=\tfrac12(\nabla_1+i\nabla_2)z(S)\cdot z(T)
   +\tfrac12 z(S)(\nabla_1+i\nabla_2)z(T)\\
 &=z(\nabla^\circ S)z(T)+z(S)z(\nabla^\circ T)\\
 &=z\big((\nabla^\circ S)\ast T+S\ast(\nabla^\circ T)\big).
\end{aligned}
\]
Similarly, for $m,k\ge2$,
\[
\begin{aligned}
 z(\operatorname{div}(S\ast T))
 &=(\nabla_1-i\nabla_2)(z(S)z(T))\\
 &=(\nabla_1-i\nabla_2)z(S)\cdot z(T)
   +z(S)(\nabla_1-i\nabla_2)z(T)\\
 &=z(\operatorname{div}S)z(T)+z(S)z(\operatorname{div}T)\\
 &=z\big((\operatorname{div}S)\ast T
   +S\ast(\operatorname{div}T)\big).
\end{aligned}
\]
The two product rules \eqref{nabla-product} and \eqref{div-product} follow from the injectivity of $z$.

Since $\dd u$ is a tensor of rank one, we compute its
contribution to the divergence separately. By the symmetry of
$\nabla^2u$,
\[
\begin{aligned}
 (\nabla_1-i\nabla_2)z(\dd u)
 &=\tfrac12(\nabla_1-i\nabla_2)(u_1+iu_2)\\
 &=\tfrac12\big(u_{11}+u_{22}+i(u_{12}-u_{21})\big)\\
 &=\tfrac12\Delta u.
\end{aligned}
\]
Consequently, for $k\ge2$,
\[
\begin{aligned}
 z(\operatorname{div}(\dd u\ast T))
 &=(\nabla_1-i\nabla_2)(z(\dd u)z(T))\\
 &=\tfrac12(\Delta u)z(T)+z(\dd u)z(\operatorname{div}T)\\
 &=z\big(\tfrac12(\Delta u)T+\dd u\ast\operatorname{div}T\big).
\end{aligned}
\]
Finally, for $m\ge2$,
\[
\begin{aligned}
 z\Big(\operatorname{div}
 \big(\underbrace{\dd u\ast\cdots\ast\dd u}_{m\text{ factors}}\big)\Big)
 &=(\nabla_1-i\nabla_2)\big(z(\dd u)^m\big)\\
 &=m z(\dd u)^{m-1}(\nabla_1-i\nabla_2)z(\dd u)
 =\tfrac m2(\Delta u)z(\dd u)^{m-1}\\
 &=z\Big(\tfrac m2(\Delta u)
 \underbrace{\dd u\ast\cdots\ast\dd u}_{m-1\text{ factors}}\Big).
\end{aligned}
\]
The last two formulas \eqref{div-du-product} and \eqref{div-du-power} again follow from the injectivity of $z$.
\end{proof}

\subsection{The divergence of a fourth-order tensor}

The fourth-order tensor below is obtained from $e^{-u/2}$ in the
same way as $h$, with four derivatives in place of two.
Since $\nabla g_0=0$, trace terms at any intermediate step drop out
under the final symmetric trace-free projection. Hence the product
rule gives
\[
\begin{aligned}
 -2e^{u/2}(\nabla^4 e^{-u/2})^\circ
 &=e^{u/2}(\nabla^\circ)^2(e^{-u/2}h)\\
 &=\nabla^\circ J-\dd u\ast J-\tfrac12(h\ast h).
\end{aligned}
\]
For a similar construction using ordinary complex derivatives
in the planar Toda system, see \cite[Eq.~(2.2)]{LinWeiYe2012}.

\begin{lemma}\label{tensor-divergences}
Let $u$ be a smooth solution of \eqref{pde} and set
\[
 J=\nabla^\circ h,\qquad
 U=\nabla^\circ J-\dd u\ast J-\tfrac12(h\ast h).
\]
Then
\begin{equation}\label{fourth}
 \operatorname{div}h=-2\dd u,\qquad
 \operatorname{div}J=-\dd u\ast\dd u,\qquad
 \operatorname{div}U=3e^uJ.
\end{equation}
\end{lemma}

\begin{proof}
The first two identities in \eqref{fourth} are
\eqref{divh} and \eqref{third}, respectively.
The coefficient $6$ in \eqref{pde} gives the factor $-2$ in
\eqref{divh}, so the $h$-term in $-2\nabla^\circ\dd u$ cancels
the curvature term $2h$ in \eqref{third}.
To prove the last identity, we use
Lemma~\ref{tensor-identities} together with
$\nabla^\circ\dd u=h+\tfrac12(\dd u\ast\dd u)$
and $\tfrac12\Delta u=3(1-e^u)$ to obtain
\begin{align*}
 \operatorname{div}\nabla^\circ J
 &=-\nabla^\circ(\dd u\ast\dd u)+3J &&\text{by \eqref{comm}}\\
 &=3J-2(\dd u\ast h)-\dd u\ast\dd u\ast\dd u &&\text{by \eqref{nabla-product}},\\
 \operatorname{div}(\dd u\ast J)
 &=3(1-e^u)J-\dd u\ast\dd u\ast\dd u &&\text{by \eqref{div-du-product}},\\
 \operatorname{div}(h\ast h)&=-4(\dd u\ast h) &&\text{by \eqref{div-product}}.
\end{align*}
Subtracting $\dd u\ast J$ from $\nabla^\circ J$ removes the cubic
term from the divergence. Subtracting $\tfrac12(h\ast h)$ then
removes the term in $\dd u\ast h$, leaving
\[
 \operatorname{div}U=3J-3(1-e^u)J=3e^uJ. \qedhere
\]
\end{proof}

\subsection{Proof of the integral estimate}

\begin{proof}[Proof of Theorem~\ref{tensor}]
With $J$ and $U$ as in Lemma~\ref{tensor-divergences}, we construct
a function $F$ satisfying
\[
 \int_{\sph}e^{-u}F\,\dd\omega_{g_0}=0,\qquad
 F\ge e^u(32^2-\Phi^2)\big(7|\dd u\ast h-J|^2+37|J|^2\big)
       +\tfrac{13}{2}|J|^2.
\]
The identity follows from weighted integration by parts and the
pointwise bound from completing squares. Integrating the bound
against $e^{-u}$ then gives \eqref{integral-estimate}.

\medskip
\noindent\textbf{Integration by parts.}
For symmetric trace-free tensors $X,Y$ of ranks $k,k+1$, respectively, set
\begin{equation}\label{def-B}
 \mathcal B(X,Y)
 =\langle\nabla^\circ X-\dd u\ast X,Y\rangle
 +\langle X,\operatorname{div}Y\rangle.
\end{equation}
Since $Y$ is symmetric and trace-free, for any tensor $A$ of
rank $k+1$ we have
\[
 \langle A,Y\rangle
 =\langle\operatorname{Sym}A,Y\rangle
 =\langle A^\circ,Y\rangle.
\]
Consequently,
\[
\begin{aligned}
 \langle\nabla(e^{-u}X),Y\rangle
 &=e^{-u}\langle\nabla X-\dd u\otimes X,Y\rangle\\
 &=e^{-u}\langle(\nabla X)^\circ-(\dd u\otimes X)^\circ,Y\rangle\\
 &=e^{-u}\langle\nabla^\circ X-\dd u\ast X,Y\rangle.
\end{aligned}
\]
It follows that
\[
\begin{aligned}
 e^{-u}\mathcal B(X,Y)
 &=\langle\nabla(e^{-u}X),Y\rangle
   +\langle e^{-u}X,\operatorname{div}Y\rangle\\
 &=\nabla_i(e^{-u}X_{i_1\ldots i_k})Y^{ii_1\ldots i_k}
   +e^{-u}X_{i_1\ldots i_k}\nabla_iY^{ii_1\ldots i_k}\\
 &=\nabla_i\big(e^{-u}X_{i_1\ldots i_k}Y^{ii_1\ldots i_k}\big).
\end{aligned}
\]
Since $\sph$ is closed, the divergence theorem gives
\begin{equation}\label{parts}
 \int_{\sph}e^{-u}\mathcal B(X,Y)\,\dd\omega_{g_0}=0.
\end{equation}

We first take $X=J$ and $Y=U$. By the definition of $U$
and \eqref{fourth},
\[
 \nabla^\circ J-\dd u\ast J=U+\tfrac12(h\ast h),
 \qquad
 \operatorname{div}U=3e^uJ.
\]
Substituting these identities into $\mathcal B(J,U)$ and
completing the square, we obtain
\begin{align*}
 \mathcal B(J,U)
 &=\langle\nabla^\circ J-\dd u\ast J,U\rangle
   +\langle J,\operatorname{div}U\rangle\\
 &=\big\langle U+\tfrac12(h\ast h),U\big\rangle
   +\langle J,3e^uJ\rangle\\
 &=3e^u|J|^2+|U|^2+\tfrac12\langle U,h\ast h\rangle\\
 &=3e^u|J|^2+\big|U+\tfrac14(h\ast h)\big|^2
   -\tfrac1{16}|h\ast h|^2.
\end{align*}
Starting with $23328\mathcal B(J,U)$, we add terms of zero weighted
integral so that the terms involving $h\ast h$ combine with
$23328|U|^2$ to form $288|9U+h\ast h|^2$.
More precisely, set $F=\sum_{i=1}^7F_i$, where
\begin{align*}
 F_1={}&\mathcal B\big(h,32040(e^u-1)J-3560(\dd u\ast\dd u\ast\dd u)\big),\\
 F_2={}&{-2934}\mathcal B(\dd u\ast\dd u,e^uJ),\\
 F_3={}&\mathcal B\big(J,23328U+5212(h\ast h)+(9964-9414e^u)(\dd u\ast J)\\
 &\hspace{4em}+(80e^u-816)(\dd u\ast\dd u\ast h)
   +1160(\dd u\ast\dd u\ast\dd u\ast\dd u)\big),\\
 F_4={}&\mathcal B\big(\dd u\ast h,(2772e^u-14464)U-2318(h\ast h)
       +(4488e^u-1869)(\dd u\ast J)\\
 &\hspace{4em}-(40e^u+1408)(\dd u\ast\dd u\ast h)
   -543(\dd u\ast\dd u\ast\dd u\ast\dd u)\big),\\
 F_5={}&\mathcal B\big(\dd u\ast\dd u\ast\dd u,-1360U+777(h\ast h)
       -676(\dd u\ast J)+308(\dd u\ast\dd u\ast h)\big),\\
 F_6={}&1674\mathcal B\big(h\ast h+\tfrac12(\dd u\ast\dd u\ast h),\dd u\ast U\big),\\
 F_7={}&\mathcal B\big(h\ast h-2(\dd u\ast J)+\dd u\ast\dd u\ast h,-750(\dd u\ast U)+1674(h\ast J)
   +\tfrac{851}2(\dd u\ast\dd u\ast J)\big).
\end{align*}
By \eqref{parts},
\begin{equation}\label{weighted-zero-F}
 \int_{\sph}e^{-u}F_i\,\dd\omega_{g_0}=0
 \quad i=1,\ldots,7,\qquad
 \int_{\sph}e^{-u}F\,\dd\omega_{g_0}=0.
\end{equation}
The coefficients were found by numerical optimization.
We verify the estimate below by exact arithmetic.

\medskip
\noindent\textbf{Expansion of the seven summands.}
We use the product rules \eqref{tensor-product-rules} and the
divergence identities \eqref{fourth} throughout. For a scalar
coefficient $a(u)$, the product rule for the divergence and
the second identity in \eqref{products} give the following
formulas. In the last one we take $a(u)=e^u$.
\begin{equation}\label{weighted-product-rules}
\begin{aligned}
 \operatorname{div}(a(u)Y)
 &=a(u)\operatorname{div}Y+a'(u)Y(\nabla u),\\
 \mathcal B(X,a(u)Y)
 &=a(u)\mathcal B(X,Y)+a'(u)\langle\dd u\ast X,Y\rangle,\\
 \mathcal B(X,e^uY)
 &=e^u\big(\langle\nabla^\circ X,Y\rangle
          +\langle X,\operatorname{div}Y\rangle\big).
\end{aligned}
\end{equation}

\medskip
\noindent\emph{The term $F_1$.}
Expanding $F_1$ by \eqref{def-B}, we obtain
\begin{align*}
 F_1
 &={}\mathcal B\big(h,32040(e^u-1)J
       -3560(\dd u\ast\dd u\ast\dd u)\big)\\
 &={}32040(e^u-1)
 \big\langle\underset{A_1}{\underline{\nabla^\circ h-\dd u\ast h}},J\big\rangle
 -3560\langle A_1,\dd u\ast\dd u\ast\dd u\rangle\\
 &\quad+32040\big\langle h,
 \underset{\text{by }\eqref{weighted-product-rules}}{\underline{\operatorname{div}\big((e^u-1)J\big)}}\big\rangle
 -3560\big\langle h,
 \underset{\text{by }\eqref{div-du-power}}{\underline{\operatorname{div}(\dd u\ast\dd u\ast\dd u)}}\big\rangle.
\end{align*}
Since $\nabla^\circ h=J$, we have $A_1=J-\dd u\ast h$.
For the two divergences, we use $\operatorname{div}J=-\dd u\ast\dd u$
from \eqref{fourth} and $\tfrac12\Delta u=3(1-e^u)$ from \eqref{pde}
to obtain
\begin{align*}
 \operatorname{div}\big((e^u-1)J\big)
 &=(e^u-1)\operatorname{div}J+e^uJ(\nabla u)\\
 &=-(e^u-1)(\dd u\ast\dd u)+e^uJ(\nabla u),\\
 \operatorname{div}(\dd u\ast\dd u\ast\dd u)
 &=\tfrac32(\Delta u)(\dd u\ast\dd u)
 =9(1-e^u)(\dd u\ast\dd u).
\end{align*}
Substituting into $F_1$ and using
$\langle h,J(\nabla u)\rangle=\langle\dd u\ast h,J\rangle$
from \eqref{products}, we obtain
\begin{align*}
 F_1={}&32040(e^u-1)|J|^2\\
 &+\underset{32040}{\underline{\big[-32040(e^u-1)+32040e^u\big]}}
    \langle\dd u\ast h,J\rangle\\
 &-3560\langle\dd u\ast\dd u\ast\dd u,J\rangle
   +3560\langle\dd u\ast\dd u\ast\dd u,\dd u\ast h\rangle\\
 &+\underset{0}{\underline{\big[-32040(e^u-1)-3560\cdot9(1-e^u)\big]}}
    \langle h,\dd u\ast\dd u\rangle.
\end{align*}
Since $3560\cdot9=32040$, the last term vanishes. Thus
\begin{align*}
 F_1={}&32040(e^u-1)|J|^2
       +32040\langle\dd u\ast h,J\rangle\\
       &-3560\langle\dd u\ast\dd u\ast\dd u,J\rangle
       +3560\langle\dd u\ast\dd u\ast\dd u,\dd u\ast h\rangle.
\end{align*}

\medskip
\noindent\emph{The term $F_2$.}
By the last identity in \eqref{weighted-product-rules}, we have
\begin{align*}
 F_2
 &=-2934\mathcal B(\dd u\ast\dd u,e^uJ)\\
 &=-2934e^u\Big(
 \big\langle\underset{A_2}{\underline{\nabla^\circ(\dd u\ast\dd u)}},J\big\rangle
 +\big\langle\dd u\ast\dd u,
    \underset{-\dd u\ast\dd u}{\underline{\operatorname{div}J}}\big\rangle\Big).
\end{align*}
Since $\operatorname{div}J=-\dd u\ast\dd u$ by \eqref{fourth},
it remains to compute $A_2$. By \eqref{nabla-product} and the definition of $h$
in \eqref{h-Phi},
\begin{align*}
 A_2&=(\nabla^\circ\dd u)\ast\dd u
   +\dd u\ast(\nabla^\circ\dd u)\\
 &=2\dd u\ast\big(h+\tfrac12(\dd u\ast\dd u)\big)
 =2(\dd u\ast h)+\dd u\ast\dd u\ast\dd u.
\end{align*}
Substitution gives
\begin{align*}
 F_2
 &=-2934e^u\big(
 2\langle\dd u\ast h,J\rangle
 +\langle\dd u\ast\dd u\ast\dd u,J\rangle
 -|\dd u\ast\dd u|^2\big)\\
 &=2934e^u|\dd u\ast\dd u|^2
 -5868e^u\langle\dd u\ast h,J\rangle
 -2934e^u\langle\dd u\ast\dd u\ast\dd u,J\rangle.
\end{align*}

\medskip
\noindent\emph{The term $F_3$.}
We denote the five divergences common to $F_3$ and $F_4$
by $D_1,\ldots,D_5$. The first four also occur in $F_5$.
By \eqref{weighted-product-rules},
\begin{align*}
 F_3={}&\big\langle\underset{A_3}{\underline{\nabla^\circ J-\dd u\ast J}},
    23328U+5212(h\ast h)+(9964-9414e^u)(\dd u\ast J)\\
 &\qquad +(80e^u-816)(\dd u\ast\dd u\ast h)
    +1160(\dd u\ast\dd u\ast\dd u\ast\dd u)\big\rangle\\
 &+23328\langle J,\underset{D_1}{\underline{\operatorname{div}U}}\rangle
    +5212\langle J,\underset{D_2}{\underline{\operatorname{div}(h\ast h)}}\rangle\\
 &+(9964-9414e^u)\langle J,\underset{D_3}{\underline{\operatorname{div}(\dd u\ast J)}}\rangle\\
 &+(80e^u-816)\langle J,\underset{D_4}{\underline{\operatorname{div}(\dd u\ast\dd u\ast h)}}\rangle\\
 &+1160\langle J,\underset{D_5}{\underline{\operatorname{div}(\dd u\ast\dd u\ast\dd u\ast\dd u)}}\rangle\\
 &-9414e^u|\dd u\ast J|^2
    +80e^u\langle\dd u\ast J,\dd u\ast\dd u\ast h\rangle.
\end{align*}
The last two terms come from differentiating $9964-9414e^u$
and $80e^u-816$, respectively. By the definition of $U$,
$A_3=U+\tfrac12(h\ast h)$. For the five divergences, we use
\eqref{div-product}--\eqref{div-du-power}, \eqref{fourth}
and $\tfrac12\Delta u=3(1-e^u)$ from \eqref{pde} to obtain
\begin{equation}\label{common-divergences}
\begin{aligned}
 D_1&=3e^uJ,\\
 D_2&=2h\ast\operatorname{div}h=-4(\dd u\ast h),\\
 D_3&=\tfrac12(\Delta u)J+\dd u\ast\operatorname{div}J
     =3(1-e^u)J-\dd u\ast\dd u\ast\dd u,\\
 D_4&=(\Delta u)(\dd u\ast h)+\dd u\ast\dd u\ast\operatorname{div}h\\
    &=6(1-e^u)(\dd u\ast h)-2(\dd u\ast\dd u\ast\dd u),\\
 D_5&=2(\Delta u)(\dd u\ast\dd u\ast\dd u)
     =12(1-e^u)(\dd u\ast\dd u\ast\dd u).
\end{aligned}
\end{equation}
For example, using $|\dd u\ast J|^2=\tfrac12|\nabla u|^2|J|^2$
from \eqref{products}, we find that the coefficient of $|J|^2$ is
\begin{align*}
 &\underset{\text{from }\langle J,D_1\rangle}{\underline{3\cdot23328e^u}}
  +\underset{\text{from }\langle J,D_3\rangle}{\underline{3(9964-9414e^u)(1-e^u)}}
  -\underset{\text{from }|\dd u\ast J|^2}{\underline{\tfrac{9414}{2}e^u|\nabla u|^2}}\\
 &\qquad=29892+11850e^u+28242e^{2u}-4707e^u|\nabla u|^2.
\end{align*}
Substituting $A_3$ and $D_1,\ldots,D_5$ into $F_3$
and collecting like terms, we obtain
\begin{align*}
 F_3={}&23328|U|^2
   +16876\langle h\ast h,U\rangle
   +2606|h\ast h|^2\\
 &+(4982-4707e^u)\langle h\ast h,\dd u\ast J\rangle
   +(40e^u-408)\langle h\ast h,\dd u\ast\dd u\ast h\rangle\\
 &+580\langle h\ast h,\dd u\ast\dd u\ast\dd u\ast\dd u\rangle
   +(9964-9414e^u)\langle U,\dd u\ast J\rangle\\
 &+(80e^u-816)\langle U,\dd u\ast\dd u\ast h\rangle
   +1160\langle U,\dd u\ast\dd u\ast\dd u\ast\dd u\rangle\\
 &+(5588-4666e^u)\langle \dd u\ast\dd u\ast\dd u,J\rangle\\
 &+\big(-25744+5376e^u-480e^{2u}+40e^u|\nabla u|^2\big)\langle \dd u\ast h,J\rangle\\
 &+\big(29892+11850e^u+28242e^{2u}-4707e^u|\nabla u|^2\big)|J|^2,
\end{align*}
where we used $\langle \dd u\ast J, \dd u\ast \dd u\ast h\rangle = \frac{1}{2}|\nabla u|^2\langle J, \dd u\ast h\rangle$ from \eqref{products}.

\medskip
\noindent\emph{The term $F_4$.}
Applying \eqref{weighted-product-rules} to $F_4$, we obtain
\begin{align*}
 F_4={}&\big\langle\underset{A_4}{\underline{\nabla^\circ(\dd u\ast h)-\dd u\ast\dd u\ast h}},
    (2772e^u-14464)U-2318(h\ast h)\\
 &\qquad +(4488e^u-1869)(\dd u\ast J)
    -(40e^u+1408)(\dd u\ast\dd u\ast h)\\
 &\qquad -543(\dd u\ast\dd u\ast\dd u\ast\dd u)\big\rangle\\
 &+(2772e^u-14464)\langle\dd u\ast h,\underset{D_1}{\underline{\operatorname{div}U}}\rangle
    -2318\langle\dd u\ast h,\underset{D_2}{\underline{\operatorname{div}(h\ast h)}}\rangle\\
 &+(4488e^u-1869)\langle\dd u\ast h,\underset{D_3}{\underline{\operatorname{div}(\dd u\ast J)}}\rangle\\
 &-(40e^u+1408)\langle\dd u\ast h,\underset{D_4}{\underline{\operatorname{div}(\dd u\ast\dd u\ast h)}}\rangle\\
 &-543\langle\dd u\ast h,\underset{D_5}{\underline{\operatorname{div}(\dd u\ast\dd u\ast\dd u\ast\dd u)}}\rangle\\
 &+2772e^u\langle\dd u\ast\dd u\ast h,U\rangle
    +4488e^u\langle\dd u\ast\dd u\ast h,\dd u\ast J\rangle
    -40e^u|\dd u\ast\dd u\ast h|^2.
\end{align*}
The last three terms come from differentiating the coefficients
of $U$, $\dd u\ast J$ and $\dd u\ast\dd u\ast h$, respectively.
The five divergences are given by \eqref{common-divergences}.
It remains to compute $A_4$. By \eqref{nabla-product},
\begin{align*}
 A_4&=\big(h+\tfrac12(\dd u\ast\dd u)\big)\ast h
    +\dd u\ast J-\dd u\ast\dd u\ast h\\
 &=h\ast h+\dd u\ast J-\tfrac12(\dd u\ast\dd u\ast h).
\end{align*}
The term $-\tfrac12(\dd u\ast\dd u\ast h)$ in $A_4$ and the
derivative of $2772e^u-14464$ give the coefficient
$-\tfrac12(2772e^u-14464)+2772e^u=7232+1386e^u$
of $\langle U,\dd u\ast\dd u\ast h\rangle$.

To illustrate how the terms of different ranks combine,
consider the coefficient of $\langle\dd u\ast h,J\rangle$.
In addition to the terms involving $D_1$ and $D_3$, there are
three contributions from
$\langle\dd u\ast\dd u\ast h,\dd u\ast J\rangle$.
Two come from $A_4$ and the third from differentiating
$4488e^u-1869$. By \eqref{products}, the full coefficient is
\begin{align*}
 &\underset{\text{from }D_1}{\underline{3e^u(2772e^u-14464)}}
   +\underset{\text{from }D_3}{\underline{3(1-e^u)(4488e^u-1869)}}\\
 &\quad+\tfrac12|\nabla u|^2
    \big[\underset{\text{from }A_4}{\underline{-(40e^u+1408)-\tfrac12(4488e^u-1869)}}
    +\underset{\text{derivative}}{\underline{4488e^u}}\big]\\
 &\qquad=-5607-24321e^u-5148e^{2u}
    +(1102e^u-\tfrac{947}{4})|\nabla u|^2.
\end{align*}
Collecting the other coefficients in the same way gives
\begin{align*}
 F_4={}&(2772e^u-14464)\langle h\ast h,U\rangle
   -2318|h\ast h|^2\\
 &+(4488e^u-4187)\langle h\ast h,\dd u\ast J\rangle
   -(40e^u+249)\langle h\ast h,\dd u\ast\dd u\ast h\rangle\\
 &-543\langle h\ast h,\dd u\ast\dd u\ast\dd u\ast\dd u\rangle
   +(2772e^u-14464)\langle U,\dd u\ast J\rangle\\
 &+(7232+1386e^u)\langle U,\dd u\ast\dd u\ast h\rangle
   -\tfrac{543}{2}|\nabla u|^2\langle \dd u\ast\dd u\ast\dd u,J\rangle\\
 &+\big(-1831+2108e^u+\tfrac{543}{4}|\nabla u|^2\big)\langle \dd u\ast\dd u\ast\dd u,\dd u\ast h\rangle\\
 &+\big[824+8208e^u+240e^{2u}+(352-10e^u)|\nabla u|^2\big]|\dd u\ast h|^2\\
 &+\big[-5607-24321e^u-5148e^{2u}+(1102e^u-\tfrac{947}{4})|\nabla u|^2\big]\langle \dd u\ast h,J\rangle\\
 &+(2244e^u-\tfrac{1869}{2})|\nabla u|^2|J|^2.
\end{align*}

\medskip
\noindent\emph{The term $F_5$.}
Here the coefficients in the second argument are constant, so
\begin{align*}
 F_5={}&\big\langle
   \underset{A_5}{\underline{\nabla^\circ(\dd u\ast\dd u\ast\dd u)
   -\dd u\ast\dd u\ast\dd u\ast\dd u}},\\
 &\qquad -1360U+777(h\ast h)-676(\dd u\ast J)
    +308(\dd u\ast\dd u\ast h)\big\rangle\\
 &-1360\langle\dd u\ast\dd u\ast\dd u,\underset{D_1}{\underline{\operatorname{div}U}}\rangle
    +777\langle\dd u\ast\dd u\ast\dd u,\underset{D_2}{\underline{\operatorname{div}(h\ast h)}}\rangle\\
 &-676\langle\dd u\ast\dd u\ast\dd u,\underset{D_3}{\underline{\operatorname{div}(\dd u\ast J)}}\rangle\\
 &+308\langle\dd u\ast\dd u\ast\dd u,
    \underset{D_4}{\underline{\operatorname{div}(\dd u\ast\dd u\ast h)}}\rangle.
\end{align*}
Since $D_1,\ldots,D_4$ are given by \eqref{common-divergences},
we only need to evaluate $A_5$. By \eqref{nabla-product},
\begin{align*}
 A_5&=3\dd u\ast\dd u\ast\big(h+\tfrac12(\dd u\ast\dd u)\big)
    -\dd u\ast\dd u\ast\dd u\ast\dd u\\
 &=3(\dd u\ast\dd u\ast h)
    +\tfrac12(\dd u\ast\dd u\ast\dd u\ast\dd u).
\end{align*}
The terms involving $D_3$ and $D_4$ give the coefficient
$676-2\cdot308=60$ of $|\dd u\ast\dd u\ast\dd u|^2$.
Substituting and using \eqref{products}, we obtain
\begin{align*}
 F_5={}&2331\langle h\ast h,\dd u\ast\dd u\ast h\rangle
   +\tfrac{777}{2}\langle h\ast h,\dd u\ast\dd u\ast\dd u\ast\dd u\rangle\\
 &-4080\langle U,\dd u\ast\dd u\ast h\rangle
   -680\langle U,\dd u\ast\dd u\ast\dd u\ast\dd u\rangle
   +60|\dd u\ast\dd u\ast\dd u|^2\\
 &+\big(-1260-1848e^u+77|\nabla u|^2\big)\langle \dd u\ast\dd u\ast\dd u,\dd u\ast h\rangle\\
 &-\big(2028+2052e^u+169|\nabla u|^2\big)\langle \dd u\ast\dd u\ast\dd u,J\rangle\\
 &+462|\nabla u|^2|\dd u\ast h|^2
   -1014|\nabla u|^2\langle \dd u\ast h,J\rangle.
\end{align*}

\medskip
\noindent\emph{The term $F_6$.}
By \eqref{def-B},
\begin{align*}
 F_6={}&1674\big\langle
    \underset{A_6}{\underline{\nabla^\circ\big(h\ast h+\tfrac12(\dd u\ast\dd u\ast h)\big)
    -\dd u\ast\big(h\ast h+\tfrac12(\dd u\ast\dd u\ast h)\big)}},
    \dd u\ast U\big\rangle\\
 &+1674\big\langle h\ast h+\tfrac12(\dd u\ast\dd u\ast h),
    \underset{D_6}{\underline{\operatorname{div}(\dd u\ast U)}}\big\rangle.
\end{align*}
To compute $A_6$, we use $\nabla^\circ(h\ast h)=2(h\ast J)$
and apply \eqref{nabla-product} to $\dd u\ast\dd u\ast h$.
This gives
\begin{align*}
 \nabla^\circ(\dd u\ast\dd u\ast h)
 &=2\dd u\ast\big(h+\tfrac12(\dd u\ast\dd u)\big)\ast h
   +\dd u\ast\dd u\ast J\\
 &=2(\dd u\ast h\ast h)+\dd u\ast\dd u\ast\dd u\ast h
   +\dd u\ast\dd u\ast J.
\end{align*}
The terms involving $\dd u\ast h\ast h$ and
$\dd u\ast\dd u\ast\dd u\ast h$ cancel in $A_6$.
Using \eqref{div-du-product}, \eqref{fourth} and \eqref{pde}
to compute $D_6$, we thus obtain
\begin{align*}
 A_6&=2(h\ast J)+\tfrac12(\dd u\ast\dd u\ast J),\\
 D_6&=\tfrac12(\Delta u)U+\dd u\ast\operatorname{div}U
     =3(1-e^u)U+3e^u(\dd u\ast J).
\end{align*}
Substituting $A_6$ and $D_6$ into $F_6$ and using \eqref{products},
we obtain
\begin{align*}
 F_6={}&5022(1-e^u)\langle h\ast h,U\rangle
   +5022e^u\langle h\ast h,\dd u\ast J\rangle\\
 &+3348\langle h\ast J,\dd u\ast U\rangle
   +2511(1-e^u)\langle U,\dd u\ast\dd u\ast h\rangle\\
 &+\tfrac{837}{2}|\nabla u|^2\langle U,\dd u\ast J\rangle
   +\tfrac{2511}{2}e^u|\nabla u|^2\langle \dd u\ast h,J\rangle.
\end{align*}

\medskip
\noindent\emph{The term $F_7$.}
Finally, applying \eqref{def-B} to $F_7$ gives
\begin{align*}
 F_7={}&\big\langle
    \underset{A_7}{\underline{\nabla^\circ\big(h\ast h-2(\dd u\ast J)+\dd u\ast\dd u\ast h\big)
    -\dd u\ast\big(h\ast h-2(\dd u\ast J)+\dd u\ast\dd u\ast h\big)}},\\
 &\qquad-750(\dd u\ast U)+1674(h\ast J)
    +\tfrac{851}{2}(\dd u\ast\dd u\ast J)\big\rangle\\
 &+\big\langle h\ast h-2(\dd u\ast J)+\dd u\ast\dd u\ast h,\\
 &\qquad-750\underset{D_6}{\underline{\operatorname{div}(\dd u\ast U)}}
    +1674\underset{D_7}{\underline{\operatorname{div}(h\ast J)}}
    +\tfrac{851}{2}\underset{D_8}{\underline{\operatorname{div}(\dd u\ast\dd u\ast J)}}\big\rangle.
\end{align*}
To compute $A_7$, we reuse the derivatives of $h\ast h$ and
$\dd u\ast\dd u\ast h$ computed in $F_6$. It remains to compute
$\nabla^\circ(\dd u\ast J)$.
By \eqref{nabla-product} and the definition of $U$,
\begin{align*}
 \nabla^\circ(\dd u\ast J)
 &=\big(h+\tfrac12(\dd u\ast\dd u)\big)\ast J
   +\dd u\ast\big(U+\dd u\ast J+\tfrac12(h\ast h)\big)\\
 &=h\ast J+\tfrac32(\dd u\ast\dd u\ast J)
   +\dd u\ast U+\tfrac12(\dd u\ast h\ast h).
\end{align*}
Substituting the three derivatives into $A_7$ gives
\begin{align*}
 A_7={}&2(h\ast J)-2\big(h\ast J+\tfrac32(\dd u\ast\dd u\ast J)
   +\dd u\ast U+\tfrac12(\dd u\ast h\ast h)\big)\\
 &+2(\dd u\ast h\ast h)+\dd u\ast\dd u\ast\dd u\ast h
   +\dd u\ast\dd u\ast J\\
 &-\dd u\ast\big(h\ast h-2(\dd u\ast J)+\dd u\ast\dd u\ast h\big)\\
 ={}&-2(\dd u\ast U).
\end{align*}
In the second inner product, $D_6$ is the same as in $F_6$.
By \eqref{div-product}, \eqref{div-du-product}, \eqref{fourth}
and \eqref{pde},
\begin{align*}
 D_7&=(\operatorname{div}h)\ast J+h\ast\operatorname{div}J
     =-2(\dd u\ast J)-\dd u\ast\dd u\ast h,\\
 D_8&=(\Delta u)(\dd u\ast J)+\dd u\ast\dd u\ast\operatorname{div}J\\
    &=6(1-e^u)(\dd u\ast J)-\dd u\ast\dd u\ast\dd u\ast\dd u.
\end{align*}
The coefficient of $\dd u\ast J$ in $-750D_6+1674D_7+\tfrac{851}{2}D_8$
is $-2250e^u-3348+2553(1-e^u)=-795-4803e^u$. Hence
\begin{align*}
 -750D_6+1674D_7+\tfrac{851}{2}D_8
 &=-2250(1-e^u)U-(795+4803e^u)(\dd u\ast J)\\
 &\quad-1674(\dd u\ast\dd u\ast h)
    -\tfrac{851}{2}(\dd u\ast\dd u\ast\dd u\ast\dd u).
\end{align*}
In particular, pairing $A_7$ with $1674(h\ast J)$ gives
$-3348\langle h\ast J,\dd u\ast U\rangle$.
Expanding the remaining inner products and using \eqref{products},
we obtain
\begin{align*}
 F_7={}&{-2250}(1-e^u)\langle h\ast h,U\rangle
   -(795+4803e^u)\langle h\ast h,\dd u\ast J\rangle\\
 &-1674\langle h\ast h,\dd u\ast\dd u\ast h\rangle
   -\tfrac{851}{2}\langle h\ast h,\dd u\ast\dd u\ast\dd u\ast\dd u\rangle\\
 &-3348\langle h\ast J,\dd u\ast U\rangle
   +1500|\dd u\ast U|^2\\
 &-2250(1-e^u)\langle U,\dd u\ast\dd u\ast h\rangle
   +\big[4500(1-e^u)-\tfrac{851}{2}|\nabla u|^2\big]\langle U,\dd u\ast J\rangle\\
 &-\tfrac{851}{4}|\nabla u|^2\langle \dd u\ast\dd u\ast\dd u,\dd u\ast h\rangle
   +\tfrac{851}{2}|\nabla u|^2\langle \dd u\ast\dd u\ast\dd u,J\rangle\\
 &-837|\nabla u|^2|\dd u\ast h|^2
   +(\tfrac{2553}{2}-\tfrac{4803}{2}e^u)|\nabla u|^2\langle \dd u\ast h,J\rangle\\
 &+(795+4803e^u)|\nabla u|^2|J|^2.
\end{align*}

\medskip
\noindent\textbf{Collecting the terms involving $h\ast h$.}
The coefficients of $\langle h\ast J,\dd u\ast U\rangle$ in
$F_6$ and $F_7$ are $3348$ and $-3348$, respectively, and thus cancel.
Since neither $F_1$ nor $F_2$ contains $h\ast h$, we need only
consider $F_3,\ldots,F_7$ in the following table.
For each tensor $T$ in the first row, the column below it
gives the coefficient of $\langle h\ast h,T\rangle$ in each summand.
{\small
\setlength{\arraycolsep}{4pt}
\renewcommand{\arraystretch}{1.24}
\[
\begin{array}{c|rrrrr}
 T & U & h\ast h & \dd u\ast J & \dd u\ast\dd u\ast h
 &\dd u\ast\dd u\ast\dd u\ast\dd u\\ \hline
 F_3 &16876 &2606 &4982-4707e^u &40e^u-408 &580\\
 F_4 &2772e^u-14464 &-2318 &4488e^u-4187 &-40e^u-249 &-543\\
 F_5 &0 &0 &0 &2331 &\tfrac{777}2\\
 F_6 &5022(1-e^u) &0 &5022e^u &0 &0\\
 F_7 &-2250(1-e^u) &0 &-795-4803e^u &-1674 &-\tfrac{851}2\\[3pt] \hline
 F &5184 &288 &0 &0 &0
\end{array}
\]
}
The last three columns sum to zero, while the first two give
\[
\begin{aligned}
 16876+(2772e^u-14464)+(5022-2250)(1-e^u)&=5184,\\
 2606-2318&=288.
\end{aligned}
\]
Combining the two surviving terms with $23328|U|^2$ from $F_3$ gives
\[
 23328|U|^2+5184\langle U,h\ast h\rangle+288|h\ast h|^2
 =288|9U+h\ast h|^2.
\]

\medskip
\noindent\textbf{Grouping the terms in $U(\nabla u)$ and
$\dd u\ast\dd u\ast\dd u$.}
By \eqref{products}, $\langle U,\dd u\ast T\rangle
=\langle U(\nabla u),T\rangle$ for every symmetric trace-free
tensor $T$ of rank three. In particular, the terms involving
$\langle U,\dd u\ast\dd u\ast\dd u\ast\dd u\rangle$ in $F_3$
and $F_5$ have combined coefficient $1160-680=480$.
By \eqref{products} and \eqref{comm},
$|\dd u\ast U|^2=|U(\nabla u)|^2$.
Thus the terms quadratic in these two tensors combine to give
\begin{align*}
 &\underset{\text{from }F_5}{\underline{60|\dd u\ast\dd u\ast\dd u|^2}}
 +\underset{\text{from }F_3,F_5}{\underline{480\langle\dd u\ast\dd u\ast\dd u,U(\nabla u)\rangle}}
 +\underset{\text{from }F_7}{\underline{1500|U(\nabla u)|^2}}\\
 &\qquad=60|\dd u\ast\dd u\ast\dd u+4U(\nabla u)|^2
          +540|U(\nabla u)|^2,
\end{align*}
since $480=2\cdot60\cdot4$ and $1500-60\cdot4^2=540$.

The following table gives the coefficients of the remaining
inner products of $\dd u\ast\dd u\ast\dd u$ and $U(\nabla u)$
with $\dd u\ast h$ and $J$.
{\small
\setlength{\arraycolsep}{5pt}
\medmuskip=1.7mu
\renewcommand{\arraystretch}{1.42}
\[
\begin{array}{@{}c|cc|cc@{}}
 &\multicolumn{2}{c|}{\langle\dd u\ast\dd u\ast\dd u,T\rangle}
 &\multicolumn{2}{c}{\langle U(\nabla u),T\rangle}\\
 T &\dd u\ast h&J&\dd u\ast h&J\\ \hline
 F_1&3560&-3560&0&0\\
 F_2&0&-2934e^u&0&0\\
 F_3&0&5588-4666e^u&80e^u-816&9964-9414e^u\\
 F_4&-1831+2108e^u+\tfrac{543}{4}|\nabla u|^2
    &-\tfrac{543}{2}|\nabla u|^2&7232+1386e^u&2772e^u-14464\\
 F_5&-1260-1848e^u+77|\nabla u|^2
    &-2028-2052e^u-169|\nabla u|^2&-4080&0\\
 F_6&0&0&2511(1-e^u)&\tfrac{837}{2}|\nabla u|^2\\
 F_7&-\tfrac{851}{4}|\nabla u|^2&\tfrac{851}{2}|\nabla u|^2
    &-2250(1-e^u)&4500(1-e^u)-\tfrac{851}{2}|\nabla u|^2\\[3pt] \hline
 F&469+260e^u&-9652e^u-15|\nabla u|^2&2597+1205e^u&-11142e^u-7|\nabla u|^2
\end{array}
\]
}
We split the coefficient of $\langle\dd u\ast\dd u\ast\dd u,J\rangle$
as $-9652e^u-15|\nabla u|^2=-7042e^u-(2610e^u+15|\nabla u|^2)$.
We reserve the term with coefficient $-7042e^u$ to pair with
$2934e^u|\dd u\ast\dd u|^2$ from $F_2$ in Young's inequality below.

In the remaining two inner products involving
$\dd u\ast\dd u\ast\dd u$, we write
$\dd u\ast\dd u\ast\dd u
=(\dd u\ast\dd u\ast\dd u+4U(\nabla u))-4U(\nabla u)$
to recover the same tensor as in the square above.
The coefficients of $\langle U(\nabla u),\dd u\ast h\rangle$
and $\langle U(\nabla u),J\rangle$ therefore become
\begin{align*}
 (2597+1205e^u)-4(469+260e^u)&=721+165e^u,\\
 (-11142e^u-7|\nabla u|^2)+4(2610e^u+15|\nabla u|^2)
 &=53|\nabla u|^2-702e^u.
\end{align*}

It remains to collect the quadratic form in $\dd u\ast h$ and $J$.
For instance, the coefficient of $|\nabla u|^2|\dd u\ast h|^2$ is $(352-10e^u)+462-837=-(23+10e^u)$, with contributions
from $F_4$, $F_5$ and $F_7$, respectively.
For the coefficients of $\langle\dd u\ast h,J\rangle$ and $|J|^2$,
we write each contribution as $a+b|\nabla u|^2$.
The last row gives the column sums.
{\small
\setlength{\arraycolsep}{7pt}
\medmuskip=1.7mu
\renewcommand{\arraystretch}{1.42}
\[
\begin{array}{@{}c|cc|cc@{}}
 &\multicolumn{2}{c|}{\langle\dd u\ast h,J\rangle}
 &\multicolumn{2}{c}{|J|^2}\\
 &a&b&a&b\\ \hline
 F_1&32040&0&32040(e^u-1)&0\\
 F_2&-5868e^u&0&0&0\\
 F_3&-25744+5376e^u-480e^{2u}&40e^u
    &29892+11850e^u+28242e^{2u}&-4707e^u\\
 F_4&-5607-24321e^u-5148e^{2u}&1102e^u-\tfrac{947}{4}
    &0&2244e^u-\tfrac{1869}{2}\\
 F_5&0&-1014&0&0\\
 F_6&0&\tfrac{2511}{2}e^u&0&0\\
 F_7&0&\tfrac{2553}{2}-\tfrac{4803}{2}e^u
    &0&795+4803e^u\\[3pt] \hline
 F&689-24813e^u-5628e^{2u}&\tfrac{103}{4}-4e^u
  &-2148+43890e^u+28242e^{2u}&2340e^u-\tfrac{279}{2}
\end{array}
\]
}
Collecting all the terms, we obtain
\begin{equation}\label{collected}
\begin{aligned}
 F={}&288|9U+h\ast h|^2
       +e^u\big(2934|\dd u\ast\dd u|^2-7042\langle\dd u\ast\dd u\ast\dd u,J\rangle\big)\\
 &+60|\dd u\ast\dd u\ast\dd u+4U(\nabla u)|^2+540|U(\nabla u)|^2\\
 &+\big\langle\dd u\ast\dd u\ast\dd u+4U(\nabla u),
 (469+260e^u)(\dd u\ast h)-(2610e^u+15|\nabla u|^2)J\big\rangle\\
 &+\big\langle U(\nabla u),
 (721+165e^u)(\dd u\ast h)+(53|\nabla u|^2-702e^u)J\big\rangle\\
 &+\big[824+8208e^u+240e^{2u}
       -(23+10e^u)|\nabla u|^2\big]|\dd u\ast h|^2\\
 &+\big[689-24813e^u-5628e^{2u}
       +(\tfrac{103}4-4e^u)|\nabla u|^2\big]\langle\dd u\ast h,J\rangle\\
 &+\big[-2148+43890e^u+28242e^{2u}
       +(2340e^u-\tfrac{279}2)|\nabla u|^2\big]|J|^2.
\end{aligned}
\end{equation}

\medskip
\noindent\textbf{Completing the squares.}
We first estimate the two terms in parentheses in the first
line of \eqref{collected}. Since $3521^2<2934\cdot4226$,
\eqref{products}, Young's inequality and \eqref{comm} give
\begin{align*}
 7042\langle\dd u\ast\dd u\ast\dd u,J\rangle
 &=2\cdot3521\langle\dd u\ast\dd u,J(\nabla u)\rangle\\
 &\le2934|\dd u\ast\dd u|^2+4226|J(\nabla u)|^2\\
 &=2934|\dd u\ast\dd u|^2+2113|\nabla u|^2|J|^2.
\end{align*}
After multiplication by $e^u$, their sum is bounded below by
$-2113e^u|\nabla u|^2|J|^2$.

Next, for $s>0$, we use
\[
 s|X|^2+\langle X,Y\rangle
 =s\left|X+\frac{Y}{2s}\right|^2-\frac{|Y|^2}{4s}
 \ge-\frac{|Y|^2}{4s}
\]
first with $s=60$ and $X=\dd u\ast\dd u\ast\dd u+4U(\nabla u)$,
then with $s=540$ and $X=U(\nabla u)$.

To compare the resulting lower bound with the integrand in
\eqref{integral-estimate}, we use \eqref{h-Phi} and write
\begin{align*}
 e^u(\Phi^2-32^2)
 &=\left(7+3e^u+\tfrac14|\nabla u|^2\right)^2-1024e^u\\
 &=49-982e^u+9e^{2u}
 +\tfrac12(7+3e^u)|\nabla u|^2
       +\tfrac1{16}|\nabla u|^4,\\
 7|\dd u\ast h-J|^2+37|J|^2
 &=7|\dd u\ast h|^2-14\langle\dd u\ast h,J\rangle+44|J|^2.
\end{align*}
Keeping the last three terms of \eqref{collected} unchanged,
dropping $288|9U+h\ast h|^2$ and applying the three estimates
above, we obtain
\begin{equation}\label{quadratic-lower-bound}
\begin{aligned}
 &F-e^u(32^2-\Phi^2)\big(7|\dd u\ast h-J|^2+37|J|^2\big)\\
 &\quad\ge
 \big[824+8208e^u+240e^{2u}
      -(23+10e^u)|\nabla u|^2\big]|\dd u\ast h|^2\\
 &\qquad+\big[689-24813e^u-5628e^{2u}
      +(\tfrac{103}4-4e^u)|\nabla u|^2\big]\langle\dd u\ast h,J\rangle\\
 &\qquad+\big[-2148+43890e^u+28242e^{2u}
      +(2340e^u-\tfrac{279}2)|\nabla u|^2\big]|J|^2\\
 &\qquad-2113e^u|\nabla u|^2|J|^2\\
 &\qquad-\underset{s=60}{\underline{\tfrac1{240}}}
   \big|(469+260e^u)(\dd u\ast h)-(2610e^u+15|\nabla u|^2)J\big|^2\\
 &\qquad-\underset{s=540}{\underline{\tfrac1{2160}}}
   \big|(721+165e^u)(\dd u\ast h)+(53|\nabla u|^2-702e^u)J\big|^2\\
 &\qquad+\big[49-982e^u+9e^{2u}
      +\tfrac12(7+3e^u)|\nabla u|^2+\tfrac1{16}|\nabla u|^4\big]\\
 &\qquad\quad{}\times
   \big(7|\dd u\ast h|^2-14\langle\dd u\ast h,J\rangle+44|J|^2\big).
\end{aligned}
\end{equation}
On the right-hand side of \eqref{quadratic-lower-bound}, the
coefficients of $|\dd u\ast h|^2$, $\langle\dd u\ast h,J\rangle$
and $|J|^2$ are polynomials of degree at most two in $e^u$ and
$|\nabla u|^2$. We list them in this order in the table below,
with one row for each monomial.

Only the first term, the two subtracted squares and the final
product in \eqref{quadratic-lower-bound} contribute to the
coefficient of $|\dd u\ast h|^2$. The six entries in the first
column are shown below the corresponding terms in the expansion
\begin{align*}
 &824+8208e^u+240e^{2u}-(23+10e^u)|\nabla u|^2-\tfrac{(469+260e^u)^2}{240}
        -\tfrac{(721+165e^u)^2}{2160}\\
 &\quad+7\bigl[49-982e^u+9e^{2u}
       +\tfrac12(7+3e^u)|\nabla u|^2+\tfrac1{16}|\nabla u|^4\bigr]\\
 &=\underset{\tfrac{2123}{216}}{\underline{\bigl(
   824-\tfrac{469^2}{240}-\tfrac{721^2}{2160}+7\cdot49\bigr)}}
  +\underset{\tfrac{14953}{72}}{\underline{\bigl(
   8208-\tfrac{2\cdot469\cdot260}{240}
       -\tfrac{2\cdot721\cdot165}{2160}-7\cdot982\bigr)}}e^u\\
 &\quad+\underset{\tfrac{419}{48}}{\underline{\bigl(
   240-\tfrac{260^2}{240}-\tfrac{165^2}{2160}+7\cdot9\bigr)}}e^{2u}
  +\underset{\tfrac32}{\underline{\bigl(-23+7\cdot\tfrac72\bigr)}}|\nabla u|^2\\
 &\quad+\underset{\tfrac12}{\underline{\bigl(-10+7\cdot\tfrac32\bigr)}}
   e^u|\nabla u|^2
  +\underset{\tfrac7{16}}{\underline{7\cdot\tfrac1{16}}}|\nabla u|^4.
\end{align*}

Inside each of the two squares in \eqref{quadratic-lower-bound},
the coefficient of $J$ is a linear combination of $e^u$ and
$|\nabla u|^2$. Hence neither square contributes to the other
two entries in the first row, which are $689-14\cdot49=3$ and
$-2148+44\cdot49=8$, respectively.

For the coefficient of $e^u|\nabla u|^2|J|^2$, the cross terms in
$(2610e^u+15|\nabla u|^2)^2$ and $(53|\nabla u|^2-702e^u)^2$
contribute with opposite signs. Adding all five contributions gives
\[
 \underset{\text{from }\eqref{collected}}{\underline{2340}}
 -\underset{\text{Young's inequality}}{\underline{2113}}
 -\underset{s=60}{\underline{\frac{2\cdot2610\cdot15}{240}}}
 +\underset{s=540}{\underline{\frac{2\cdot702\cdot53}{2160}}}
 +\underset{\text{from }44e^u(\Phi^2-32^2)}{\underline{44\cdot\tfrac32}}
 =\tfrac65.
\]
Computing the remaining entries in the same way, we obtain
{\small
\setlength{\arraycolsep}{10pt}
\renewcommand{\arraystretch}{1.57}
\[
\begin{array}{c|rrr}
 &|\dd u\ast h|^2&\langle\dd u\ast h,J\rangle&|J|^2\\ \hline
 1 &\tfrac{2123}{216}&3&8\\
 e^u &\tfrac{14953}{72}&-\tfrac{1978}{5}&682\\
 e^{2u}&\tfrac{419}{48}&\tfrac{33}{4}&\tfrac{261}{10}\\
 |\nabla u|^2&\tfrac32&-\tfrac1{135}&\tfrac{29}{2}\\
 e^u|\nabla u|^2&\tfrac12&-\tfrac{43}{72}&\tfrac65\\
 |\nabla u|^4&\tfrac7{16}&-\tfrac78&\tfrac{553}{1080}
\end{array}
\]
}
For each row $(a,b,c)$ we use the identity
\begin{align*}
 &a|\dd u\ast h|^2+b\langle\dd u\ast h,J\rangle+c|J|^2\\
 &\quad=\big(a-\tfrac{|b|}{2}\big)|\dd u\ast h|^2
       +\big(c-\tfrac{|b|}{2}\big)|J|^2
       +\tfrac{|b|}{2}|\dd u\ast h\pm J|^2,
\end{align*}
with the plus sign for the rows $1$ and $e^{2u}$, where $b>0$,
and the minus sign for the other four rows, where $b<0$.
In particular, the first row contributes
$(8-\tfrac32)|J|^2=\tfrac{13}{2}|J|^2$
outside the square. Summing the six rows with their
respective monomial factors gives
\begin{equation}\label{matrix-bound}
\begin{aligned}
 &F-e^u(32^2-\Phi^2)\big(7|\dd u\ast h-J|^2+37|J|^2\big)\\
 &\quad\ge
 \big[\tfrac{1799}{216}
      +\tfrac{3557}{360}e^u+\tfrac{221}{48}e^{2u}
      +(\tfrac{202}{135}+\tfrac{29}{144}e^u)
       |\nabla u|^2\big]|\dd u\ast h|^2\\
 &\qquad+\big[\tfrac{13}2
      +\tfrac{2421}5e^u+\tfrac{879}{40}e^{2u}
      +(\tfrac{1957}{135}+\tfrac{649}{720}e^u)
       |\nabla u|^2
      +\tfrac{161}{2160}|\nabla u|^4\big]|J|^2\\
 &\qquad+\big(\tfrac32+\tfrac{33}8e^{2u}\big)|\dd u\ast h+J|^2\\
 &\qquad+\big[\tfrac{989}5e^u
      +(\tfrac1{270}+\tfrac{43}{144}e^u)|\nabla u|^2
      +\tfrac7{16}|\nabla u|^4\big]|\dd u\ast h-J|^2\\
 &\quad\ge\tfrac{13}2|J|^2.
\end{aligned}
\end{equation}

Finally, multiplying \eqref{matrix-bound} by $e^{-u}$ and
integrating over $\sph$, we obtain
\begin{align*}
 &\int_{\sph}(\Phi^2-32^2)
   \big(7|\dd u\ast h-J|^2+37|J|^2\big)\,\dd\omega_{g_0}\\
 &\qquad\ge
 \frac{13}{2}\int_{\sph}e^{-u}|J|^2\,\dd\omega_{g_0}
 -\int_{\sph}e^{-u}F\,\dd\omega_{g_0}\\
 &\qquad=
 \frac{13}{2}\int_{\sph}e^{-u}|J|^2\,\dd\omega_{g_0},
\end{align*}
where the last equality follows from \eqref{weighted-zero-F}.
This proves \eqref{integral-estimate}.
\end{proof}

\section{The trace-free Hessian and circular means}\label{sec:comparison}

Recall that $v=e^{-u/2}$ and set $M_v:=\max_{\sph}v$. Since $\min_{\sph}e^u=M_v^{-2}$, Proposition~\ref{general-lower} is equivalent to $M_v<\sqrt{20}$. First of all, we need to control the weighted trace-free Hessian $h=-2(\nabla^2v)^\circ/v$, which gives the estimates for $v$ along geodesics and for its circular means.

\subsection{The trace-free Hessian and pointwise estimates for \texorpdfstring{$v$}{v}}

By \eqref{pde},
\begin{equation}\label{eq:v-equation}
  \Delta\log v=3(v^{-2}-1),\qquad
  v\Delta v-|\nabla v|^2+3v^2=3.
\end{equation}
Since $v^{-2}=e^u$, the identities in \eqref{center} is equivalent to 
\begin{equation}\label{eq:v-moments}
  \int_{\sph}v^{-2}\,\dd\omega_{g_0}=1,\qquad
  \int_{\sph}\xi v^{-2}\,\dd\omega_{g_0}
  =\int_{\sph}\xi\log v\,\dd\omega_{g_0}=0.
\end{equation}
Denote the spherical average of $\log v$ by
\[
 L:=\int_{\sph}\log v\,\dd\omega_{g_0}.
\]
The Green representation of the first equation in
\eqref{eq:v-equation} is
\begin{equation}\label{eq:green-log}
  \log v(x)-L
  =3\int_{\sph}\left(1+\log\frac{1-x\cdot y}{2}\right)
       \frac{\dd\omega_{g_0}(y)}{v(y)^2}.
\end{equation}

Recall from \eqref{h-Phi} that $h=-2(\nabla^2v)^\circ/v$.
We use $g_0$ to identify symmetric two-tensors with self-adjoint
endomorphisms and write $I$ for the identity.

\begin{lemma}\label{lem:representation}
For every unit vector $X\in T_x\sph$,
\begin{equation}\label{eq:representation}
  h_x(X,X)=12\int_{\sph}\frac{(X\cdot y)^2}{1-x\cdot y}
                   \frac{\dd\omega_{g_0}(y)}{v(y)^2}-6.
\end{equation}
In particular, $-6I<h<6I$.
\end{lemma}

\begin{proof}
By rotation, take $x=(0,0,1)$ and $X=(1,0,0)$. In stereographic
coordinates, with $\dd A$ denoting Euclidean area,
\[
  y=\frac{(2\operatorname{Re}z,2\operatorname{Im}z,1-|z|^2)}{1+|z|^2},
  \qquad \dd\omega_{g_0}=\frac{\dd A}{\pi(1+|z|^2)^2}.
\]
Let $h_{ij}$ be the components of $h$ in the real and imaginary
coordinate directions. Since $h$ is trace-free, \eqref{divh} becomes
\[
  \tfrac14\partial_{\bar z}(h_{11}-ih_{12})
  =\frac{4(\log v)_z}{(1+|z|^2)^2}.
\]
To cancel the term on the right, define the complex-valued function
\[
  F(z)=\frac{h_{11}-ih_{12}}{4z}
       -\frac{4\bar z\,(\log v)_z}{z(1+|z|^2)}
  \qquad (z\ne0).
\]
Since $\partial_{\bar z}(\bar z/(1+|z|^2))=(1+|z|^2)^{-2}$ and
$\Delta=(1+|z|^2)^2\partial_z\partial_{\bar z}$,
\eqref{eq:v-equation} gives
\[
  \partial_{\bar z}F
  =-\frac{4\bar z}{z(1+|z|^2)}(\log v)_{z\bar z}
  =\frac{12\bar z(1-v^{-2})}{z(1+|z|^2)^3}.
\]

For $0<\varepsilon<1$, apply Stokes' theorem to $F\,\dd z$ on the
annulus $\varepsilon<|z|<1/\varepsilon$. Since
$\dd(F\,\dd z)=\partial_{\bar z}F\,\dd\bar z\wedge\dd z
=2i\,\partial_{\bar z}F\,\dd A$, we obtain the Cauchy--Green formula
\[
  \frac1\pi\int_{\varepsilon<|z|<1/\varepsilon}
        \partial_{\bar z}F\,\dd A
  =\frac1{2\pi i}\left(
      \int_{|z|=1/\varepsilon}F\,\dd z
      -\int_{|z|=\varepsilon}F\,\dd z\right).
\]
Smoothness in the coordinate $1/z$ gives $h_{ij}=O(|z|^{-4})$
and $(\log v)_z=O(|z|^{-2})$ at infinity. Thus $F=O(|z|^{-4})$
and the outer integral is $O(\varepsilon^3)$. Near zero,
\[
  F(z)=\frac{(h_{11}-ih_{12})(0)}{4z}+O(1),
  \qquad
  \frac1{2\pi i}\int_{|z|=\varepsilon}F\,\dd z
  =\frac{(h_{11}-ih_{12})(0)}4+O(\varepsilon).
\]
As $|\partial_{\bar z}F|\le C(1+|z|^2)^{-3}$ for $z\ne0$,
dominated convergence now gives
\[
  -\frac{(h_{11}-ih_{12})(0)}4
  =12\int_{\sph}\frac{\bar z}{z(1+|z|^2)}
       (1-v^{-2})\,\dd\omega_{g_0}.
\]
Since $\bar z/z=e^{-2i\arg z}$, the kernel has zero angular mean.
Taking real parts and using $h_{11}(0)=4h_x(X,X)$ gives
\[
  h_x(X,X)=12\int_{\sph}\operatorname{Re}
  \frac{\bar z}{z(1+|z|^2)}\,\frac{\dd\omega_{g_0}(y)}{v(y)^2}.
\]
Now \eqref{eq:representation} follows from \eqref{eq:v-moments} and
\[
  \operatorname{Re}\frac{\bar z}{z(1+|z|^2)}
  =\frac{(X\cdot y)^2}{1-x\cdot y}-\frac{1+x\cdot y}{2}.
\]
The integral in \eqref{eq:representation} is strictly positive
since $X\cdot y$ vanishes only on a great circle. Hence $h>-6I$.
The two eigenvalues of $h$ sum to zero, so $h<6I$ as well.
\end{proof}

Recall that $\Phi=\Delta v+10v=7v+(3+|\nabla v|^2)/v$.
We use $\Phi+2v$ to control growth along gradient curves and
$\Phi$ itself to bound $|\nabla v|$.

\begin{lemma}\label{lem:Psi}
We have
\begin{equation}\label{eq:grad-Psi}
\begin{aligned}
  \nabla(\Phi+2v)&=(6I-h)\nabla v,\\
  (\Delta-2)(\Delta+12)v
  &=\frac{12}{v}+\left(\tfrac12|h|^2-36\right)v<\frac{12}{v}.
\end{aligned}
\end{equation}
Thus $\Phi+2v$ increases strictly along every nonconstant integral
curve of $\nabla v$. Moreover,
\begin{equation}\label{eq:global-gradient}
  |\nabla v|^2\le(M_v-v)\left(7v-\frac{3}{M_v}\right),
  \qquad v\ge\frac{3}{7M_v}.
\end{equation}
\end{lemma}

\begin{proof}
Since $\Phi+2v=(\Delta+12)v$ and
$(\Delta-2)(\Phi+2v)=\Delta\Phi-24v$, the identities follow from
\eqref{grad-Phi} and \eqref{lap-Phi} with $\nabla u=-2\nabla v/v$.
Lemma~\ref{lem:representation} gives $6I-h>0$ and $|h|^2<72$. Thus
\begin{align*}
    \langle \nabla (\Phi+2v),\nabla v\rangle=(6I-h)(\nabla v,\nabla v)>0\quad\text{if }\nabla v\ne0,
\end{align*}
which yields the monotonicity and the strict inequality.

At a maximum of $\Phi$, Lemma~\ref{positive} gives $\nabla v=0$
and $1\le v\le M_v$. Since $7v+3/v$ is increasing for $v\ge1$,
\[
  7v+\frac{3+|\nabla v|^2}{v}=\Phi\le 7M_v+\frac{3}{M_v}
  \quad\text{on }\sph.
\]
Rearranging gives the gradient bound in \eqref{eq:global-gradient}.
Since $M_v\ge1$, its right-hand side is nonnegative only for
$3/(7M_v)\le v\le M_v$.
\end{proof}

\subsection{Comparison along geodesics}

For fixed $p\in\sph$, write
\[
  \theta(x)=\operatorname{dist}(p,x),\qquad
  a(x)=\sin^2(\theta(x)/2)=\frac{1-p\cdot x}{2}.
\]

\begin{lemma}\label{lem:geodesic}
Let $p$ be a critical point of $v$ and $s=v(p)$. Define
\begin{equation}\label{eq:radial-inner}
 L_s(a)=
 \begin{cases}
 s+\left(\dfrac1{3s}-s\right)a(3-4a)^2,&0\le a\le1/4,\\[3pt]
 \dfrac{a(3-4a)^2}{3s},&1/4<a\le3/4.
 \end{cases}
\end{equation}
Then
\begin{equation}\label{eq:radial-outer}
 v(x)\ge L_s(a)
 \qquad 0\le a\le3/4.
\end{equation}
If $s\le1$, then
\begin{equation}\label{eq:radial-upper}
  v(x)\le U_s(a):=s+\frac{3(s+1/s)a}{1-4a/3}
  \qquad 0\le a<3/4.
\end{equation}
\end{lemma}

\begin{proof}
Let $\theta$ denote the distance along a unit-speed geodesic
starting at $p$ (it means that $\nabla_{\partial_{\theta}}\partial_{\theta}=0$), and use dots for differentiation with respect
to $\theta$. Since $p$ is a critical point of $v$, we have
$v(0)=s$ and $\dot{v}(0)=0$.

\medskip
\textbf{Lower bound.}
Writing $h_{\theta\theta}$ for the value of $h$ on the unit
tangent to the geodesic, the identity
$h=-2(\nabla^2v)^\circ/v$ gives
\[
 2\ddot{v}=\Delta v-vh_{\theta\theta}.
\]
Hence, by \eqref{eq:v-equation} and $h<6I$,
\begin{align*}
 2v\ddot{v}-(\dot{v})^2+9v^2-3
 =|\nabla v|^2-(\dot{v})^2+(6-h_{\theta\theta})v^2\ge0.
\end{align*}
Equivalently,
\[
 \ddot{(\sqrt v)}+\frac94\sqrt v-\frac{3}{4v^{3/2}}\ge0.
\]
To make better use of this inequality, we consider the following auxiliary function:
\[
 q(\theta)=\sqrt{v(\theta)}
 \exp\left(\frac{i\sqrt3}{2}
       \int_0^\theta\frac{\dd r}{v(r)}\right).
\]
Since
$
 \frac{\dot{q}}q=\frac{\dot{v}+i\sqrt3}{2v},
$
direct differentiation gives
\[
 \frac{\ddot{q}}{q}+\frac94
 =\frac{2v\ddot{v}-(\dot{v})^2+9v^2-3}{4v^2}\ge0.
\]
In particular, $\ddot{q}/q$ is real. Moreover,
\[
 q(0)=\sqrt s,\qquad \dot{q}(0)=\frac{i\sqrt3}{2\sqrt s}.
\]

We compare $\operatorname{Re}q$ and $\operatorname{Im}q$
with the solutions of $\ddot{g}+\tfrac94g=0$ having the same
initial data, namely
\[
 \sqrt s\cos\frac{3\theta}{2}
 \quad\text{and}\quad
 \frac1{\sqrt{3s}}\sin\frac{3\theta}{2},
\]
respectively. In either comparison, write $f$ for $\operatorname{Re}q$ or $\operatorname{Im}q$ and $g$ for its comparison
function. Since $\ddot{q}=\frac{\ddot{q}}{q}\cdot q$ and $\ddot{q}/q\in \mathbb{R}$, taking the real or imaginary part gives $\ddot{f}=\frac{\ddot{q}}{q}f$. As long as $f$ and $g$ are positive, we have
\[
\frac{d}{d\theta}{(g\dot{f}-\dot{g}f)}
 =g\left(\ddot{f}+\tfrac94f\right)
 =gf\left(\frac{\ddot{q}}{q}+\frac94\right)\ge0.
\]
Since the initial data agree, $g\dot{f}-\dot{g}f$ vanishes at zero.
It follows that
\[
 \dot{\left(\frac fg\right)}\ge0,\qquad
 \lim_{\theta\downarrow0}\frac{f(\theta)}{g(\theta)}=1.
\]
Thus $f\ge g$ as long as both are positive. In particular,
$f$ cannot vanish before the first positive zero of $g$.
By continuity, we obtain
\begin{align*}
 \operatorname{Re}q
 \ge\sqrt s\cos\frac{3\theta}{2}\quad
 0\le\theta\le\pi/3,\qquad
 \operatorname{Im}q
 \ge\frac1{\sqrt{3s}}\sin\frac{3\theta}{2}\quad
 0\le\theta\le2\pi/3.
\end{align*}

Since $v=|q|^2$, squaring and adding the two inequalities gives
\[
 v\ge s\cos^2\frac{3\theta}{2}
       +\frac1{3s}\sin^2\frac{3\theta}{2}
 \qquad (0\le\theta\le\pi/3).
\]
On the larger interval $0\le\theta\le2\pi/3$, the second
inequality alone gives
\[
 v\ge\frac1{3s}\sin^2\frac{3\theta}{2}.
\]
Now \eqref{eq:radial-outer} follows from
\[
 a=\sin^2\frac\theta2,\qquad
 \sin^2\frac{3\theta}{2}=a(3-4a)^2,
\]
since $\theta=\pi/3$ and $2\pi/3$ correspond to
$a=1/4$ and $3/4$, respectively.

\medskip
\textbf{Upper bound.}
Suppose $s\le1$. To control $v$ along the geodesic using
the full gradient, set
\[
 w(\theta)=s+\int_0^\theta|\nabla v|(r)\,\dd r.
\]
Then $\dot{w}=|\nabla v|$ and $v\le w$, since $\dot{v}\le|\nabla v|$. By \eqref{eq:grad-Psi} and $-6I<h<6I$,
\[
 \nabla(\Phi-4v)=-h(\nabla v),\qquad
 |\nabla(\Phi-4v)|\le6|\nabla v|.
\]
Since $\Phi(p)=7s+3/s$, integration along the geodesic gives
\begin{align*}
 \Phi-4v
 \le 3s+\frac3s
      +6\int_0^\theta|\nabla v|(r)\,\dd r=3\left(2w+\frac1s-s\right).
\end{align*}
Using the definition of $\Phi$, we obtain
\begin{align*}
 (\dot{w})^2
 &=|\nabla v|^2=v(\Phi-7v)-3\\
 &\le3v\left(2w-v+\frac1s-s\right)-3\\
 &\le3w^2+3w\left(\frac1s-s\right)-3\\
 &=3(w-s)(w+1/s),
\end{align*}
where we used $v(2w-v)=w^2-(w-v)^2\le w^2$ and
$1/s-s\ge0$.

We next verify that $U_s(a)$ satisfies the reverse
differential inequality. Since $(\dot{a})^2=a(1-a)$,
\[
 \left(\dot{U}_s(a)\right)^2
 =\frac{9(s+1/s)^2a(1-a)}{(1-4a/3)^4}.
\]
Consequently, for $0<a<3/4$,
\[
 \frac{\bigl(\dot{U}_s(a)\bigr)^2}
      {3(U_s(a)-s)(U_s(a)+1/s)}
 =\frac{1-a}{(1-4a/3)^2(1+5a/3)}>1,
\]
since
\[
 (1-4a/3)^2(1+5a/3)
 =1-a-\frac8{27}a^2(9-10a)<1-a.
\]

Both $w$ and $U_s(a)$ are nondecreasing and have initial
value $s$. Separating variables on the intervals where they
exceed $s$, we obtain
\[
 \int_s^{w(\theta)}
 \frac{\dd t}{\sqrt{3(t-s)(t+1/s)}}
 \le\theta\le
 \int_s^{U_s(a)}
 \frac{\dd t}{\sqrt{3(t-s)(t+1/s)}}.
\]
The integrand has an integrable singularity at $s$ and is
strictly positive for $t>s$. Hence $w(\theta)\le U_s(a)$,
and \eqref{eq:radial-upper} follows from $v\le w$.
\end{proof}
\subsection{A comparison principle for circular means}

Fix any $p\in\sph$ and let $\phi$ denote the longitude about $p$.
For a continuous function $F$ on $\sph$, define its circular mean
about $p$ by
\[
  \bar F(a)=\frac{1}{2\pi}\int_0^{2\pi}F(a,\phi)\,\dd\phi,
  \qquad 0<a<1,
\]
with $\bar F(0)=F(p)$ and $\bar F(1)=F(-p)$.
Since $\dd\omega_{g_0}=(2\pi)^{-1}\,\dd a\,\dd\phi$, we have
\[
  \int_{\sph}F\,\dd\omega_{g_0}=\int_0^1\bar F(a)\,\dd a,\qquad
  L=\int_0^1\overline{\log v}(a)\,\dd a.
\]
For smooth $F$, circular averaging commutes with $\Delta$
by rotational invariance. Since
\[
 \frac{\dd a}{\dd\theta}=\frac12\sin\theta,
 \qquad \sin^2\theta=4a(1-a),
\]
we have
\[
 \overline{\Delta F}
 =\Delta\bar F
 =\frac1{\sin\theta}
   \partial_\theta\bigl(\sin\theta\,\partial_\theta\bar F\bigr)
 =\bigl(a(1-a)\bar F'\bigr)',
\]
where primes denote differentiation with respect to $a$, i.e., $'=\frac{d}{da}$.
Accordingly, we write
\[
 Df=\bigl(a(1-a)f'\bigr)',
 \qquad \mathcal L=(D-2)(D+12).
\]

Since $|\partial_\theta\bar F|$ is bounded,
\[
 a(1-a)\bar F'(a)
 =\frac12\sin\theta\,\partial_\theta\bar F
\]
vanishes at both poles. Integrating
$D\bar F=\overline{\Delta F}$ from $0$ to $a$ gives
\[
 a(1-a)\bar F'(a)
 =\int_0^a\overline{\Delta F}(t)\,\dd t=a\int_0^1\overline{\Delta F}(ta)\,\dd t.
\]
Dividing by $a$ and letting $a\downarrow0$, we obtain
\[
 \bar F'(0)=\Delta F(p).
\]
The integral identity above shows that $\bar F$ is $C^{k+1}$ up to
$a=0$ whenever $\overline{\Delta F}$ is $C^k$ there. Starting from
continuity, induction on $k$ for all smooth $F$ gives smoothness at
$a=0$. Replacing $p$ by $-p$ gives smoothness at $a=1$.

If $p$ is a critical point of $v$ and $s=v(p)$, then
$\Delta v(p)=3/s-3s$ by \eqref{eq:v-equation}. Averaging the
second line of \eqref{eq:grad-Psi} and using the initial values gives
\begin{equation}\label{eq:circular}
  \op\bar v\le 12\,\overline{v^{-1}},
  \qquad \bar v(0)=s,\qquad \bar v'(0)=\Delta v(p) =3/s-3s.
\end{equation}
We will use the following lemma to bound $\bar v$ and $s\bar v$
from above by polynomials in Sections~\ref{sec:mean} and~\ref{sec:cap},
respectively. The polynomial may have a larger initial slope.

\begin{lemma}\label{lem:comparison}
Let $0<c\le1/2$ and $d\in C^\infty([0,c])$. If
\[
 d(0)=0,\qquad d'(0)\ge0,\qquad \op d\ge-2d'(0),
\]
then $d\ge0$ on $[0,c]$.
\end{lemma}

\begin{proof}
Set $e=(D+12)d$. Since $d(0)=0$ and $\op=(D-2)(D+12)$,
we have
\[
 e(0)=d'(0)\ge0,\qquad
 De\ge2\bigl(e-e(0)\bigr).
\]

We first show that $e$ is nondecreasing.
By the definition of $D$, we can get
$e'(0)=De(0)\ge0$.
Suppose that $e'$ attains a negative minimum at
$b\in[0,c]$. Then $b>0$, and for every $0<t\le b$,
\[
 e(t)-e(0)=\int_0^t e'(a)\,\dd a>te'(b),
\]
where the strict inequality follows from continuity
and $e'(0)>e'(b)$.
Integrating $De\ge2(e-e(0))$ over $[0,b]$, we obtain
\begin{align*}
 b(1-b)e'(b)
 &\ge2\int_0^b\bigl(e(t)-e(0)\bigr)\,\dd t\\
 &>2e'(b)\int_0^b t\,\dd t
 =b^2e'(b).
\end{align*}
Thus $b(1-2b)e'(b)>0$, contradicting $b\le1/2$
and $e'(b)<0$. Hence $e'\ge0$ on $[0,c]$.

We now show that $d\ge0$. Let $b$ be a minimum point
of $d$ on $[0,c]$, so that $d(b)\le d(0)=0$.
Multiplying $(D+12)d=e$ by $2d'$ gives
\[
 2ed'
 =\bigl(a(1-a)(d')^2+12d^2\bigr)'
   +(1-2a)(d')^2.
\]
Integrating over $[0,b]$ and using $d(0)=0$, we obtain
\begin{align*}
 2\int_0^b ed'\,\dd a
 &=b(1-b)d'(b)^2+12d(b)^2
   +\int_0^b(1-2a)(d')^2\,\dd a\\
 &\ge12d(b)^2,
\end{align*}
since $b\le1/2$.

On the other hand, since $d-d(b)\ge0$ on $[0,b]$,
integration by parts gives
\begin{align*}
 2\int_0^b ed'\,\dd a
 &=2\int_0^b e\bigl(d-d(b)\bigr)'\,\dd a\\
 &=2e(0)d(b)
   -2\int_0^b e'\bigl(d-d(b)\bigr)\,\dd a\\
 &\le0,
\end{align*}
where we used $e(0)\ge0$, $e'\ge0$ and $d(b)\le0$.
Consequently, $12d(b)^2\le0$, so $d(b)=0$.
This proves that $d\ge0$ on $[0,c]$.
\end{proof}

\section{Bounds for the average of \texorpdfstring{$\log v$}{log v}}\label{sec:mean}

We bound $L$ from below using a maximum point of $v$ and from
above using a local minimum $p$. We will prove
\begin{equation}\label{eq:lower-mean}
 M_v\ge\sqrt{20}\ \Longrightarrow\ L>0.6746,\qquad
 v(p)\ge0.285\ \Longrightarrow\ L<0.670.
\end{equation}
Thus if $M_v\ge\sqrt{20}$, every local minimum $p$ of $v$ satisfies $v(p)<0.285$.

 To check the
logarithmic bounds below, write $r=(x-1)/(x+1)$ for $1\le x\le2$.
The Taylor expansion of $\log((1+r)/(1-r))$ gives
\begin{equation}\label{eq:log-remainder}
 0\le\log x-2\sum_{i=0}^n\frac{r^{2i+1}}{2i+1}
 \le\frac{2r^{2n+3}}{(2n+3)(1-r^2)}.
\end{equation}
For $n=7$ the error is less than $1.1\cdot10^{-9}$ since $r\le1/3$.
For other positive arguments we first remove powers of two.

\subsection{Two integral estimates}

Choose $p_{\max}\in\sph$ with $v(p_{\max})=M_v$ and take circular means
about $p_{\max}$. By \eqref{eq:v-moments}, we have
\[
 \int_{\sph}\frac{p_{\max}\cdot x}{v(x)^2}\,\dd\omega_{g_0}(x)=0.
\]
Thus, taking $x=p_{\max}$ in \eqref{eq:green-log}, we may
replace $-\log(1-p_{\max}\cdot x)$ by the nonnegative weight
$-\log(1-p_{\max}\cdot x)-p_{\max}\cdot x$. Since $p_{\max}\cdot x=1-2a$,
we obtain
\[
 L=\log M_v-3(1-\log2)
   +3\int_0^1\bigl(-\log(2a)+2a-1\bigr)
     \overline{v^{-2}}(a)\,\dd a.
\]

Splitting the integral at the equator $a=1/2$ and replacing
$a$ by $1-a$ on $[1/2,1]$ gives
\begin{equation}\label{eq:hemisphere-sum}
\begin{aligned}
 L={}&\log M_v-3(1-\log2)\\
 &+3\int_0^{1/2}\eta_+(a)\overline{v^{-2}}(a)\,\dd a
  +3\int_0^{1/2}\eta_-(a)\overline{v^{-2}}(1-a)\,\dd a,
\end{aligned}
\end{equation}
where
\[
 \eta_+(a)=-\log(2a)+2a-1,\qquad
 \eta_-(a)=1-2a-\log(2-2a).
\]
Both weights are nonnegative by $-\log(1-t)\ge t$ for $t<1$,
and the logarithmic singularity of $\eta_+$ at zero is integrable.

The mean $\overline{v^{-2}}(1-a)$ about $p_{\max}$ is the mean at $a$
about $-p_{\max}$. We can therefore estimate both integrals in the same way.
Fix either pole and take all circular means about that pole.
Averaging the first equation in
\eqref{eq:v-equation} gives
\[
 \bigl(a(1-a)(\overline{\log v})'\bigr)'=3(\overline{v^{-2}}-1).
\]
Since $\overline{\log v}$ is smooth at $a=0$, integration from $0$
to $a$ yields
\begin{align}\label{Sec 5 f-1}
 (\overline{\log v})'(a)
 =-\frac{3}{1-a}+\frac{3}{a(1-a)}\int_0^a \overline{v^{-2}}(r)\,\dd r
 \qquad0<a\le1/2.
\end{align}

For the second integration, we choose $b_0=1/400$ to control
the ratio $\eta_+/\eta_-$ on $[b_0,1/2)$ in
Lemma~\ref{lem:hemisphere-weights}. Set
\[
 \rho(a)=\left(\frac{1-b_0}{1-a}\right)^6,\qquad
 (\mathcal{T}f)(a)=
 \begin{cases}
  0, & 0\le a\le b_0,\\[4pt]
  \displaystyle
  \rho(a)\int_{b_0}^a
  \frac{\int_0^t f(r)\,\dd r}{t(1-t)}\,\dd t,
  & b_0<a\le1/2.
 \end{cases}
\]
For $b_0\le a\le1/2$, integrating from $b_0$ to $a$ in \eqref{Sec 5 f-1} and using
$\overline{\log v}(b_0)\le\log M_v$, we obtain
\begin{align*}
 \overline{\log v}(a)
 &=\overline{\log v}(b_0)+3\log\frac{1-a}{1-b_0}
   +3\int_{b_0}^a
    \frac{\int_0^t \overline{v^{-2}}(r)\,\dd r}{t(1-t)}\,\dd t\\
 &\le\log M_v-\frac12\log\rho(a)
    +\frac{3(\mathcal{T}\overline{v^{-2}})(a)}{\rho(a)}.
\end{align*}
Jensen's inequality and
$e^{-t}\ge1-t$ give
\[
 M_v^2\overline{v^{-2}}
 \ge M_v^2e^{-2\overline{\log v}}
 \ge\rho\exp\left(-\frac{6\mathcal{T}\overline{v^{-2}}}{\rho}\right)
 \ge\rho-6\mathcal{T}\overline{v^{-2}}.
\]
For $0\le a\le b_0$, the same inequality holds since
$\mathcal{T}\overline{v^{-2}}=0$ and $M_v^2\overline{v^{-2}}\ge1\ge\rho$. Thus
\[
 M_v^2\overline{v^{-2}}+6\mathcal{T}\overline{v^{-2}}\ge\rho,
 \qquad 0\le a\le1/2.
\]

We next use this inequality once more to eliminate $\mathcal{T}\overline{v^{-2}}$
after integration against a suitable weight.

\begin{lemma}\label{lem:hemisphere}
Suppose $M_v\ge\sqrt{20}$. Let $\eta$ be a nonnegative integrable
function on $[0,1/2]$ such that
\[
 \int_0^{1/2}\eta(a)(\mathcal{T}f)(a)\,\dd a
 \le\frac{10}{3}\int_0^{1/2}\eta(a)f(a)\,\dd a
\]
for every bounded measurable $f\ge0$ on $[0,1/2]$.
For circular means about either $p_{\max}$ or $-p_{\max}$,
we have
\begin{equation}\label{eq:test-pairing}
 M_v^2\int_0^{1/2}\eta \overline{v^{-2}}\,\dd a
 \ge\int_0^{1/2}\eta\rho\,\dd a
   -\frac6{M_v^2}\int_0^{1/2}\eta\,\mathcal{T}\rho\,\dd a.
\end{equation}
\end{lemma}

\begin{proof}
To obtain an upper bound for $\mathcal{T}\overline{v^{-2}}$, we write the preceding
pointwise inequality as an equality with a nonnegative remainder,
\[
 M_v^2\overline{v^{-2}}+6\mathcal{T}\overline{v^{-2}}=\rho+f,\qquad f\ge0.
\]
Since $\overline{v^{-2}}$ and $\rho$ are bounded and $\mathcal{T}$ preserves boundedness,
$f$ is bounded as well. Moreover, $\mathcal{T}\overline{v^{-2}}\ge0$ gives
$M_v^2\overline{v^{-2}}\le\rho+f$. Applying $\mathcal{T}$ to both sides yields
\[
 M_v^2\mathcal{T}\overline{v^{-2}}\le \mathcal{T}\rho+\mathcal{T}f.
\]
Substituting this bound into the equality above, we obtain
\begin{align*}
 M_v^2\overline{v^{-2}}
 =\rho+f-6\mathcal{T}\overline{v^{-2}}\ge\rho-\frac6{M_v^2}\mathcal{T}\rho
     +f-\frac6{M_v^2}\mathcal{T}f.
\end{align*}

The contribution of the last two terms is nonnegative
after integration against $\eta$. Indeed, by the hypothesis
on $\eta$ and $M_v^2\ge20$,
\begin{align*}
 \int_0^{1/2}\eta\left(f-\frac6{M_v^2}\mathcal{T}f\right)\,\dd a
 \ge\left(1-\frac{20}{M_v^2}\right)
      \int_0^{1/2}\eta f\,\dd a\ge0.
\end{align*}
Integrating the preceding pointwise inequality against $\eta$
therefore proves \eqref{eq:test-pairing}.
\end{proof}

\begin{lemma}\label{lem:hemisphere-weights}
For every bounded measurable $f\ge0$ on $[0,1/2]$, we have
\[
 \int_0^{1/2}\eta_\pm \mathcal{T}f\,\dd a
 \le\frac{10}{3}\int_0^{1/2}\eta_\pm f\,\dd a,
 \qquad
 \int_0^{1/2}(\eta_++\eta_-)\rho\,\dd a>0.742.
\]
\end{lemma}

\begin{proof}
We first focus on the second integral inequality.
Integration by parts, followed by the substitution
$t=(1-a)^{-1}$, gives
\begin{align*}
 \int_0^{1/2}\frac{\eta_\pm(a)}{(1-a)^6}\,\dd a
 =\frac15\int_0^{1/2}
   (-\eta_\pm'(a))\big((1-a)^{-5}-1\big)\,\dd a=\begin{cases}
    \dfrac5{12}+\dfrac{\log2}{5}, & (+),\\[5pt]
    \dfrac3{50}+\dfrac{\log2}{5}, & (-).
   \end{cases}
\end{align*}
The boundary terms vanish since $\eta_\pm(1/2)=0$ and
$\eta_\pm(a)((1-a)^{-5}-1)=O(a|\log a|)$ as $a\downarrow0$.
Recalling that $b_0=1/400$, we obtain
\[
 \int_0^{1/2}\eta_+\rho\,\dd a<1,\qquad
 \int_0^{1/2}\eta_-\rho\,\dd a<\frac15,
\]
and
\[
 \int_0^{1/2}(\eta_++\eta_-)\rho\,\dd a
 =(1-b_0)^6\left(\frac{143}{300}+\frac25\log2\right)>0.742.
\]

We next establish the weighted estimate for $\mathcal{T}$.
For $\eta=\eta_+$ or $\eta_-$, Tonelli's theorem gives
\begin{align*}
 \int_0^{1/2}\eta \mathcal{T}f\,\dd a
 &=\int_{b_0}^{1/2}\eta(a)\rho(a)
   \int_{b_0}^a\frac{\int_0^t f(r)\,\dd r}{t(1-t)}
   \,\dd t\,\dd a\\
 &=\int_{b_0}^{1/2}
   \frac{\int_0^t f(r)\,\dd r}{t(1-t)}
   \left(\int_t^{1/2}\eta(a)\rho(a)\,\dd a\right)\dd t.
\end{align*}

To estimate the inner integral, we compare the weighted
averages of $\eta\rho/(1+8a)$ on $[t,1/2]$ and $[0,1/2]$.
Recall that the weighted average of a decreasing function
over $[t,1/2]$ decreases as $t$ increases, since increasing
the lower endpoint removes the largest values.

We first show that
\[
 \frac{\eta_+(a)\rho(a)}{1+8a}
 \quad\text{and}\quad
 \frac{\eta_-(a)\rho(a)}{1+8a}
\]
are decreasing on $(0,1/2)$.

For $\eta_-$, the inequality
$\log(2-2a)\ge 2(1-2a)/(3-2a)$ gives
\[
 \eta_-(a)=1-2a-\log(2-2a)
 \le\frac{(1-2a)^2}{3-2a}.
\]
Since $\eta_-'(a)=-(1-2a)/(1-a)$ and
$\rho'(a)=6\rho(a)/(1-a)$, we obtain
\begin{align*}
 (1-a)\frac{\dd}{\dd a}
 \log\frac{\eta_-(a)\rho(a)}{1+8a}
 &=6-\frac{1-2a}{\eta_-(a)}
     -\frac{8(1-a)}{1+8a}\\
 &\le6-\frac{3-2a}{1-2a}
      -\frac{8(1-a)}{1+8a}=-\frac{96a^2-38a+5}{(1-2a)(1+8a)}<0.
\end{align*}
For $\eta_+$, observe that
\[
 \frac{\eta_+(a)\rho(a)}{1+8a}
 =\frac{\eta_+(a)}{\eta_-(a)}
  \frac{\eta_-(a)\rho(a)}{1+8a}.
\]
It therefore suffices to show that $\eta_+/\eta_-$ is
decreasing. Since $\eta_\pm(1/2)=0$ and
\[
 \frac{\eta_+'(t)}{\eta_-'(t)}=\frac{1-t}{t},
\]
we have
\[
 \frac{\eta_+(a)}{\eta_-(a)}
 =
 \frac{\displaystyle\int_a^{1/2}
       \frac{1-t}{t}(-\eta_-'(t))\,\dd t}
      {\displaystyle\int_a^{1/2}(-\eta_-'(t))\,\dd t}.
\]
This is the weighted average of the decreasing function
$(1-t)/t$ on $[a,1/2]$ with weight $-\eta_-'(t)$.
Hence $\eta_+/\eta_-$ decreases from $+\infty$ to $1$.
This proves the desired monotonicity for both weights.

Consequently, for $\eta=\eta_+$ or $\eta_-$, the weighted
average of $\eta\rho/(1+8a)$ with weight $1+8a$ satisfies
\[
 \frac{\displaystyle\int_t^{1/2}\eta\rho\,\dd a}
      {\displaystyle\int_t^{1/2}(1+8a)\,\dd a}
 \le
 \frac{\displaystyle\int_0^{1/2}\eta\rho\,\dd a}
      {\displaystyle\int_0^{1/2}(1+8a)\,\dd a}.
\]
Evaluating the two denominators gives
\begin{align*}
 \int_t^{1/2}\eta\rho\,\dd a
 \le\frac{3/2-t-4t^2}{3/2}
      \int_0^{1/2}\eta\rho\,\dd a=(1-2t)\left(1+\frac{4t}{3}\right)
   \int_0^{1/2}\eta\rho\,\dd a.
\end{align*}
Substituting this estimate into the preceding integral
and applying Tonelli's theorem once more, we find
\begin{align*}
 \int_0^{1/2}\eta \mathcal{T}f\,\dd a
 &\le\left(\int_0^{1/2}\eta\rho\,\dd a\right)
 \int_{b_0}^{1/2}\frac{(1-2t)(1+4t/3)}{t(1-t)}
 \left(\int_0^t f(r)\,\dd r\right)\dd t\\
 &=\left(\int_0^{1/2}\eta\rho\,\dd a\right)
 \int_0^{1/2}f(a)
 \left(\int_{\max\{a,b_0\}}^{1/2}
 \frac{(1-2t)(1+4t/3)}{t(1-t)}\,\dd t\right)\dd a\\
 &=\left(\int_0^{1/2}\eta\rho\,\dd a\right)
 \int_0^{1/2}
 \left(\eta_++\frac73\eta_-\right)(\max\{a,b_0\})
 f(a)\,\dd a,
\end{align*}
where the last equality follows from
\[
 \frac{(1-2t)(1+4t/3)}{t(1-t)}
 =-\left(\eta_++\frac73\eta_-\right)'(t)
\]
and $\eta_\pm(1/2)=0$.

Finally, both weights are decreasing and $\eta_-\le\eta_+$.
Thus, for $\eta=\eta_+$,
\[
 \left(\eta_++\frac73\eta_-\right)(\max\{a,b_0\})
 \le\frac{10}{3}\eta_+(a).
\]
Together with $\int_0^{1/2}\eta_+\rho\,\dd a<1$, this gives
the desired estimate for $\eta_+$. For $\eta=\eta_-$, the monotonicity of $\eta_+/\eta_-$ and
\[
 \frac{\eta_+(b_0)}{\eta_-(b_0)}
 =\frac{\log200-0.995}{0.995-\log(1.995)}
 <\frac{43}{3}
\]
give
\[
 \left(\eta_++\frac73\eta_-\right)(\max\{a,b_0\})
 \le\left(\frac{43}{3}+\frac73\right)\eta_-(a)
 =\frac{50}{3}\eta_-(a).
\]
Since $\int_0^{1/2}\eta_-\rho\,\dd a<1/5$, we conclude that
\[
 \int_0^{1/2}\eta_- \mathcal{T}f\,\dd a
 \le\frac15\cdot\frac{50}{3}
     \int_0^{1/2}\eta_-f\,\dd a
 =\frac{10}{3}\int_0^{1/2}\eta_-f\,\dd a.
\]
All integrals are finite since $\mathcal{T}f$ is bounded and $\eta_+$
has only a logarithmic singularity at zero. The numerical
bounds follow from \eqref{eq:log-remainder}.
\end{proof}

\begin{lemma}\label{lem:lower-average}
If $M_v\ge\sqrt{20}$, then
\begin{equation}\label{mean-sharp}
 L>\log M_v-3(1-\log2)+\frac3{M_v^2}
       \left(0.742-\frac{1.86}{M_v^2}\right)>0.6746.
\end{equation}
\end{lemma}

\begin{proof}
Applying Lemma~\ref{lem:hemisphere} with $\eta_+$ at $p_{\max}$
and $\eta_-$ at $-p_{\max}$, and using \eqref{eq:hemisphere-sum}
and Lemma~\ref{lem:hemisphere-weights}, we obtain
\[
 L>\log M_v-3(1-\log2)
 +\frac3{M_v^2}\left(
 0.742-\frac6{M_v^2}
 \int_0^{1/2}(\eta_++\eta_-)\mathcal{T}\rho\,\dd a
 \right).
\]
Thus, to prove the first inequality in \eqref{mean-sharp},
it suffices to show that
\[
 \int_0^{1/2}(\eta_++\eta_-)\mathcal{T}\rho\,\dd a<0.31.
\]

Replacing $b_0$ by zero in both $\mathcal{T}$ and $\rho$ increases
$\mathcal{T}\rho$. Since
\[
 \frac{(1-t)^{-5}-1}{t(1-t)}
 =\sum_{j=1}^5(1-t)^{-j-1},
\]
the integrand below is bounded at zero, and direct
integration gives
\begin{align*}
 (\mathcal{T}\rho)(a)
 \le\frac1{5(1-a)^6}
     \int_0^a\frac{(1-t)^{-5}-1}{t(1-t)}\,\dd t=\frac1{5(1-a)^6}
   \sum_{j=1}^5\frac{(1-a)^{-j}-1}{j}.
\end{align*}

Recalling that $\eta_++\eta_-=-\log(4a(1-a))$, we obtain
\[
 \int_0^{1/2}(\eta_++\eta_-)\mathcal{T}\rho\,\dd a
 \le\frac15\sum_{j=1}^5
       \frac{\mathcal I_{6+j}-\mathcal I_6}{j},
\]
where, for integers $n\ge2$,
\[
 \mathcal I_n
 :=\int_0^{1/2}
 \frac{-\log(4a(1-a))}{(1-a)^n}\,\dd a.
\]

To evaluate $\mathcal I_n$, integration by parts with
the primitive $((1-a)^{1-n}-1)/(n-1)$ gives
\[
 \mathcal I_n
 =\frac1{n-1}\int_0^{1/2}
  \frac{1-2a}{a(1-a)}
  \big((1-a)^{1-n}-1\big)\,\dd a.
\]
The boundary terms vanish since the logarithm vanishes
at $a=1/2$ and the boundary term at zero is
$O(a|\log a|)$. Substituting $t=(1-a)^{-1}$, we find
\begin{align*}
 \mathcal I_n
 &=\frac1{n-1}\int_1^2
   \frac{(2-t)(t^{n-1}-1)}{t(t-1)}\,\dd t=\frac1{n-1}\int_1^2
   (2-t)\sum_{j=0}^{n-2}t^{j-1}\,\dd t\\
 &=\frac1{n-1}\left(
   2\log2-1+
   \sum_{j=1}^{n-2}\frac{2^{j+1}-j-2}{j(j+1)}
   \right).
\end{align*}
Consequently,
\begin{align*}
 \int_0^{1/2}(\eta_++\eta_-)\mathcal{T}\rho\,\dd a
 &\le\frac15\sum_{j=1}^5
       \frac{\mathcal I_{6+j}-\mathcal I_6}{j}\\
 &=\frac{54834187}{158760000}
   -\frac{1627}{31500}\log2
 <0.31.
\end{align*}
This proves the first inequality in \eqref{mean-sharp}.

Finally, the middle expression in \eqref{mean-sharp}
is increasing in $M_v$ for $M_v\ge\sqrt{20}$, since
its derivative is
\[
 \frac1{M_v}
 \left(1-\frac{4.452}{M_v^2}
          +\frac{22.32}{M_v^4}\right)>0.
\]
At $M_v=\sqrt{20}$, its value is
\[
 \log\sqrt{20}-3(1-\log2)
 +\frac3{20}\left(0.742-\frac{1.86}{20}\right)
 >0.6746.
\]
The numerical inequalities follow from
\eqref{eq:log-remainder}.
\end{proof}

\subsection{An upper bound via circular means about a local minimum}

Suppose that $p$ is a local minimum of $v$ with $s=v(p)\ge0.285$.
Since $\nabla v(p)=0$, \eqref{eq:v-equation} gives
\[
 0\le\Delta v(p)=\frac3s-3s,
\]
so $0.285\le s\le1$. We take circular means about $p$,
with $a=(1-p\cdot x)/2$, and fix $c_0=2/5$.

\begin{lemma}\label{lem:polynomial}
For $s\in[0.285,1]$, define $Y_s$ by affine interpolation
\[
 Y_s(a)=\frac{1-s}{0.715}Y_{0.285}(a)
       +\frac{s-0.285}{0.715}Y_1(a),
\]
where
\begin{equation}\label{eq:endpoints}
 \begin{aligned}
 Y_{0.285}(a)&=0.285+9.68a-7a^2-4a^3+23a^4,\\
 Y_1(a)&=1+13a^2+16a^4.
 \end{aligned}
\end{equation}
Then $\bar v(a)\le Y_s(a)$ for $0\le a\le c_0$.
\end{lemma}

\begin{proof}
By construction and \eqref{eq:circular}, $Y_s(0)=\bar v(0)=s$ and
\[
 Y_s'(0)=\frac{9.68(1-s)}{0.715}
 \ge\frac3s-3s=\bar v'(0).
\]
Indeed, the inequality holds at $s=0.285$ and $s=1$, and
$3/s-3s$ is convex in $s$.

By Lemma~\ref{lem:geodesic}, $v\ge L_s(a)>0$ on $[0,c_0]$.
Hence \eqref{eq:circular} gives
\[
 \op\bar v\le12\,\overline{v^{-1}}\le\frac{12}{L_s(a)}.
\]
To apply Lemma~\ref{lem:comparison} to $Y_s-\bar v$,
it therefore suffices to prove
\begin{equation}\label{eq:interpolation}
 L_s(a)(\op Y_s)(a)\ge12
 \qquad 0\le a\le2/5,\quad 0.285\le s\le1.
\end{equation}

Since $Y_s$ is affine in $s$, so is $\op Y_s$.
Using $\op=D^2+10D-24$ and
$D(a^j)=j^2a^{j-1}-j(j+1)a^j$ for $j\ge1$, we obtain
\begin{align*}
 \op Y_{0.285}&=42.6-587.2a+3936a^2-8096a^3+4048a^4,\\
 \op Y_1&=28+104a+1680a^2-5632a^3+2816a^4.
\end{align*}

\medskip
\noindent\textbf{Case $0\le a\le1/9$.}
The tangent lines to $1/(3s)$ at $s=1/3$ and $s=1$ meet at
$s=1/2$ and give
\[
 \frac1{3s}\ge2-3s,\qquad
 \frac1{3s}\ge\frac{2-s}{3}.
\]
For $0.285\le s\le1/2$, the first bound above applied to \eqref{eq:radial-inner} gives
\[
 L_s(a)\ge s+(2-4s)a(3-4a)^2.
\]
For $1/2\le s\le1$, the second bound above applied to \eqref{eq:radial-inner} and
$a(3-4a)^2\le529/729<3/4$ give
\[
 L_s(a)\ge s+\frac{2-4s}{3}a(3-4a)^2
 \ge s+\frac{2-4s}{4}=\frac12.
\]
Thus it suffices to show that
\[
 (\op Y_s)(a)\ge
 \begin{cases}
 \dfrac{12}{s+(2-4s)a(3-4a)^2}, &0.285\le s\le1/2,\\[5pt]
 24, &1/2\le s\le1.
 \end{cases}
\]
For fixed $a$, the left-hand side is affine in $s$ and the
right-hand side is convex on each interval. We therefore need
only check the three endpoints $s=1,1/2,0.285$.

At $s=1$, the formula above gives $\op Y_1\ge28>24$.

At $s=1/2$, using $143Y_{1/2}=100Y_{0.285}+43Y_1$, we obtain
\begin{align*}
 \frac{143}{8}(\op Y_{1/2}-24)
 &=(250-925a)(1-12a)^2\\
 &\quad+4+144a+30a^2+1728a^3+65736a^4\ge0.
\end{align*}

At $s=0.285$, since $3-4a\ge23/9$, we have
\[
 0.285+0.86a(3-4a)^2\ge0.285+5.6a.
\]
The desired inequality follows from
\begin{align*}
 &(0.285+5.6a)\op Y_{0.285}-12\\
 &\quad=a(71-250a)(1-13.5a)^2
       +0.141+0.208a+0.44a^2\\
 &\qquad\quad+44.49a^3+1378.58a^4+22668.8a^5\ge0.
\end{align*}

\medskip
\noindent\textbf{Case $1/9\le a\le2/5$.}
Since $a(3-4a)^2$ increases up to $a=1/4$ and then decreases,
Lemma~\ref{lem:geodesic} gives
\[
 L_s(a)\ge\frac{a(3-4a)^2}{3s}
 \ge\frac1{3s}\min\left\{\frac{529}{729},\frac{98}{125}\right\}
 >\frac{6}{25s}.
\]
It therefore suffices to show that $\op Y_s\ge50s$.

Both quartics $\op Y_{0.285}$ and $\op Y_1$ have negative third
derivative on this interval and positive first derivative at $1/9$.
Their first derivatives are thus concave and can change sign only
from positive to negative. Hence each quartic attains its minimum
at an endpoint. Evaluating at $1/9$ and $2/5$ gives
\[
 \op Y_{0.285}>15>50\cdot0.285,\qquad \op Y_1>50.
\]
Affine interpolation in $s$ now gives $\op Y_s\ge50s$,
completing the proof of \eqref{eq:interpolation}.

Thus $\op(Y_s-\bar v)\ge0$, and Lemma~\ref{lem:comparison}
yields $\bar v\le Y_s$ on $[0,c_0]$.
\end{proof}

To use $\bar v\le Y_s$, we first reduce the estimate for $L$
to $[0,c_0]$. Since $1-2a=p\cdot x$, \eqref{eq:v-moments} gives
\[
 L=\int_0^1[1+\gamma(1-2a)]\overline{\log v}\,\dd a
\]
for any $\gamma$. To match this weight on $(c_0,1)$, choose
\[
 \gamma=\gamma_0:=-\frac{\log c_0}{1-c_0},\qquad
 \psi(a)=
 \begin{cases}
 (1/c_0-\gamma_0)a(c_0-a)/c_0, & 0\le a\le c_0,\\
 -\log a-\gamma_0(1-a), & c_0<a\le1.
 \end{cases}
\]
On $(c_0,1)$ we have $D\psi=1+\gamma_0(1-2a)$. Convexity and
$\psi(c_0)=\psi(1)=0$ give $\psi\le0$ on $[c_0,1]$.
On $[0,c_0]$, using the left derivative at $c_0$, set
\[
 W(a)=1+\gamma_0(1-2a)-D\psi
  =1+\gamma_0(1-2a)
   -\left(\frac52-\gamma_0\right)(1-12a+15a^2).
\]

Integrating by parts twice on $[0,c_0]$ and $[c_0,1]$ and using
$D\overline{\log v}=3(\overline{v^{-2}}-1)$, we obtain
\begin{equation}\label{eq:weighted-mean}
\begin{aligned}
 L&=\int_0^{c_0} W\overline{\log v}\,\dd a
    +\int_0^1(D\psi)\overline{\log v}\,\dd a\\
  &=\int_0^{c_0} W\overline{\log v}\,\dd a
    +3\int_0^1\psi(\overline{v^{-2}}-1)\,\dd a\\
  &\le\int_0^{c_0}\overline{W\log v+3\psi/v^2}\,\dd a
    -3\int_0^1\psi\,\dd a.
\end{aligned}
\end{equation}
The boundary terms vanish at the poles since $a(1-a)=0$
and cancel at $c_0$ since both pieces of $\psi$ have value $0$
and derivative $\gamma_0-1/c_0$ there. The inequality follows from
$3\int_{c_0}^1\psi\overline{v^{-2}}\,\dd a\le0$.

\begin{lemma}\label{lem:tangent}
For $0\le a\le c_0$, let $t=c_0+8a$. Then
\begin{equation}\label{eq:tangent}
 \overline{W\log v+3\psi/v^2}
 \le W\log t+\frac{3\psi}{t^2}
    +\left(\frac Wt-\frac{6\psi}{t^3}\right)(Y_s-t).
\end{equation}
\end{lemma}

\begin{proof}
Fix $a$ and set $f(r)=W\log r+3\psi/r^2$ for $r>0$.
We claim that
\begin{equation}\label{eq:tangent-bounds}
 WL_s^2\ge3\psi,\qquad WtL_s\ge18\psi.
\end{equation}
We first show how these bounds give the tangent inequality.
Since $1.527<\gamma_0<1.528$ by \eqref{eq:log-remainder},
\begin{align*}
 \frac{W}{5/2-\gamma_0}
 &=\frac{2\gamma_0-3/2+(30-14\gamma_0)a}{5/2-\gamma_0}-15a^2\\
 &\ge1.59+8.8a-15a^2>27a(1-5a/2).
\end{align*}
In particular, $W>3/2$ and $W>27\psi$. Since $\psi\le a$
and $t^2\ge32c_0a$, we have $Wt^2\ge18\psi$. Thus $f'(t)\ge0$
and $f''(r)=(18\psi-Wr^2)/r^4\le0$ for $r\ge t$.

For $L_s\le r<t$, \eqref{eq:tangent-bounds} gives
\begin{align*}
 \frac{f(t)+f'(t)(r-t)-f(r)}{W}
 &=\log\frac tr-1+\frac rt
   -\frac{3\psi}{Wr^2}\frac{(t-r)^2(t+2r)}{t^3}\\
 &\ge\log\frac tr-1+\frac rt
   -\min\left\{1,\frac{t}{6r}\right\}
    \frac{(t-r)^2(t+2r)}{t^3}.
\end{align*}
The last expression is continuous on $(0,t]$, with derivative
\[
 \begin{cases}
 \dfrac{(t-r)(6r^2-t^2)}{rt^3}, &0<r<t/6,\\[5pt]
 \dfrac{(t-r)^2(t-4r)}{6r^2t^2}, &t/6<r<t.
 \end{cases}
\]
Its minimum on $(0,t]$ therefore occurs at $t/6$ or $t$,
where the values are $\log6-95/54>0$ and $0$, respectively.
Thus the tangent at $t$ lies above $f$ on $[L_s,\infty)$.
Since $v\ge L_s$ and $\bar v\le Y_s$, averaging gives
\[
 \overline{f(v)}\le f(t)+f'(t)(\bar v-t)
 \le f(t)+f'(t)(Y_s-t).
\]

It remains to prove \eqref{eq:tangent-bounds}.
At $a=0,c_0$ both inequalities are immediate since $\psi=0$.

\smallskip
\noindent\textbf{Case $0<a\le1/8$.}
Here $L_s\ge\min\{s,1/(3s)\}\ge0.285>t/6$,
so it suffices to prove $WtL_s\ge18\psi$.
By \eqref{eq:radial-inner} and the arithmetic--geometric mean
inequality,
\[
 L_s=s(1-a)(1-4a)^2+\frac{a(3-4a)^2}{3s}
 \ge2(3-4a)(1-4a)\sqrt{\frac{a(1-a)}3}.
\]
Using $t^2-a(11+30a)=34a^2-4.6a+0.16>0$, we obtain
\[
 \frac{WtL_s}{\psi}
 \ge2\sqrt{\frac{(11+30a)(1-a)}3}\,
 (3-4a)\frac{1-4a}{1-5a/2}(1.59+8.8a-15a^2).
\]
Each factor on the right is positive and concave on $[0,1/8]$,
including $(1-4a)/(1-5a/2)$. Their product is therefore log-concave
and attains its minimum at an endpoint. At both endpoints it
exceeds $18$ by direct substitution.

\smallskip
\noindent\textbf{Case $1/8\le a\le1/4$.}
Since $a(3-4a)^2\ge25/32>3/4$ and $1/(3s)\ge(2-s)/3$,
\[
 L_s\ge s+\frac{2-4s}{3}a(3-4a)^2
 \ge1-\frac23a(3-4a)^2\ge\frac13.
\]
Moreover,
\[
 \frac{15}{4}\frac{\dd}{\dd a}
 \left[t\left(1-\frac23a(3-4a)^2\right)\right]
 =(21-26a)(1-7a)^2+a(8-a-6a^2)>0.
\]
Evaluating at $a=1/8$ gives $tL_s\ge161/240>2/3$.
Both bounds now follow from $W>27\psi$.

\smallskip
\noindent\textbf{Case $1/4\le a<c_0$.}
Here $W/(5/2-\gamma_0)>2.7$ and $L_s\ge a(3-4a)^2/3$.
Hence
\[
 \frac{WL_s^2}{\psi}
 \ge\frac{2.7}{9}\frac{a(3-4a)^4}{1-5a/2}
 \ge\frac{2.7}{9}\cdot\frac{32}{3}>3.
\]
Indeed, the fraction is increasing since its derivative has the
sign of $3-20a+40a^2>0$. As $a(3-4a)^2/3\le1/3<t/6$,
we also have
\[
 WtL_s\ge6W\left(\frac{a(3-4a)^2}{3}\right)^2\ge18\psi.
\]
\end{proof}

\begin{lemma}\label{lem:upper-average}
If $v$ has a local minimum of value at least $0.285$, then $L<0.670$.
\end{lemma}

\begin{proof}
By \eqref{eq:weighted-mean} and Lemma~\ref{lem:tangent},
\[
 L\le\int_0^{c_0}\left[W\log t+\frac{3\psi}{t^2}
       +\left(\frac Wt-\frac{6\psi}{t^3}\right)(Y_s-t)\right]\dd a
       -3\int_0^1\psi\,\dd a.
\]
Only $Y_s$ depends on $s$, and it enters linearly. Thus the bound
is affine in $s\in[0.285,1]$, so it suffices to evaluate it at
the two endpoints in \eqref{eq:endpoints}.

Since $D\psi=1+\gamma_0(1-2a)$ on $(c_0,1)$ and
$[a(1-a)\psi']_0^1=0$, the definitions of $W$ and $\psi$ give
\begin{align*}
 \int_0^{c_0} W\,\dd a
 &=\int_0^1\bigl[1+\gamma_0(1-2a)-D\psi\bigr]\,\dd a=1,\\
 3\int_0^1\psi\,\dd a
 &=\frac{c_0}{2}(1-c_0\gamma_0)+3(1-c_0+c_0\log c_0)
   -\frac{3\gamma_0}{2}(1-c_0)^2\\
 &=2-\frac{67}{50}\gamma_0.
\end{align*}
Expanding the integrand and using $\log t=\log(t/c_0)-3\gamma_0/5$,
we obtain
\[
 L\le -3+\frac{37}{50}\gamma_0
   +\int_0^{c_0}\left(
      W\log\frac{t}{c_0}+\frac{WY_s}{t}
      +\frac{9\psi}{t^2}-\frac{6\psi Y_s}{t^3}
   \right)\dd a.
\]
With $x=t/c_0=1+20a$, this becomes
\[
 L\le -3+\frac{37}{50}\gamma_0
   +\int_1^9\left(
      \frac{W}{20}\log x+\frac{WY_s}{8x}
      +\frac{45\psi}{16x^2}-\frac{75\psi Y_s}{16x^3}
   \right)\dd x,
\]
where $W$, $\psi$ and $Y_s$ are evaluated at $a=(x-1)/20$.

For each polynomial in \eqref{eq:endpoints}, we expand the integrand
in powers of $x$ and integrate term by term using
\begin{align*}
 \int_1^9 x^j\,\dd x
 &=\begin{cases}
    \dfrac{9^{j+1}-1}{j+1},&j\ne-1,\\[3pt]
    \log9,&j=-1,
   \end{cases}
   \qquad -3\le j\le5,\\
 \int_1^9 x^j\log x\,\dd x
 &=\frac{9^{j+1}\log9}{j+1}
   -\frac{9^{j+1}-1}{(j+1)^2},
   \qquad j=0,1,2.
\end{align*}
Since $W$ and $\psi$ are affine in $\gamma_0$, substituting
$\gamma_0=\frac53\log(5/2)$ leaves only the four terms in the table.

For example, when $s=0.285$, the only terms in the expanded
integrand that contribute to $\gamma_0\log9$ are
\[
 \gamma_0\left(\frac{219-62x+3x^2}{1600}\log x
             -\frac{35998287}{409600000x}\right).
\]
Thus the coefficient of $\log(5/2)\log9$ in the first row is
\[
 \frac53\left(\frac{219\cdot9-31\cdot81+3\cdot243}{1600}
              -\frac{35998287}{409600000}\right)
 =\frac{4128571}{81920000}<0.05040.
\]
Rounding each coefficient upward to five decimal places gives
\[
\begin{array}{c|rrrr|c}
 s & \log(5/2)\log9 & \log(5/2) & \log9 & 1 & \text{Upper bound}\\ \hline
 0.285 & 0.05040 & 0.69594 & 1.00448 & -2.27638 & 0.6699\\
 1     & 0.39592 & 0.11315 & 1.07142 & -2.60678 & 0.6482
\end{array}
\]
All three logarithmic coefficients in each row are positive.
Thus $\log(5/2)<0.91630$ and $\log9<2.19723$ from
\eqref{eq:log-remainder} give the upper bounds in the last column.
Both are less than $0.670$, as required.
\end{proof}

\begin{cor}\label{cor:small-minima}
If $M_v\ge\sqrt{20}$, then
\begin{equation}\label{eq:small-minima}
 v(p)<0.285\qquad\text{at every local minimum $p$ of $v$.}
\end{equation}
\end{cor}

\begin{proof}
Otherwise Lemmas~\ref{lem:lower-average} and~\ref{lem:upper-average}
would give $0.6746<L<0.670$.
\end{proof}

\section{Local minima and their basins of attraction}\label{sec:cap}

\subsection{Mass near a local minimum}

In view of \eqref{eq:small-minima}, we consider local minima $p$ of $v$
with  $v(p)< 0.285$. Around each such minimum we shall find
a spherical cap carrying more than one third of the total mass of
$v^{-2}\,\dd\omega_{g_0}$. To ensure that the caps are disjoint,
we shall place each in the basin of attraction of its center.

\begin{lemma}\label{lem:basin}
Let $p$ be a local minimum of $v$ with $s=v(p)\le0.285$.
Let $\Psi_\tau$ be the flow of $\dot x=-\nabla\log v=\tfrac12\nabla u$
and define
\[
 \Omega_p=\{x\in\sph:\lim_{\tau\to\infty}\Psi_\tau(x)=p\}.
\]
Then $\Omega_p$ is an open neighborhood of $p$ invariant under
$\Psi_\tau$ for all $\tau\in\mathbb R$. The only critical point
of $v$ in $\Omega_p$ is $p$, and
\begin{equation}\label{eq:basin-bounds}
 3(v-s)(1/s-3v)\le|\nabla v|^2\le3(v-s)(1/s+v)
 \qquad\text{in }\Omega_p.
\end{equation}
\end{lemma}

\begin{proof}
The flow exists for all time by compactness of $\sph$.
Since $\nabla v(p)=0$, \eqref{eq:v-equation} and $h<6I$ give
\[
 \nabla^2v(p)
 =\tfrac12(3/s-3s)g_0-\tfrac s2h(p)
 >\tfrac12(3/s-9s)g_0>0.
\]
Thus $\nabla^2v\ge C_pg_0$ on a small open ball $V_p$ about $p$
for some $C_p>0$. Along each radial geodesic in $V_p$, integrating
$\partial_{\theta\theta}v\ge C_p$ from $0$ to
$\theta=\operatorname{dist}(p,x)$ gives $\partial_\theta v\ge C_p\theta$.
Thus along the flow in $V_p\setminus\{p\}$,
\[
 \frac{\dd\theta}{\dd\tau}
 =-\frac{\partial_\theta v}{v}
 \le-\frac{C_p}{M_v}\theta.
\]
Hence every forward trajectory starting in $V_p$ stays in $V_p$
and converges to $p$. Thus
$\Omega_p=\bigcup_{\tau\ge0}\Psi_{-\tau}(V_p)$ is open.
Time shifts preserve the forward limit, so $\Omega_p$ is invariant.
Since every critical point is fixed by the flow, $p$ is the only
critical point in $\Omega_p$.

Now fix $x\in\Omega_p\setminus\{p\}$. Along its trajectory,
$\dd v/\dd\tau=-|\nabla v|^2/v<0$, so we may use $v$ as a parameter.
By \eqref{eq:grad-Psi} and $-6I<h<6I$,
\[
 0<\frac{\dd(\Phi+2v)}{\dd v}
 =6-\frac{h(\nabla v,\nabla v)}{|\nabla v|^2}<12.
\]
For each $\tau>0$, integration along this trajectory gives
\begin{align*}
 0&\le(\Phi+2v)(x)-(\Phi+2v)(\Psi_\tau(x))\\
  &=\int_{v(\Psi_\tau(x))}^{v(x)}
      \frac{\dd(\Phi+2v)}{\dd v}\,\dd v
  \le12\bigl(v(x)-v(\Psi_\tau(x))\bigr).
\end{align*}
Letting $\tau\to\infty$ and using $\Psi_\tau(x)\to p$, we obtain
\[
 0\le\Phi(x)-\Phi(p)+2(v(x)-s)\le12(v(x)-s).
\]
Finally, subtracting the value at $p$ from
$\Phi+2v=9v+(3+|\nabla v|^2)/v$ gives
\begin{equation}\label{eq:basin-identity}
 |\nabla v|^2
 =3(v-s)(1/s-3v)+v\bigl(\Phi-\Phi(p)+2(v-s)\bigr).
\end{equation}
The last term lies between $0$ and $12v(v-s)$, proving
\eqref{eq:basin-bounds}. At $p$ both bounds hold with equality.
\end{proof}

We use the upper bound in \eqref{eq:basin-bounds} to find a cap
contained in $\Omega_p$. We then sharpen the lower bound to estimate
the areas of the sublevel sets of $v$.
For the next three lemmas, fix a local minimum $p$ of $v$ with
$s=v(p)\le0.285$. Take circular means about $p$ and recall the notation
\[
 \theta=\operatorname{dist}(p,x),\qquad
 a=\sin^2\frac{\theta}{2}=\frac{1-p\cdot x}{2}.
\]
Set $d_0=0.225, \lambda=s^2\le0.081225$.
\begin{lemma}\label{lem:cap-radial}
We have $\partial_\theta v>0$ for $0<a\le d_0$.
In particular, $\{a\le d_0\}\subset\Omega_p$.
\end{lemma}

\begin{proof}
Since $\nabla^2v(p)>0$, we have $\partial_\theta v>0$ for all
sufficiently small $\theta>0$, uniformly in the direction.
If $\partial_\theta v$ vanishes in some direction for $0<\theta<\pi$,
let $\theta_*$ be the smallest such radius. It is attained by
compactness of the unit tangent circle at $p$.
Otherwise set $\theta_*=\pi$.

Along the flow in $0<\theta<\theta_*$,
\[
 \frac{\dd\theta}{\dd\tau}=-\frac{\partial_\theta v}{v}<0.
\]
If $\theta$ had a positive limit, the trajectory would remain in
a compact annulus where $\dd\theta/\dd\tau$ is bounded above by
a negative constant. Thus $\theta\to0$ and
$\{\theta<\theta_*\}\subset\Omega_p$.
It remains to prove $\theta_*>2\arcsin\sqrt{d_0}$.

Assume $\theta_*<\pi$. Along a unit-speed geodesic realizing the
first zero, set $y=sv$ and $b=y(\theta_*)$. Dots denote derivatives
with respect to $\theta$. Then
\[
 y(0)=\lambda,\qquad \dot y(0)=\dot y(\theta_*)=0,\qquad
 \dot y>0\quad(0<\theta<\theta_*).
\]
By \eqref{eq:basin-bounds},
\[
 \dot y^2\le\lambda|\nabla v|^2\le3(y-\lambda)(1+y).
\]
This bound extends to $\theta_*$ by continuity.

To use the condition $\dot y(\theta_*)=0$, combine
$2\ddot v=\Delta v-vh_{\theta\theta}$ with \eqref{eq:v-equation}.
Since $h_{\theta\theta}<6$, on $(0,\theta_*)$ we obtain
\begin{align*}
 \frac{\dd}{\dd\theta}
 \left(\frac{\dot y^2+9y^2+3\lambda}{y}\right)
 &=\frac{\dot y}{y^2}
   \bigl(2y\ddot y-\dot y^2+9y^2-3\lambda\bigr)\\
 &=\frac{\dot y}{y^2}
   \bigl(\lambda|\nabla v|^2-\dot y^2
         +(6-h_{\theta\theta})y^2\bigr)>0.
\end{align*}
Comparing the endpoints gives
\[
 9\lambda+3<9b+\frac{3\lambda}{b},
 \qquad (b-\lambda)(3b-1)>0.
\]
Thus $b>1/3$ since $b>\lambda$. Comparing the value at $\theta$
with that at $\theta_*$ gives a second bound,
\[
 \dot y^2\le 9by+\frac{3\lambda y}{b}-9y^2-3\lambda
 =9(y-c)(b-y),\qquad c=\frac{\lambda}{3b}<\lambda.
\]

We use the sharper of these two bounds at each value of $y$.
Their difference is
\[
 3(y-\lambda)(1+y)-9(y-c)(b-y)=12y(y-m),
 \qquad m=\frac{3(b+c)-1+\lambda}{4},
\]
where
\[
 m-\lambda=\frac{(3b-1)(b-\lambda)}{4b}>0,\qquad
 b-m=\frac{(b+1)(b-\lambda)}{4b}>0.
\]
Thus the first bound is sharper for $y<m$ and the second for $y>m$.
Since $\dot y>0$, we can integrate with respect to $y$ on the two
intervals. The inverse square root singularities are integrable.
We obtain
\begin{align*}
 \theta_*
 &\ge\int_\lambda^m\frac{\dd y}{\sqrt{3(y-\lambda)(1+y)}}
     +\int_m^b\frac{\dd y}{3\sqrt{(y-c)(b-y)}}\\
 &=\frac{2}{\sqrt3}\arsinh\sqrt{\frac{m-\lambda}{1+\lambda}}
   +\frac23\arccos\sqrt{\frac{m-c}{b-c}}
   =:\Theta(\lambda,b).
\end{align*}

We now minimize this lower bound. The terms involving $\dd m$
cancel because the two integrands agree at $m$. Differentiating
the explicit formula gives
\[
 \sqrt{3(m-\lambda)(1+m)}\,\dd \Theta
 =-\frac{1+m}{1+\lambda}\,\dd\lambda
   +\frac{m-c}{b-c}\,\dd b+\frac{b-m}{b-c}\,\dd c.
\]
Substituting $\dd c=\dd\lambda/(3b)-(c/b)\,\dd b$, we obtain
\begin{align*}
 \sqrt{3(m-\lambda)(1+m)}\,\partial_\lambda \Theta
 &=-\frac{1+m}{1+\lambda}+\frac{b-m}{3b(b-c)}<0,\\
 \sqrt{3(m-\lambda)(1+m)}\,\partial_b \Theta
 &=\frac{m(b+c)-2bc}{b(b-c)}.
\end{align*}
The first inequality follows from $m>\lambda>c$ and $3b>1$.
It therefore suffices to take $\lambda=0.081225$.

Since $3b^2>\lambda$, both $b+c$ and $m$ increase with $b$,
while $bc=\lambda/3$ is constant. Hence $m(b+c)-2bc$ increases
strictly to infinity. At $b=0.3935$ it is less than $-0.00004$,
so its unique zero $b_*>0.3935$ minimizes $\Theta(\lambda,b)$.
At $b=b_*$ we have
\[
 \frac{m-c}{b_*-c}=\frac{c}{b_*+c},\qquad
 \arccos\sqrt{\frac{m-c}{b_*-c}}
 =\frac\pi2-\arctan\frac{\sqrt{\lambda/3}}{b_*}.
\]
Using $b_*>0.3935$ and the monotonicity of $m$, we find
\[
 \sqrt{\frac{m-\lambda}{1+\lambda}}>0.1819,\qquad
 \frac{\sqrt{\lambda/3}}{b_*}<0.4182.
\]
The alternating series bounds for $0\le x\le1$ give
\[
 \arsinh x\ge x-\frac{x^3}{6},\qquad
 \arctan x\le x-\frac{x^3}{3}+\frac{x^5}{5},\qquad
 \sin x\ge x-\frac{x^3}{6}.
\]
In particular, $\arsinh(0.1819)>0.1808$ and
$\arctan(0.4182)<0.3964$. Hence
\[
 \theta_*\ge \Theta(0.081225,b_*)>
 \frac{2(0.1808)}{1.733}
 +\frac23\left(\frac{3.141}{2}-0.3964\right)>0.991.
\]
Since $(0.495-0.495^3/6)^2>d_0$, we conclude that
$2\arcsin\sqrt{d_0}<0.99<\theta_*$.
\end{proof}

\begin{lemma}\label{lem:cap-mean}
For $0\le a\le d_0$,
\[
 s\bar v\le Z_s(a):=\lambda+3(1-\lambda)a+(12\lambda-3)a^2
              +\tfrac32a^3+\tfrac52a^4.
\]
\end{lemma}

\begin{proof}
By \eqref{eq:circular}, $Z_s$ and $s\bar v$ have the same value
$\lambda$ and the same derivative $3(1-\lambda)$ at $a=0$.
Since $d_0<1/4$, Lemma~\ref{lem:geodesic} gives
\[
 sv\ge sL_s(a)=\lambda+\left(\tfrac13-\lambda\right)a(3-4a)^2.
\]
Thus $\op(s\bar v)\le12s\,\overline{v^{-1}}\le12s/L_s(a)$.
By Lemma~\ref{lem:comparison} applied to $Z_s-s\bar v$, it suffices
to prove
\[
 sL_s(a)\,\op Z_s\ge12\lambda.
\]

Since $1/3-\lambda\ge1/4$ and $3-4a\ge2.1$, we have
\[
 sL_s(a)\ge\lambda+1.1025a\ge\lambda(1+13a),
 \qquad sL_s(a)\ge a.
\]
To apply these bounds separately, we estimate
\begin{align*}
 \op Z_s
 &=12-90a+396a^2-880a^3+440a^4+\lambda a(216-576a)\\
 &\ge\frac{12-86a^2}{1+13a}+86\lambda a.
\end{align*}
Indeed, $216-576a\ge86$ and
\begin{align*}
 &(1+13a)(12-90a+396a^2-880a^3+440a^4)-12+86a^2\\
 &\quad=a(66-688a+4268a^2-11000a^3+5720a^4)\\
 &\quad\ge a(66-688a+1793a^2)\ge0.
\end{align*}
Here $4268-11000a\ge1793$, and the last quadratic has
discriminant $-8$. Since $12-86a^2>0$, we conclude that
\[
 sL_s(a)\,\op Z_s
 \ge\lambda(12-86a^2)+86\lambda a^2=12\lambda.
\]
\end{proof}

\begin{lemma}\label{lem:cap}
We have
\[
 \int_{\{a\le d_0\}}v^{-2}\,\dd\omega_{g_0}>\frac13.
\]
\end{lemma}

\begin{proof}
By Jensen's inequality and Lemma~\ref{lem:cap-mean},
\[
 \int_{\{a\le d_0\}}v^{-2}\,\dd\omega_{g_0}
 =\int_0^{d_0}\overline{v^{-2}}\,\dd a
 \ge\int_0^{d_0}\frac{\dd a}{\bar v^2}
 \ge\lambda\int_0^{d_0}\frac{\dd a}{Z_s^2}.
\]
Write $\Lambda(a)=\lambda+3(1-\lambda)a$ for the linear part of $Z_s$.
On $[0,d_0]$,
\[
 \Lambda-Z_s
 =a^2\left(3-12\lambda-\tfrac32a-\tfrac52a^2\right)
 \ge a^2(2.025-2.1a)\ge1.55a^2.
\]
Since $0<Z_s\le\Lambda$, applying $(1-x)^{-2}\ge1+2x+3x^2$
with $x=1-Z_s/\Lambda$ gives
\[
 \frac{\lambda}{Z_s^2}
 \ge\frac{\lambda}{\Lambda^2}
   +\frac{2\lambda(\Lambda-Z_s)}{\Lambda^3}
   +\frac{3\lambda(\Lambda-Z_s)^2}{\Lambda^4}.
\]
Since $(a/\Lambda)'=\lambda/\Lambda^2$, we have
\[
 \int_0^{d_0}\frac{\lambda}{\Lambda(a)^2}\,\dd a
 =\left[\frac a{\Lambda(a)}\right]_0^{d_0}
 =\frac{d_0}{\Lambda(d_0)}
 =\frac13-\frac{\lambda(1-3d_0)}{3\Lambda(d_0)}.
\]
Using the bounds for $\Lambda-Z_s$ in the remaining terms and
canceling $\lambda>0$, we see that it suffices to prove
\begin{equation}\label{eq:cap-correction}
 \Lambda(d_0)\int_0^{d_0}\left(
 \frac{a^2(4.05-4.2a)}{\Lambda(a)^3}
 +\frac{3(1.55)^2a^4}{\Lambda(a)^4}\right)\dd a
 >\frac{1-3d_0}{3}.
\end{equation}
The left-hand side is nonincreasing in $\lambda$. Indeed,
$\partial_\lambda\Lambda(a)=1-3a>0$ and
\[
 \partial_\lambda\frac{\Lambda(d_0)}{\Lambda(a)}
 =\frac{3(a-d_0)}{\Lambda(a)^2}\le0.
\]
It therefore suffices to take $\lambda=0.081225$.

Now $\Lambda(a)=\lambda+2.756325a$. With $t=\Lambda(a)/\lambda$,
the integral in \eqref{eq:cap-correction} becomes
\[
 \int_1^{124693/14440}\frac{(t-1)^2}{2.756325^3t^3}
 \left(4.05-\frac{4.2\lambda(t-1)}{2.756325}
 +\frac{3(1.55)^2\lambda(t-1)^2}{2.756325^2t}\right)\dd t.
\]
Since $4.2\lambda/2.756325<1/8$ and
$3(1.55)^2\lambda/2.756325^2>3/40$, the expression in parentheses
is bounded below by
\[
 4.05-\frac{t-1}{8}+\frac{3(t-1)^2}{40t}
 =4.025-\frac t{20}+\frac{3}{40t}>4-\frac t{20}>0.
\]
As $2.756325^3<21$, the integral is greater than
\begin{align*}
 &\frac1{21}\int_1^{124693/14440}
       \frac{(t-1)^2}{t^3}\left(4-\frac t{20}\right)\dd t\\
 &\quad=\frac1{21}\left[
   \frac{41}{10}\log t-\frac t{20}+\frac{161}{20t}-\frac2{t^2}
 \right]_1^{124693/14440}\\
 &\quad>0.156>0.155>\frac{1-3d_0}{3\Lambda(d_0)}.
\end{align*}
Here we used $\log(124693/14440)>2.15$ from
\eqref{eq:log-remainder} and $\Lambda(d_0)>0.7$.
\end{proof}

\begin{cor}\label{cor:two-minima}
The function $v$ has at most two local minima of value at most $0.285$.
\end{cor}

\begin{proof}
By Lemma~\ref{lem:cap-radial}, each corresponding cap lies in
the basin of attraction of its center. These basins are disjoint
because a trajectory cannot converge to two distinct points.
By Lemma~\ref{lem:cap}, three such caps would have total mass
greater than one, contradicting \eqref{eq:v-moments}.
\end{proof}

\subsection{Gradient bounds and components of sublevel sets}\label{subsec:minorant}\label{subsec:trajectories}\label{subsec:components}

Let $p$ be a local minimum of $v$ with $s=v(p)\le0.285$ and let
$\Omega_p$ be its basin of attraction. To estimate the areas of
sublevel sets, we need a positive lower bound for $|\nabla v|^2$
when $s<v\le t_0=13/10$ in $\Omega_p$. The lower bound in
\eqref{eq:basin-bounds} vanishes at $T_s=1/(3s)$, which is less
than $t_0$ when $s>10/39$. We first estimate $6I-h$ on a cap
about $p$ and then integrate along the flow.

\begin{lemma}\label{lem:tensor-bound}
Write $a=(1-p\cdot x)/2$ and $b=(1-p\cdot y)/2$. Set
\[
 \beta_s(a)=\int_0^{1/4}
 \min\left\{\frac ba,\frac{1-b}{1-a}\right\}
 \frac{\dd b}{U_s(b)^2}\quad 0<a\le1/4,\qquad
 \beta_s(0)=\int_0^{1/4}\frac{1-b}{U_s(b)^2}\,\dd b.
\]
Then $\beta_s$ is nonincreasing on $[0,1/4]$ and
\begin{equation}\label{eq:tensor-bound}
 6I-h(x)\ge12\beta_s(a)I\qquad 0\le a\le1/4.
\end{equation}
Both conclusions hold for any nonnegative nonincreasing weight
in place of $U_s(b)^{-2}$, provided it is bounded above by
$v(y)^{-2}$ on $\{b\le1/4\}$.
\end{lemma}

\begin{proof}
Since $h$ is trace-free in dimension two, $6I-h$ and $6I+h$ have
the same eigenvalues. It suffices to bound $6I+h$ from below.
Fix $0<a\le1/4$. After a rotation, take $p=(0,0,1)$ and write
\begin{align*}
 x&=\bigl(2\sqrt{a(1-a)},0,1-2a\bigr),\\
 y&=\bigl(2\sqrt{b(1-b)}\cos\phi,
          2\sqrt{b(1-b)}\sin\phi,1-2b\bigr).
\end{align*}
Here $\dd\omega_{g_0}(y)=(2\pi)^{-1}\,\dd b\,\dd\phi$.
For every unit $X\in T_x\sph$, \eqref{eq:representation} and
$v(y)\le U_s(b)$ from \eqref{eq:radial-upper} give
\[
 \frac{6+h_x(X,X)}{12}
 \ge\int_0^{1/4}\left(\frac1{2\pi}\int_0^{2\pi}
    \frac{(X\cdot y)^2}{1-x\cdot y}\,\dd\phi\right)
    \frac{\dd b}{U_s(b)^2}.
\]
We set the kernel equal to zero at $y=x$. For $y\ne x$,
\[
 0\le\frac{(X\cdot y)^2}{1-x\cdot y}
 \le\frac{|y-(x\cdot y)x|^2}{1-x\cdot y}
 =1+x\cdot y\le2.
\]
Reflection across the meridian through $p$ and $x$ fixes the
meridional direction and reverses the azimuthal direction.
Hence the integral defines a diagonal form in this basis.

\medskip
\noindent\emph{The azimuthal entry.}
Take $X=(0,1,0)$. For the angular integration, write
\[
 1-x\cdot y=A-B\cos\phi,\qquad
 A=2(a+b-2ab),\qquad B=4\sqrt{a(1-a)b(1-b)}.
\]
If $b>0$ and $b\ne a$, then $A>B>0$ and $A^2-B^2=4(a-b)^2$.
By symmetry and the substitution $r=\tan(\phi/2)$ on $(0,\pi)$,
\[
 \frac1{2\pi}\int_0^{2\pi}\frac{\dd\phi}{A-B\cos\phi}
 =\frac2\pi\int_0^\infty\frac{\dd r}{A-B+(A+B)r^2}
 =\frac1{\sqrt{A^2-B^2}}.
\]
Using
\[
 \frac{B^2\sin^2\phi}{A-B\cos\phi}
 =A+B\cos\phi-\frac{A^2-B^2}{A-B\cos\phi},
\]
we obtain
\[
 \frac1{2\pi}\int_0^{2\pi}
 \frac{4b(1-b)\sin^2\phi}{A-B\cos\phi}\,\dd\phi
 =\frac{A-2|a-b|}{4a(1-a)}
 =\min\left\{\frac ba,\frac{1-b}{1-a}\right\}.
\]
When $b=a$, we have $A=B=4a(1-a)$. Away from the diagonal,
canceling $1-\cos\phi$ reduces the integrand to $1+\cos\phi$,
whose mean is $1$. When $b=0$, both sides vanish.
Thus the azimuthal entry is $\beta_s(a)$.

\medskip
\noindent\emph{Comparison of the two entries.}
Since the trace is the sum of the two entries, it suffices to
show that $\beta_s$ is nonincreasing and that $2\beta_s$ does
not exceed the trace. By the layer-cake formula,
\[
 \frac1{U_s(b)^2}
 =\int_0^{s^{-2}}\mathbf1_{\{U_s(b)^{-2}>t\}}\,\dd t.
\]
Since $U_s$ increases from $s$, each nonempty superlevel set of
$U_s^{-2}$ in $[0,1/4]$ is an interval $[0,\delta]$ up to endpoints.
All these caps share the same two directions at $x$. By Tonelli's
theorem, each diagonal entry is the integral over $t$ of the
corresponding entries for the individual caps. It therefore
suffices to prove both assertions for the weights
$\mathbf1_{[0,\delta]}$, $0<\delta\le1/4$.

The kernel has trace $1+x\cdot y$ off the diagonal. Averaging
over $\phi$ gives the trace for the cap $\{b\le\delta\}$,
\[
 \int_0^\delta\bigl[1+(1-2a)(1-2b)\bigr]\,\dd b
 =\delta+(1-2a)\delta(1-\delta).
\]
Splitting at $b=a$ when $a<\delta$, we find that twice the
azimuthal entry is
\[
 2\int_0^\delta
 \min\left\{\frac ba,\frac{1-b}{1-a}\right\}\dd b
 =
 \begin{cases}
  \dfrac{2\delta-\delta^2-a}{1-a},&a\le\delta,\\[5pt]
  \dfrac{\delta^2}{a},&a\ge\delta.
 \end{cases}
\]
The two expressions agree at $a=\delta$ and have derivatives
$-(1-\delta)^2/(1-a)^2$ and $-\delta^2/a^2$, respectively.
For $a\le\delta$, subtracting the first expression from the trace
gives
\[
 \frac{a(1-\delta)(1-3\delta+2a\delta)}{1-a}\ge0.
\]
For $\delta\le a\le1/4$, the trace is at least
$\delta\ge\delta^2/a$. Integrating over the layers, we conclude
that $\beta_s$ is nonincreasing and is the smaller eigenvalue
of the integral form. This proves \eqref{eq:tensor-bound} for
$0<a\le1/4$.

As $a\downarrow0$, the minimum in the definition of $\beta_s$
is bounded by $1$ and tends to $1-b$ for every $b>0$.
Dominated convergence gives $\beta_s(a)\to\beta_s(0)$, so
\eqref{eq:tensor-bound} extends to $a=0$ by continuity of $h$.
The same proof applies to any weight as in the statement,
with the layer-cake integral taken over $0<t<\infty$.
\end{proof}

We now use Lemma~\ref{lem:tensor-bound} to raise the threshold
$T_s=1/(3s)$ in \eqref{eq:basin-bounds} to $k_0T_s$.
The choice $k_0=28/25$ ensures that $k_0T_s>t_0$ even at $s=0.285$.

\begin{lemma}\label{lem:improved-gradient}
Suppose that $1/4\le s\le0.285$ and set $k_0=28/25$. Then
\[
 |\nabla v|^2\ge3(v-s)\left(\frac1s-\frac{3v}{k_0}\right)
 \qquad\text{in }\Omega_p.
\]
\end{lemma}

\begin{proof}
The claim is immediate at $p$ and wherever $v\ge k_0T_s$.
Fix $x\in\Omega_p$ with $s<t=v(x)<k_0T_s$. By \eqref{eq:basin-identity},
it suffices to prove
\[
 \frac{\Phi(x)-\Phi(p)}{t-s}+2\ge9\left(1-\frac{1}{k_0}\right).
\]

\medskip
\noindent\textbf{Step 1. Integration along the trajectory.}
Along the trajectory from $x$ to $p$, the value of $v$ decreases
strictly to $s$. Since $v\ge L_s(1/4)=T_s$ on $a=1/4$,
the part of the trajectory where $v<T_s$ lies in $a<1/4$.
Indeed, once $v<T_s$, the trajectory cannot cross $a=1/4$
on its way to $p$.

On $[0,1/4]$, $L_s$ increases strictly from $s$ to $T_s$.
Thus \eqref{eq:radial-outer} gives $a\le L_s^{-1}(v)$ whenever
$s<v<T_s$. By \eqref{eq:grad-Psi}, \eqref{eq:tensor-bound}
and the monotonicity of $\beta_s$,
\[
 \frac{\dd(\Phi+2v)}{\dd v}
 =6-\frac{h(\nabla v,\nabla v)}{|\nabla v|^2}
 \ge12\beta_s(a)\ge12\beta_s\bigl(L_s^{-1}(v)\bigr).
\]
Since $h<6I$, the derivative remains positive for $v\ge T_s$.
Extending the last lower bound by zero on $[T_s,k_0T_s]$ gives a
nonincreasing function, whose average on $[s,t]$ is at least
its average on $[s,k_0T_s]$. Integrating along the trajectory
and passing to the limit at $p$, we obtain
\begin{align*}
 \frac{\Phi(x)-\Phi(p)}{t-s}+2
 &\ge\frac{12}{t-s}\int_s^{\min\{t,T_s\}}
      \beta_s\bigl(L_s^{-1}(r)\bigr)\,\dd r\\
 &\ge\frac{12}{k_0T_s-s}\int_s^{T_s}
      \beta_s\bigl(L_s^{-1}(r)\bigr)\,\dd r\\
 &=36\frac{T_s-s}{k_0T_s-s}\int_0^{1/4}
      \beta_s(a)(3-4a)(1-4a)\,\dd a.
\end{align*}
In the last line we used $r=L_s(a)$ and
$L_s'(a)=3(T_s-s)(3-4a)(1-4a)$.

Substituting the definition of $\beta_s$, interchanging the
integrals by Tonelli's theorem and splitting at $a=b$, we find
\[
 \int_0^{1/4}\beta_s(a)(3-4a)(1-4a)\,\dd a
 =\int_0^{1/4}\frac{\mathcal{K}(b)}{U_s(b)^2}\,\dd b,
\]
where, for $0<b\le1/4$,
\begin{align*}
 \mathcal{K}(b)&=(1-b)\int_0^b\frac{(3-4a)(1-4a)}{1-a}\,\dd a
       +b\int_b^{1/4}\frac{(3-4a)(1-4a)}a\,\dd a\\
 &=8b^2-3(1-b)\log(1-b)-\frac72 b-3b\log(4b).
\end{align*}
Set $\mathcal{K}(0)=0$ by continuity. Since $T_s=1/(3s)$, it remains to prove
\begin{equation}\label{eq:integrated-bound}
 4\int_0^{1/4}\frac{\mathcal{K}(b)}{U_s(b)^2}\,\dd b
 >(k_0-1)\frac{1-3s^2/k_0}{1-3s^2}.
\end{equation}

\medskip
\noindent\textbf{Step 2. A uniform lower bound for the integral.}
The right-hand side of \eqref{eq:integrated-bound} increases
with $s$ and at $s=3/10$ equals $255/2044<1/8$.
We show that the left-hand side exceeds $1/8$.

We first prove the rational lower bound
\[
 \mathcal{K}(b)\ge\frac{66b}{5(1+93b/2)}
 \qquad(0\le b\le1/4).
\]
For $0<b\le1/4$, the inequality $-\log(1-b)\ge2b/(2-b)$ gives
\begin{align*}
 \frac{\mathcal{K}(b)}b
 &\ge-3\log(4b)-\frac12+\left(8-\frac3{2-b}\right)b\\
 &\ge-3\log(4b)-\frac12+\frac{31}{5}b.
\end{align*}
With $\zeta=93b$, subtracting $66/[5(1+93b/2)]$ from the last
expression gives a function whose derivative factors as
\[
 \frac{\dd}{\dd \zeta}\left(
 3\log\frac{93}{4\zeta}-\frac12+\frac \zeta{15}-\frac{132}{5(\zeta+2)}
 \right)
 =\frac{(\zeta-1)(\zeta^2-40\zeta+180)}{15\zeta(\zeta+2)^2}.
\]
Since $1<20-2\sqrt{55}<93/4<20+2\sqrt{55}$, the minimum on
$(0,93/4]$ occurs at $1$ or $93/4$. The corresponding values
are $3\log(93/4)-277/30>0$ and $9/2020>0$.
This proves the bound, with equality at $b=0$.

By \eqref{eq:radial-upper},
\[
 U_s(b)=s\,\frac{1+(5/3+3/s^2)b}{1-4b/3}.
\]
To combine the three linear factors in the denominator of the
resulting lower bound, set $q_s=299/18+2/s^2$. The arithmetic--geometric
mean inequality gives
\[
 (1+93b/2)\bigl(1+(5/3+3/s^2)b\bigr)^2\le(1+q_sb)^3.
\]
Using $(1-4b/3)^2\ge1-8b/3$ and then substituting
$r=(q_s+4)b/(1+q_sb)$, we obtain
\begin{align*}
 4\int_0^{1/4}\frac{\mathcal{K}(b)}{U_s(b)^2}\,\dd b
 &\ge\frac{264}{5s^2}\int_0^{1/4}
          \frac{b(1-8b/3)}{(1+q_sb)^3}\,\dd b\\
 &=\frac{264}{5[s(q_s+4)]^2}\int_0^1
     r\left(1-\frac{8r}{3[4+q_s(1-r)]}\right)\dd r.
\end{align*}
On $1/4\le s\le0.285$, we have $q_s>40$ and
$s(q_s+4)=371s/18+2/s$ is decreasing. Hence
$s(q_s+4)\le947/72<66/5$, and
\begin{align*}
 4\int_0^{1/4}\frac{\mathcal{K}(b)}{U_s(b)^2}\,\dd b
 &>\frac{10}{33}\int_0^1
       r\left(1-\frac{2r}{3(11-10r)}\right)\dd r\\
 &=\frac{10}{33}\left(\frac{91}{150}
                     -\frac{121}{1500}\log11\right)\\
 &>\frac{1549}{12375}>\frac18.
\end{align*}
Here we used $\log(93/4)>3.1$ and $\log11<2.4$, both of which
follow from \eqref{eq:log-remainder}. This proves
\eqref{eq:integrated-bound} and hence the lemma.
\end{proof}

We now show that the gradient bounds in $\Omega_p$ apply to the
entire component of $\{v<t\}$ containing $p$.

\begin{lemma}\label{lem:component}
Let $p$, $s$ and $\Omega_p$ be as in Lemma~\ref{lem:basin}.
Suppose that for some $k>0$ with $kT_s=k/(3s)>s$ we have
\begin{equation}\label{eq:basin-gradient}
 |\nabla v|^2\ge 3(v-s)\left(\frac1s-\frac{3v}{k}\right)
 =\frac9k(v-s)(kT_s-v)\qquad\text{in }\Omega_p.
\end{equation}
Then $v\ge kT_s$ on $\partial\Omega_p$. Moreover, for every $s<t\le kT_s$,
\[
 \Omega_{p,t}:=\Omega_p\cap\{v<t\}
\]
is the connected component of $\{v<t\}$ containing $p$.
\end{lemma}

\begin{proof}
We first show that $v>s$ on $\partial\Omega_p$.
Since $p$ is a strict local minimum, we may shrink the ball $V_p$
from the proof of Lemma~\ref{lem:basin} so that
$\overline{V_p}\subset\Omega_p$ and $\min_{\partial V_p}v>s$.
Every forward trajectory starting in $\Omega_p\setminus V_p$ meets
$\partial V_p$ on its way to $p$. Since $v$ decreases along the flow,
\[
 v\ge\min_{\partial V_p}v>s\qquad\text{on }\Omega_p\setminus V_p.
\]
The same bound holds on $\partial\Omega_p$ by continuity, since
$\partial\Omega_p\subset\overline{\Omega_p\setminus V_p}$.

If $\partial\Omega_p\ne\varnothing$, choose $x$ minimizing $v$
on this compact set. Each flow map is a homeomorphism preserving
$\Omega_p$, so
\[
 \Psi_\tau(\partial\Omega_p)
 =\partial\bigl(\Psi_\tau(\Omega_p)\bigr)
 =\partial\Omega_p\qquad \tau\in\mathbb R.
\]
Thus $v(\Psi_\tau(x))$ attains its minimum at $\tau=0$, and
\[
 0=\left.\frac{\dd}{\dd\tau}v(\Psi_\tau(x))\right|_{\tau=0}
 =-\frac{|\nabla v(x)|^2}{v(x)}.
\]
By continuity, \eqref{eq:basin-gradient} holds at $x$, giving
\[
 0=|\nabla v(x)|^2
 \ge\frac9k\bigl(v(x)-s\bigr)\bigl(kT_s-v(x)\bigr).
\]
Since $v(x)>s$, we obtain $v(x)\ge kT_s$, and hence $v\ge kT_s$
on all of $\partial\Omega_p$.

Now fix $s<t\le kT_s$. Since $\{v<t\}$ avoids $\partial\Omega_p$,
\[
 \Omega_{p,t}=\Omega_p\cap\{v<t\}=\overline{\Omega_p}\cap\{v<t\}.
\]
Thus $\Omega_{p,t}$ is both open and closed relative to $\{v<t\}$.
As $p\in\Omega_{p,t}$, the connected component of $\{v<t\}$
containing $p$ lies in $\Omega_{p,t}$.

Conversely, for every $x\in\Omega_{p,t}$, invariance of $\Omega_p$
and monotonicity of $v$ along the flow give
\[
 v(\Psi_\tau(x))\le v(x)<t,\qquad
 \Psi_\tau(x)\in\Omega_{p,t}\qquad \tau\ge0.
\]
The forward trajectory of $x$ together with its limit $p$ is
a connected subset of $\Omega_{p,t}$ containing both points.
Hence $x$ belongs to the same component as $p$.
\end{proof}
In the next section, we apply Lemma~\ref{lem:component}
to estimate the areas of the connected components of
$\{v<t\}$ for $t\le t_0$.

\section{The total mass and the proof of the main theorem}\label{sec:total-mass}

We now prove Proposition~\ref{general-lower}. Suppose, to the contrary,
that $M_v\ge\sqrt{20}$. By \eqref{eq:small-minima} and
Corollary~\ref{cor:two-minima}, $v$ has at most two local minima.
We shall show that
\[
 \int_{\sph}v^{-2}\,\dd\omega_{g_0}<1,
\]
contrary to \eqref{eq:v-moments}.

We split the sphere at the level $t_0=13/10$. On $\{v\ge t_0\}$,
we bound $v^{-2}$ from above by an affine function of $\log v$
whose integral over $\sph$ depends only on $M_v$ and $L$.
To control the error on $\{v<t_0\}$, we first use the gradient
bounds in each basin to estimate the areas of its sublevel sets.

\begin{lemma}\label{lem:area}
Suppose that $M_v\ge\sqrt{20}$. The set $\{v<t_0\}$ has at most
two connected components. Each contains a unique local minimum $p$
of $v$ and equals $\Omega_{p,t_0}$, where $\Omega_p$ is the basin
of attraction of $p$.

For each such $p$, set
\[
 s=v(p),\qquad k=\max\{1,3st_0\},\qquad kT_s=\frac{k}{3s}\ge t_0.
\]
For $s\le t\le t_0$, the normalized area of
$\Omega_{p,t}=\Omega_p\cap\{v<t\}$ satisfies
\begin{equation}\label{eq:area}
 \omega_{g_0}(\Omega_{p,t})
 \le P_k(r):=\sin^2\left(\frac{\sqrt k}{3}\arcsin\sqrt r\right),
 \qquad r=\frac{t-s}{kT_s-s}.
\end{equation}
\end{lemma}

\begin{proof}
Each component of $\{v<t_0\}$ is open in $\sph$ and relatively
closed in $\{v<t_0\}$. Hence $v=t_0$ on its boundary.
The minimum of $v$ on its compact closure is less than $t_0$
and is therefore attained at an interior point $p$.
Since $v$ has at most two local minima, there are at most two
components.

Fix such a minimum $p$. By \eqref{eq:global-gradient} and
\eqref{eq:small-minima}, we have $3/(7M_v)\le s<0.285$.
We verify \eqref{eq:basin-gradient} in $\Omega_p$ for the chosen $k$.
For $k=1$, this follows from \eqref{eq:basin-bounds}.
If $k>1$, then
\[
 s>\frac1{3t_0}=\frac{10}{39}>\frac14,\qquad
 k=3st_0<1.1115<k_0=\frac{28}{25}.
\]
Since $v\ge s$ in $\Omega_p$,
\[
 \frac{\partial}{\partial k}
 \left[3(v-s)\left(\frac1s-\frac{3v}{k}\right)\right]
 =\frac{9v(v-s)}{k^2}\ge0.
\]
Thus the lower bound in Lemma~\ref{lem:improved-gradient}
for $k_0=28/25$ also holds for this smaller value of $k$.

Since $kT_s\ge t_0$, Lemma~\ref{lem:component} identifies the component
containing $p$ with $\Omega_{p,t_0}$. By Lemma~\ref{lem:basin},
$p$ is the only critical point in $\Omega_p$, so it is the unique
local minimum in this component.

Now fix $s<t\le t_0$ and $x\in\Omega_{p,t}\setminus\{p\}$.
Along the forward trajectory of $x$, let $\ell$ denote arc length.
Since the flow is generated by $-\nabla\log v$, we have
\[
 \frac{\dd\ell}{\dd\tau}=\frac{|\nabla v|}{v},\qquad
 \frac{\dd v}{\dd\tau}=-\frac{|\nabla v|^2}{v},\qquad
 \dd\ell=-\frac{\dd v}{|\nabla v|}.
\]
As the trajectory converges to $p$, $v$ decreases from $v(x)$ to $s$.
Bounding the distance by the length of the trajectory and using
\eqref{eq:basin-gradient}, we obtain
\begin{align*}
 \operatorname{dist}(p,x)
 &\le \int_0^\infty
       \frac{|\nabla v|}{v}\bigl(\Psi_\tau(x)\bigr)\,\dd\tau\\
 &\le \frac{\sqrt k}{3}\int_s^{v(x)}
       \frac{\dd\zeta}{\sqrt{(\zeta-s)(kT_s-\zeta)}}\\
 &\le \frac{\sqrt k}{3}\int_s^t
       \frac{\dd\zeta}{\sqrt{(\zeta-s)(kT_s-\zeta)}}\\
 &=\frac{2\sqrt k}{3}\arcsin\sqrt{\frac{t-s}{kT_s-s}}.
\end{align*}
The last equality follows by setting $\zeta=s+(kT_s-s)\sin^2\vartheta$.
The square-root singularities at $s$ and, when $t=kT_s$, at $kT_s$
are integrable.

Thus $\Omega_{p,t}$ lies in the spherical cap centered at $p$ with
the above radius, which is at most $\pi\sqrt k/3<\pi$.
Since a cap of radius $\theta$ has normalized area
$\sin^2(\theta/2)$, this proves \eqref{eq:area} for $s<t\le t_0$.
At $t=s$ both sides vanish since $\Omega_{p,s}=\varnothing$.
\end{proof}

\subsection{An affine bound in \texorpdfstring{$\log v$}{log v} and the error on each component}
\label{subsec:chord}\label{subsec:areas}

To use the lower bound for $L$ in \eqref{mean-sharp}, we bound
$v^{-2}=e^{-2\log v}$ on $\{v\ge t_0\}$ by a decreasing affine
function of $\log v$. The chord of $x\mapsto e^{-2x}$ over
$[\log t_0,\log M_v]$ has slope $-C_v$, where
\[
 C_v=\frac{t_0^{-2}-M_v^{-2}}{\log(M_v/t_0)}>0.
\]
By convexity, for $t_0\le v\le M_v$ we have
\[
 v^{-2}\le M_v^{-2}+C_v\log\frac{M_v}{v}
          =t_0^{-2}+C_v\log\frac{t_0}{v}.
\]
The first expression is convenient for integration over the sphere,
since
\[
 \int_{\sph}\left(M_v^{-2}+C_v\log\frac{M_v}{v}\right)
 \dd\omega_{g_0}
 =M_v^{-2}+C_v(\log M_v-L).
\]

For $v<t_0$, the graph lies above the extension of the chord.
Since $C_v$ depends on the unknown maximum $M_v$, we first estimate
the excess relative to a fixed line. We take the chord corresponding
to $M_v=\sqrt{20}$, whose slope is $-C_0$, where
\[
 C_0=\frac{t_0^{-2}-1/20}{\log(\sqrt{20}/t_0)}.
\]
Both lines agree at $v=t_0$. Thus the error splits as
\begin{align*}
 &v^{-2}-t_0^{-2}-C_v\log\frac{t_0}{v}\\
 &\qquad=
 \left(v^{-2}-t_0^{-2}-C_0\log\frac{t_0}{v}\right)
 +(C_0-C_v)\log\frac{t_0}{v}.
\end{align*}
On each component $\Omega_{p,t_0}$ of $\{v<t_0\}$, we integrate
the error for the fixed slope $-C_0$ and the coefficient of
$C_0-C_v$ separately. This gives
\begin{align*}
 E_p&=\int_{\Omega_{p,t_0}}
     \left(v^{-2}-t_0^{-2}-C_0\log\frac{t_0}{v}\right)
     \dd\omega_{g_0},\\
 N_p&=\int_{\Omega_{p,t_0}}\log\frac{t_0}{v}\,\dd\omega_{g_0}.
\end{align*}
Thus $E_p$ is the error for the reference line, and $(C_0-C_v)N_p$
corrects for the change in slope. Adding these errors to the
integral of the affine function and using \eqref{eq:v-moments} gives
\begin{equation}\label{eq:mass-sum}
 1\le M_v^{-2}+C_v(\log M_v-L)+\sum_p E_p+(C_0-C_v)\sum_p N_p,
\end{equation}
where both sums run over the components of $\{v<t_0\}$.

To see why a lower bound for $C_0-C_v$ is useful, regroup the
terms involving $C_v$ in \eqref{eq:mass-sum} as
\begin{align*}
 &C_v(\log M_v-L)+(C_0-C_v)\sum_p N_p\\
 &\qquad=C_0(\log M_v-L)
 -(C_0-C_v)\left(\log M_v-L-\sum_p N_p\right).
\end{align*}
The factor multiplying $-(C_0-C_v)$ is nonnegative, since
\[
 \log M_v-L-\sum_p N_p
 =\int_{\sph}\log\frac{M_v}{\max\{v,t_0\}}\,\dd\omega_{g_0}
 \ge0.
\]
We measure the change in slope from $M_v=\sqrt{20}$ in terms of
$\mu=\sqrt{20}/M_v\in(0,1]$.

\begin{lemma}\label{lem:slope}
For $M_v\ge\sqrt{20}$, we have
\[
 0.4384<C_0<0.439,\qquad
 0.74<C_0t_0^2<2,\qquad
 C_0-C_v\ge\frac{1-\mu}{4}.
\]
\end{lemma}

\begin{proof}
By \eqref{eq:log-remainder},
\[
 1.2355<\log\frac{\sqrt{20}}{t_0}
 =\frac12\log\frac{20}{t_0^2}<1.2356.
\]
The first two bounds follow from the definition of $C_0$ and
$t_0=13/10$.

Since $M_v^{-2}=\mu^2/20$ and
$\log(M_v/t_0)=\log(\sqrt{20}/t_0)-\log\mu$, we have
\[
 (C_0-C_v)\log\frac{M_v}{t_0}
 =-C_0\log\mu-\frac{1-\mu^2}{20}.
\]
By convexity of $t\mapsto 1/t$,
\[
 -\log\mu=\int_\mu^1\frac{\dd t}{t}
 \ge\frac{2(1-\mu)}{1+\mu}.
\]
Since $C_0>(1-\mu)/4$, we may use this lower bound to obtain
\begin{align*}
 &\left(C_0-C_v-\frac{1-\mu}{4}\right)
   \log\frac{M_v}{t_0}\\
 &\quad=\left(C_0-\frac{1-\mu}{4}\right)(-\log\mu)
       -\frac{1-\mu^2}{20}
       -\frac{1-\mu}{4}\log\frac{\sqrt{20}}{t_0}\\
 &\quad\ge\frac{1-\mu}{1+\mu}
 \left(2C_0-\frac{1-\mu}{2}-\frac{(1+\mu)^2}{20}
       -\frac{1+\mu}{4}\log\frac{\sqrt{20}}{t_0}\right)\\
 &\quad\ge\frac{1-\mu}{1+\mu}
 \bigl(0.0179+\mu(0.0911-0.05\mu)\bigr)\ge0.
\end{align*}
The last line uses $C_0>0.4384$, $\log(\sqrt{20}/t_0)<1.2356$
and $0<\mu\le1$. Since $\log(M_v/t_0)>0$, the claim follows.
\end{proof}

We next use the area bound \eqref{eq:area} to prove that on each
component $\Omega_{p,t_0}$,
\begin{equation}\label{eq:component-estimates}
 N_p\le0.22,\qquad E_p\le\frac{1-\mu}{3}+0.29\mu.
\end{equation}
Since there are at most two components, these estimates and
Lemma~\ref{lem:slope} will give a contradiction in \eqref{eq:mass-sum}
once we apply the lower bound for $L$ in \eqref{mean-sharp}.

\begin{lemma}\label{lem:area-polynomial}
For $1\le k\le k_0=1.12$ and $0\le r\le1$, the function $P_k$ in
\eqref{eq:area} satisfies
\begin{equation}\label{eq:area-polynomial}
 P_k(r)\le\frac{k}{9}\sum_{j=1}^5 c_jr^j\le\frac{kr}{4},
 \qquad (c_1,\ldots,c_5)=(1,0.30,0.16,0.11,0.68).
\end{equation}
\end{lemma}

\begin{proof}
Since $x\mapsto\sin^2\bigl((\sqrt k/3)\arcsin x\bigr)$ is even
and analytic for $|x|<1$ and vanishes at zero, we may write
\[
 P_k(r)=\sum_{j=1}^{\infty}p_j(k)r^j,\qquad 0\le r<1.
\]
To find the coefficients, put $r=\sin^2\theta$ with
$0<\theta<\pi/2$. Since $P_k(\sin^2\theta)=\sin^2(\sqrt k\,\theta/3)$,
the chain rule gives, with primes denoting derivatives in $r$,
\[
 \frac{\dd^2}{\dd\theta^2}P_k(\sin^2\theta)
 =4r(1-r)P_k''(r)+2(1-2r)P_k'(r)
 =\frac{2k}{9}\bigl(1-2P_k(r)\bigr).
\]
Thus
\[
 r(1-r)P_k''+\left(\tfrac12-r\right)P_k'
 +\frac{k}{9}P_k=\frac{k}{18}.
\]
Comparing coefficients gives
\[
 p_1(k)=\frac{k}{9},\qquad
 (j+1)\left(j+\tfrac12\right)p_{j+1}(k)
 =\left(j^2-\frac{k}{9}\right)p_j(k)
 \quad(j\ge1).
\]
The recurrence factor is positive and decreases with $k$.
Since $p_1(k)=kp_1(1)$, induction gives
$0<p_j(k)\le kp_j(1)$ for all $j\ge1$.
By monotone convergence and continuity at $r=1$,
\[
 \sum_{j=1}^{\infty}p_j(k)=P_k(1),\qquad
 \sum_{j=1}^{\infty}p_j(1)=\sin^2\frac{\pi}{6}=\frac14.
\]
In particular, $P_k(r)\le kP_1(r)$ on $[0,1]$.

For $k=1$, the recurrence gives
\[
 9\bigl(p_1(1),p_2(1),p_3(1),p_4(1)\bigr)
 =\left(1,\frac8{27},\frac{112}{729},\frac{640}{6561}\right).
\]
Thus $9p_j(1)\le c_j$ for $1\le j\le4$.
Since $r^j-r^5$ is nonnegative for $j\le4$ and nonpositive
for $j\ge5$, we obtain
\begin{align*}
 9P_1(r)
 &=\frac94r^5+9\sum_{j=1}^{\infty}p_j(1)(r^j-r^5)\\
 &\le\frac94r^5+\sum_{j=1}^4c_j(r^j-r^5)
 =\sum_{j=1}^5c_jr^j,
\end{align*}
where $c_5=9/4-\sum_{j=1}^4c_j=0.68$.
The linear bound follows from $r^j\le r$ and
$\sum_{j=1}^5c_j=9/4$.
\end{proof}

Fix a component $\Omega_{p,t_0}$ with minimum value $s$ as in
Lemma~\ref{lem:area}. We use the linear bound for $N_p$ and the
sharper polynomial bound for $E_p$, whose weight grows like $2t^{-3}$
near zero. To normalize the interval $s\le t\le t_0$, set
\[
 \sigma=\frac{s}{t_0},\qquad
 y=\frac{t}{t_0},\qquad
 A_0=3t_0^2=5.07.
\]
Then $0<\sigma<0.22$, $\sigma\le y\le1$, and $k=\max\{1,A_0\sigma\}$.
Since $kT_s=k/(3s)$, the variable $r$ in \eqref{eq:area} becomes
\[
 r=\frac{t-s}{kT_s-s}=\chi(\sigma)\,(y-\sigma),\qquad
 \chi(\sigma)=\frac{t_0}{kT_s-s}=\frac{A_0\sigma}{k-A_0\sigma^2}.
\]

\begin{lemma}
\label{lem:component-integrals}
On each component $\Omega_{p,t_0}$ we have
\begin{equation}\label{eq:moment-bound}
 N_p<0.22,\qquad
 E_p\le\mathcal E(\sigma):=\frac{k}{3A_0}\sum_{j=1}^5c_j\chi^jH_j(\sigma),
\end{equation}
where, for $0<\sigma<1$ and $j\ge0$,
\[
 H_j(\sigma)=\int_\sigma^1
 (y-\sigma)^j\left(\frac2{y^3}-\frac{0.74}{y}\right)\dd y.
\]
\end{lemma}

\begin{proof}
For $s\le v<t_0$, we have
\begin{align*}
 \log\frac{t_0}{v}
 &=\int_v^{t_0}\frac{\dd t}{t},\\
 v^{-2}-t_0^{-2}-C_0\log\frac{t_0}{v}
 &=\int_v^{t_0}\left(\frac2{t^3}-\frac{C_0}{t}\right)\dd t.
\end{align*}
Both integrands are positive since $C_0t_0^2<2$ by
Lemma~\ref{lem:slope}. As $\Omega_{p,t_0}\cap\{v<t\}=\Omega_{p,t}$
for $s<t\le t_0$, Tonelli's theorem gives
\begin{align*}
 N_p&=\int_s^{t_0}\omega_{g_0}(\Omega_{p,t})\,\frac{\dd t}{t},\\
 E_p&=\int_s^{t_0}\omega_{g_0}(\Omega_{p,t})
     \left(\frac2{t^3}-\frac{C_0}{t}\right)\dd t.
\end{align*}

For $N_p$, the area estimate \eqref{eq:area} and the linear bound
in \eqref{eq:area-polynomial} give
\[
 N_p\le\frac{k\chi}{4}\int_\sigma^1\frac{y-\sigma}{y}\,\dd y
 =\frac{k\chi}{4}(1-\sigma+\sigma\log\sigma).
\]
Since $k\ge A_0\sigma$ and $\log\sigma\le\sigma-1$,
\[
 k\chi=\frac{A_0\sigma}{1-A_0\sigma^2/k}
 \le\frac{A_0\sigma}{1-\sigma},
 \qquad
 1-\sigma+\sigma\log\sigma\le(1-\sigma)^2.
\]
As $\sigma(1-\sigma)$ is increasing for $0<\sigma<0.22$, we obtain
\[
 N_p\le\frac{A_0\sigma(1-\sigma)}4
 \le\frac{5.07\cdot0.22\cdot0.78}{4}<0.22.
\]

For $E_p$, substituting $t=t_0y$ and using the polynomial bound
in \eqref{eq:area-polynomial}, we obtain
\begin{align*}
 E_p&=\frac1{t_0^2}\int_\sigma^1\omega_{g_0}(\Omega_{p,t_0y})
     \left(\frac2{y^3}-\frac{C_0t_0^2}{y}\right)\dd y\\
 &\le\frac{k}{9t_0^2}\sum_{j=1}^5c_j\chi^j
     \int_\sigma^1(y-\sigma)^j
     \left(\frac2{y^3}-\frac{C_0t_0^2}{y}\right)\dd y\\
 &\le\frac{k}{3A_0}\sum_{j=1}^5c_j\chi^jH_j(\sigma)
 =\mathcal E(\sigma).
\end{align*}
The last inequality follows from $C_0t_0^2>0.74$ and $9t_0^2=3A_0$.
\end{proof}

Since $k=\max\{1,A_0\sigma\}$ changes form at $\sigma=1/A_0$, we
next prove that $\mathcal E$ is convex on $(0,1/A_0]$ and bounded
above by $0.29$ on $[1/A_0,0.22]$.

\subsection{Convexity on the first interval}\label{subsec:convexity}

For $0<\sigma<1/A_0$, we have $k=1$ and $A_0\sigma^2<\sigma<1/5$.
With primes denoting derivatives in $\sigma$, we have
\[
 \chi=\frac{A_0\sigma}{1-A_0\sigma^2},\qquad
 \chi'=\frac{A_0(1+A_0\sigma^2)}{(1-A_0\sigma^2)^2},\qquad
 \chi''=\frac{2A_0^2\sigma(3+A_0\sigma^2)}{(1-A_0\sigma^2)^3}.
\]
For $j\ge1$, differentiation under the integral sign gives
$H_j'=-jH_{j-1}$, since the integrand vanishes at $y=\sigma$.
Thus for $j\ge2$,
\begin{equation}\label{eq:second-derivative}
 \frac{(\chi^jH_j)''}{j\chi^{j-2}}
 =\bigl((j-1)(\chi')^2+\chi \chi''\bigr)H_j
  -2j\chi \chi'H_{j-1}+(j-1)\chi^2H_{j-2}.
\end{equation}
The only negative term is the cross term. After division by
$(\chi')^2H_j$, it becomes
\[
 -2j\frac{\chi}{\chi'}\frac{H_{j-1}}{H_j}
 =-2j\frac{1-A_0\sigma^2}{1+A_0\sigma^2}\frac{\sigma H_{j-1}}{H_j}.
\]
This leads us to compare successive moments.

\begin{lemma}
\label{lem:moment-ratios}
For $j\ge1$ and $0<\sigma<1$, the ratio
\[
 r_j(\sigma)=\frac{\sigma H_{j-1}(\sigma)}{H_j(\sigma)}
\]
is nonincreasing in $j$ and nondecreasing in $\sigma$.
\end{lemma}

\begin{proof}
For $j\ge2$, Cauchy--Schwarz gives $H_{j-1}^2\le H_{j-2}H_j$,
so
\[
 r_j=\frac{\sigma H_{j-1}}{H_j}
 \le\frac{\sigma H_{j-2}}{H_{j-1}}=r_{j-1}.
\]

Now fix $j$ and take $0<\sigma_1<\sigma_2<1$.
For $i=1,2$, let $f_i$ be the weight
\[
 \frac{t^{j-1}}{(1+t)^3}
 \bigl(2-0.74\sigma_i^2(1+t)^2\bigr),
 \qquad 0<t<1/\sigma_i-1,
\]
normalized to have integral one. Substituting $y=\sigma_i(1+t)$
in $H_j$ and $H_{j-1}$ gives
\[
 \frac1{r_j(\sigma_i)}
 =\frac{H_j(\sigma_i)}{\sigma_i H_{j-1}(\sigma_i)}
 =\int_0^{1/\sigma_i-1}t f_i(t)\,\dd t.
\]
On $0<t<1/\sigma_2-1$, the ratio $f_2/f_1$ is a positive
constant times
\[
 \frac{2-0.74\sigma_2^2(1+t)^2}{2-0.74\sigma_1^2(1+t)^2},
\]
which decreases with $t$. Extend $f_2$ by zero to
$(0,1/\sigma_1-1)$. Since $f_2/f_1$ is nonincreasing and both
weights have integral one, $f_2-f_1$ changes sign only from
positive to negative. Thus for some $t_*$,
$(t-t_*)(f_2(t)-f_1(t))\le0$ almost everywhere. Consequently,
\[
 \frac1{r_j(\sigma_2)}-\frac1{r_j(\sigma_1)}
 =\int_0^{1/\sigma_1-1}
 (t-t_*)\bigl(f_2(t)-f_1(t)\bigr)\,\dd t
 \le0.
\]
Hence $r_j(\sigma_1)\le r_j(\sigma_2)$.
\end{proof}

\begin{lemma}\label{lem:convexity}
The function $\mathcal E$ in \eqref{eq:moment-bound} satisfies
$\mathcal E''(\sigma)>0$ for $0<\sigma<1/A_0$ and is strictly
convex on $(0,1/A_0]$.
\end{lemma}

\begin{proof}
Since $k=1$, \eqref{eq:moment-bound} gives
\[
 3A_0\mathcal E(\sigma)
 =\chi H_1+0.30\chi^2H_2+\sum_{j=3}^5c_j\chi^jH_j.
\]
We use the bounds
\[
 r_2(1/5)<0.75,\qquad
 r_3(3/20)<0.36,\qquad
 r_3(1/5)<0.474,
\]
which are verified in Subsection~\ref{subsec:endpoint}.

\medskip
\noindent\textbf{The terms with $j\ge3$.}
By Lemma~\ref{lem:moment-ratios}, $r_j(\sigma)\le r_3(\sigma)$.
For $\sigma\ge3/20$, we also have $A_0\sigma^2\ge A_0(3/20)^2>1/9$,
so $(1-A_0\sigma^2)/(1+A_0\sigma^2)\le4/5$. Hence
\[
 \frac{1-A_0\sigma^2}{1+A_0\sigma^2}r_j(\sigma)
 \le
 \begin{cases}
 r_3(3/20)<0.36, & 0<\sigma\le3/20,\\
 \tfrac45 r_3(1/5)<0.38, & 3/20<\sigma<1/A_0.
 \end{cases}
\]
Using $\chi''\ge0$ and $H_{j-2}/H_j\ge(H_{j-1}/H_j)^2$
in \eqref{eq:second-derivative}, we obtain
\begin{align*}
 \frac{(\chi^jH_j)''}{j\chi^{j-2}(\chi')^2H_j}
 &\ge (j-1)-2j\frac{1-A_0\sigma^2}{1+A_0\sigma^2}r_j
      +(j-1)\left(\frac{1-A_0\sigma^2}{1+A_0\sigma^2}r_j\right)^2\\
 &=(j-1)\left(1-\frac{1-A_0\sigma^2}{1+A_0\sigma^2}r_j\right)^2
      -2\frac{1-A_0\sigma^2}{1+A_0\sigma^2}r_j\\
 &\ge 2(0.62)^2-0.76=0.0088>0.
\end{align*}

\medskip
\noindent\textbf{The first two terms.}
The preceding estimate does not give a positive lower bound for
$j=2$, so we estimate $(\chi H_1+0.30\chi^2H_2)''$ directly.
By Lemma~\ref{lem:moment-ratios},
$r_2(\sigma)\le r_2(1/5)<3/4$, hence $H_2\ge(4/3)\sigma H_1$.
Direct integration gives
\[
 H_1=\int_\sigma^1(y-\sigma)
      \left(\frac2{y^3}-\frac{0.74}{y}\right)\dd y
 =\frac{(1-\sigma)^2}{\sigma}
  -0.74(1-\sigma+\sigma\log\sigma).
\]
In particular, $\sigma H_1\le(1-\sigma)^2\le1-A_0\sigma^2$.
Dropping the nonnegative $H_0$ term in \eqref{eq:second-derivative}
and using $8-32A_0\sigma^2>0$, we obtain
\begin{align*}
 \frac{(1-A_0\sigma^2)^3}{2A_0^2}(\chi^2H_2)''
 &\ge\frac{1+8A_0\sigma^2+3A_0^2\sigma^4}{1-A_0\sigma^2}H_2-4(1+A_0\sigma^2)\sigma H_1\\
 &\ge\frac{-8+32A_0\sigma^2+24A_0^2\sigma^4}{3(1-A_0\sigma^2)}\,\sigma H_1\\
 &\ge-\frac{8-32A_0\sigma^2}{3}\frac{\sigma H_1}{1-A_0\sigma^2}
 \ge-\frac{8-32A_0\sigma^2}{3}.
\end{align*}

For the first term, we have
\[
 \frac{\chi H_1}{A_0}
 =\frac{(1-\sigma)^2
       -0.74(\sigma-\sigma^2+\sigma^2\log\sigma)}{1-A_0\sigma^2}.
\]
Differentiating twice gives
\begin{align*}
 \frac{(1-A_0\sigma^2)^3}{A_0}(\chi H_1)''
 &=2A_0+2-12A_0\sigma+(6A_0+6-4A_0\sigma)A_0\sigma^2\\
 &\quad+0.74\bigl[A_0^2\sigma^4+(8-2A_0\sigma)A_0\sigma^2-6A_0\sigma
                  -1-2(1+3A_0\sigma^2)\log\sigma\bigr].
\end{align*}
Since $A_0\sigma\le1$ and $-\log\sigma\ge\log5>1.6$, the bracket
is at least $15.6A_0\sigma^2-6A_0\sigma+2.2$. Thus
\[
 \frac{(1-A_0\sigma^2)^3}{A_0}(\chi H_1)''
 \ge 2A_0+3.628-16.44A_0\sigma+(6A_0+13.544)A_0\sigma^2.
\]
Multiplying the bound for $(\chi^2H_2)''$ by $0.60A_0$ and adding it
to the last inequality, we obtain
\begin{align*}
 &\frac{(1-A_0\sigma^2)^3}{A_0}\bigl(\chi H_1+0.30\chi^2H_2\bigr)''\\
 &\quad\ge 2A_0+3.628-16.44A_0\sigma
          +(6A_0+13.544)A_0\sigma^2-0.20A_0(8-32A_0\sigma^2)\\
 &\quad=0.4A_0+3.628-16.44A_0\sigma+(12.4A_0+13.544)A_0\sigma^2\\
 &\quad\ge 360\sigma^2-84\sigma+5
 =\frac{(60\sigma-7)^2+1}{10}>0.
\end{align*}
The last inequality uses $A_0=5.07$.
Since $c_3,c_4,c_5>0$, combining the two parts gives
$\mathcal E''(\sigma)>0$. Continuity at $\sigma=1/A_0$ extends
strict convexity to $(0,1/A_0]$.
\end{proof}

\subsection{Endpoint values and the second interval}\label{subsec:endpoint}

We first verify the bounds on $r_2$ and $r_3$ used in
Lemma~\ref{lem:convexity} and compute the endpoint values needed
to estimate $\mathcal E$.

\begin{lemma}\label{lem:endpoint-estimates}
The function $\mathcal E$ extends continuously to $\sigma=0$ with
$\mathcal E(0)=1/3$. The following bounds hold, with an error of
less than $10^{-6}$ in the middle column.
\[
\begin{array}{@{}ccl@{}}
 \toprule
 \sigma & -\log\sigma\ \text{(approx.)} & \text{Bounds}\\
 \midrule
 1/14 & 2.639057 & \mathcal E(1/14)<0.2886\\
 3/20 & 1.897120 & r_3(3/20)<0.358\\
 1/5  & 1.609438 & r_2(1/5)<0.701,\quad r_3(1/5)<0.474\\
 1/A_0  & 1.623341 & \displaystyle
   \sum_{j=2}^5\frac{c_jH_j(1/A_0)}{(1-1/A_0)^j}<0.758\\
 \bottomrule
\end{array}
\]
\end{lemma}

\begin{proof}
Recall that
\[
 H_1(\sigma)=\frac{(1-\sigma)^2}{\sigma}
             -0.74(1-\sigma+\sigma\log\sigma).
\]
As $\sigma\downarrow0$, we have $k=1$, $\chi\sim A_0\sigma$ and
$\sigma H_1(\sigma)\to1$. For $j\ge2$,
\[
 0\le H_j(\sigma)\le 2\int_\sigma^1 y^{j-3}\,\dd y
 =
 \begin{cases}
 -2\log\sigma, & j=2,\\[2pt]
 2(1-\sigma^{j-2})/(j-2), & j\ge3.
 \end{cases}
\]
Thus $\chi H_1\to A_0$ and $\chi^jH_j\to0$ for $j\ge2$, giving
$\mathcal E(0+)=1/3$ by \eqref{eq:moment-bound}.

For the table, expand $(y-\sigma)^j$ and use
\begin{align*}
 H_j(\sigma)
 &=\sum_{i=0}^j\binom ji(-\sigma)^{j-i}
   \int_\sigma^1
   \left(2y^{i-3}-0.74y^{i-1}\right)\dd y,\\
 \int_\sigma^1 y^{m-1}\,\dd y
 &=
 \begin{cases}
 (1-\sigma^m)/m, & m\ne0,\\
 -\log\sigma, & m=0.
 \end{cases}
\end{align*}
Only $i=0$ and $i=2$ contribute logarithms. In particular,
\begin{align*}
 H_2(\sigma)
 &=-(2-0.74\sigma^2)\log\sigma
   -3.37+5.48\sigma-2.11\sigma^2,\\
 H_3(\sigma)
 &=(6\sigma-0.74\sigma^3)\log\sigma
   +\frac{263}{150}+4.11\sigma-8.22\sigma^2
   +\frac{707}{300}\sigma^3.
\end{align*}
For example, at $\sigma=1/5$ we obtain
\[
 r_2(1/5)
 =\frac{H_1(1/5)}{5H_2(1/5)}
 =\frac{2.608+0.148\log5}{5(1.9704\log5-2.3584)}.
\]

To verify the middle column, factor out powers of two as follows.
\[
 14=2^3\cdot\frac74,\qquad
 \frac{20}3=2^2\cdot\frac53,\qquad
 5=2^2\cdot\frac54,\qquad
 A_0=2^2\cdot\frac{507}{400}.
\]
Applying \eqref{eq:log-remainder} with $n=7$ to $\log 2$ and the
logarithms of the remaining factors gives the stated accuracy.
For each row, evaluate the moments at the two endpoints of the
indicated interval for $-\log\sigma$ (the printed value $\pm10^{-6}$).
Since $H_j>0$, we can clear the denominator in each bound on
$r_j=\sigma H_{j-1}/H_j$. Both sides of every resulting inequality
are affine in $-\log\sigma$, so these two checks suffice.
For instance, using $1.609437$ and $1.609439$ for $\log5$ gives
$r_2(1/5)<0.700314$ and $r_3(1/5)<0.473148$.

In the first and last rows, $k=1$ and $\chi$ takes the values
$7098/19093$ and $507/407$, respectively. Rounding up each term
to four decimal places gives
\begin{align*}
 \mathcal E(1/14)
 &<\frac{4.2841+0.0945+0.0072+0.0010+0.0015}{15.21}
 <0.2886,\\
 \sum_{j=2}^5\frac{c_jH_j(1/A_0)}{(1-1/A_0)^j}
 &<0.3859+0.1084+0.0482+0.2154
 =0.7579<0.758.\qedhere
\end{align*}
\end{proof}

\begin{lemma}\label{lem:second-interval}
For $1/A_0\le\sigma\le0.22$, we have $\mathcal E(\sigma)<0.29$.
\end{lemma}

\begin{proof}
On this interval $k=A_0\sigma$ and $\chi=1/(1-\sigma)$.
Substituting the formula for $H_1$ into \eqref{eq:moment-bound} gives
\begin{align*}
 3\mathcal E(\sigma)
 &=\sigma\sum_{j=1}^5\frac{c_jH_j(\sigma)}{(1-\sigma)^j}\\
 &=1-\sigma-0.74\sigma
   \left(1+\frac{\sigma\log\sigma}{1-\sigma}\right)
   +\sigma\sum_{j=2}^5\frac{c_jH_j(\sigma)}{(1-\sigma)^j}.
\end{align*}

For $j\ge2$, we have
\[
 \frac{H_j(\sigma)}{(1-\sigma)^j}
 =\int_\sigma^1
   \left(\frac{y-\sigma}{1-\sigma}\right)^j
   \left(\frac2{y^3}-\frac{0.74}{y}\right)\dd y.
\]
As $\sigma$ increases, the interval of integration shrinks and the
nonnegative integrand is nonincreasing, since
\[
 \frac{\partial}{\partial\sigma}
 \left(\frac{y-\sigma}{1-\sigma}\right)
 =\frac{y-1}{(1-\sigma)^2}\le0
 \qquad(\sigma\le y\le1).
\]
Thus the sum over $j=2,\ldots,5$ is at most its value at $1/A_0$,
which is less than $0.758$ by Lemma~\ref{lem:endpoint-estimates}.

Since $-\sigma\log\sigma$ is increasing for $0<\sigma\le0.22<1/e$,
\eqref{eq:log-remainder} gives
\[
 -\sigma\log\sigma\le-0.22\log(0.22)<0.334,\qquad
 1+\frac{\sigma\log\sigma}{1-\sigma}
 >1-\frac{0.334}{0.78}>0.57.
\]
Combining the two estimates and using $\sigma\ge1/A_0$, we obtain
\[
 3\mathcal E(\sigma)
 \le1-(1+0.74\cdot0.57-0.758)\sigma
 \le1-\frac{0.6638}{5.07}<0.87.\qedhere
\]
\end{proof}

\begin{cor}\label{cor:component-error}
On each component $\Omega_{p,t_0}$ of $\{v<t_0\}$ we have
\[
 N_p<0.22,\qquad E_p\le\frac{1-\mu}{3}+0.29\mu.
\]
\end{cor}

\begin{proof}
By \eqref{eq:moment-bound}, $N_p<0.22$ and $E_p\le\mathcal E(\sigma)$.
Since $s\ge3/(7M_v)$ by \eqref{eq:global-gradient} and
$t_0\sqrt{20}<6$, we have
\[
 \sigma=\frac{s}{t_0}
 \ge\frac{3\mu}{7t_0\sqrt{20}}\ge\frac{\mu}{14}.
\]

By Lemmas~\ref{lem:convexity} and~\ref{lem:endpoint-estimates},
$\mathcal E$ is convex on $[0,1/A_0]$. Its maximum on
$[\mu/14,1/A_0]$ is therefore attained at an endpoint.
On $[1/A_0,0.22]$, Lemma~\ref{lem:second-interval} gives
$\mathcal E<0.29$. Hence
\[
 E_p\le\mathcal E(\sigma)
 \le\max\{\mathcal E(\mu/14),0.29\}.
\]

Finally, since $0<\mu\le1$ and $1/14<1/A_0$, the chord on $[0,1/14]$
gives
\[
 \mathcal E(\mu/14)
 \le(1-\mu)\mathcal E(0)+\mu\mathcal E(1/14)
 \le\frac{1-\mu}{3}+0.29\mu.
\]
The right-hand side is at least $0.29$, so it bounds both terms
in the maximum. This proves \eqref{eq:component-estimates}.
\end{proof}

\subsection{Completion of the proof}

\begin{proof}[Proof of Proposition~\ref{general-lower}]
Let $u$ be a smooth solution of \eqref{pde}. Suppose, to the contrary,
that $\min_{\sph}e^u\le1/20$. Then
\[
 M_v=(\min_{\sph}e^u)^{-1/2}\ge\sqrt{20},
 \qquad 0<\mu=\frac{\sqrt{20}}{M_v}\le1.
\]

We begin by bounding the integral of the affine function in
\eqref{eq:mass-sum}.
By \eqref{mean-sharp} and $M_v^2\ge20$,
\[
 \log M_v-L
 <3(1-\log2)-\frac{3}{M_v^2}
     \left(0.742-\frac{1.86}{M_v^2}\right)
 \le0.921-\frac{1.76}{M_v^2},
\]
since $3(1-\log2)<0.921$ and
$3(0.742-1.86/20)=1.947>1.76$.
By Lemma~\ref{lem:slope}, $0<C_v\le C_0<0.439$, so
$1-1.76C_v>0$. Hence
\begin{align*}
 \frac1{M_v^2}+C_v(\log M_v-L)
 &\le0.921C_v+\frac{1-1.76C_v}{M_v^2}\\
 &\le\frac1{20}+\left(0.921-\frac{1.76}{20}\right)C_v\\
 &=0.05+0.833C_v.
\end{align*}

Substituting this bound into \eqref{eq:mass-sum} and writing
$C_v=C_0-(C_0-C_v)$, we obtain
\begin{align*}
 1&\le0.05+0.833C_v+\sum_p E_p+(C_0-C_v)\sum_p N_p\\
  &=0.05+0.833C_0+\sum_p E_p
    -(C_0-C_v)\left(0.833-\sum_p N_p\right).
\end{align*}

By Lemma~\ref{lem:area}, $\{v<t_0\}$ has at most two connected
components. Corollary~\ref{cor:component-error} therefore gives
\[
 \sum_p N_p\le2\cdot0.22=0.44,\qquad
 \sum_p E_p\le2\left(\frac{1-\mu}{3}+0.29\mu\right).
\]
Together with $C_0<0.439$, these bounds give
\begin{align*}
 0.05+0.833C_0
 &<0.05+0.833\cdot0.439=0.415687<0.416,\\
 0.833-\sum_p N_p
 &\ge0.833-0.44=0.393>0.
\end{align*}

Since the factor multiplying $-(C_0-C_v)$ is positive, we can use
the lower bound $C_0-C_v\ge(1-\mu)/4$ from Lemma~\ref{lem:slope}.
We conclude that
\begin{align*}
 1&<0.416+2\left(\frac{1-\mu}{3}+0.29\mu\right)
       -\frac{0.393}{4}(1-\mu)\\
  &=0.416+2\cdot0.29
    +\left[2\left(\frac13-0.29\right)
       -\frac{0.393}{4}\right](1-\mu)\\
  &=0.996-\frac{139}{12000}(1-\mu)
    \le0.996<1.
\end{align*}
This contradiction proves that $\min_{\sph}e^u>1/20$.
\end{proof}

\begin{proof}[Proof of Theorem~\ref{analytic}]
Let $u$ be a smooth solution of \eqref{pde}.
By Proposition~\ref{general-lower}, $v=e^{-u/2}<\sqrt{20}$ on $\sph$.
At a maximum point of $\Phi$, Lemma~\ref{positive} gives
$\nabla u=0$ and $u\le0$, so $1\le v<\sqrt{20}$ there.
Since $7v+3/v$ is increasing for $v\ge1$, \eqref{h-Phi} gives
\[
 \max_{\sph}\Phi=7v+\frac3v
 <7\sqrt{20}+\frac3{\sqrt{20}}
 =\frac{143}{\sqrt{20}}<32.
\]
By Proposition~\ref{key}, every nonconstant solution satisfies
$\max_{\sph}\Phi>32$. Thus $u$ is constant, and \eqref{pde} gives
$e^u=1$, hence $u\equiv0$.
\end{proof}

\appendix
\section{Proofs of Corollaries~\ref{geom} and~\ref{ball}}\label{geometry}

\subsection{Reduction to the mean field equation}
We recall the reduction in \cite[Proposition~9 and (3-15)--(3-19)]{sun},
keeping track of the constraint in \eqref{stable}. The argument
uses $R_g\ge0$ only along $\Sigma$ and does not require completeness
of the ambient manifold.

\begin{lemma}\label{reduction}
Under the hypotheses of Corollary~\ref{geom}, normalize $|\Sigma|=4\pi$.
Then $R_g=0$ and $\II^\circ=0$ along $\Sigma$. Moreover, there exist
conformal coordinates in which $g_\Sigma=e^u g_0$, where $u$ is a
stable solution of \eqref{pde} in the sense of \eqref{constraint}.
\end{lemma}

\begin{proof}
Since rescaling the ambient metric $g$ by a positive constant
preserves both stability and the vanishing of the Hawking mass,
we may assume that $|\Sigma|=4\pi$. As $H$ is constant, the
assumption $m_H(\Sigma)=0$ yields
\[
  4\pi H^2
  =\int_\Sigma H^2\,\dd A_{g_\Sigma}
  =16\pi,
\]
and hence $H^2=4$. By the Gauss equation,
\[
  2K=R_g-2\Ric_g(\nu,\nu)+H^2-|\II|^2,
\]
where $K$ denotes the Gaussian curvature of $\Sigma$.
Using the decomposition
\[
  |\II|^2=|\II^\circ|^2+\frac12 H^2,
\]
we obtain
\begin{align}\label{app:gauss}
  |\II|^2+\Ric_g(\nu,\nu)
  =\frac12\bigl(R_g+H^2+|\II|^2\bigr)-K=3-K+\frac12\bigl(R_g+|\II^\circ|^2\bigr).
\end{align}

By the uniformization theorem and Hersch's lemma~\cite{hersch},
we may conformally identify $\Sigma$ with $\sph$ so that the
coordinate functions $\xi_i$ of the standard inclusion
$\xi:\sph\hookrightarrow\mathbb R^3$ satisfy
\begin{align}\label{app:hersch}
  \int_\Sigma \xi_i\,\dd A_{g_\Sigma}=0,\qquad i=1,2,3.
\end{align}
Thus each $\xi_i$ is admissible in \eqref{stable}.
In these coordinates,
\[
  g_\Sigma=e^u g_0,\qquad
  \dd A_{g_\Sigma}=e^u\,\dd A_{g_0}=4\pi e^u\,\dd\omega_{g_0}.
\]

By the conformal invariance of the Dirichlet energy in
dimension two, together with
$\Delta\xi_i=-2\xi_i$ and $\sum_{i=1}^3\xi_i^2=1$, we have
\begin{align}\label{app:energy}
  \sum_{i=1}^3\int_\Sigma
  |\nabla_\Sigma\xi_i|^2\,\dd A_{g_\Sigma}
  &=\sum_{i=1}^3\int_{\sph}
  |\nabla\xi_i|^2\,\dd A_{g_0}=-\sum_{i=1}^3\int_{\sph}
  \xi_i\Delta\xi_i\,\dd A_{g_0}\nonumber\\
  &=2\int_{\sph}\sum_{i=1}^3\xi_i^2\,\dd A_{g_0}=8\pi.
\end{align}
Using \eqref{stable}, \eqref{app:energy} and the Gauss--Bonnet theorem, we obtain
\begin{align*}
  0
  \leq\sum_{i=1}^3\mathcal Q(\xi_i)&=8\pi-\int_\Sigma
  \bigl(|\II|^2+\Ric_g(\nu,\nu)\bigr)\,\dd A_{g_\Sigma}\\
  &=8\pi-3|\Sigma|+\int_\Sigma K\,\dd A_{g_\Sigma}
  -\frac12\int_\Sigma\bigl(R_g+|\II^\circ|^2\bigr)\,\dd A_{g_\Sigma}\\
  &=-\frac12\int_\Sigma
  \bigl(R_g+|\II^\circ|^2\bigr)\,\dd A_{g_\Sigma}\leq0,
\end{align*}
where the last inequality follows from $R_g\geq0$.
Consequently, equality holds throughout, and hence
\[
  R_g=0,\qquad \II^\circ=0
  \quad\text{along }\Sigma.
\]
Moreover, since $\mathcal Q(\xi_i)\geq0$ for each $i$, we have
\[
  \mathcal Q(\xi_i)=0,
  \qquad i=1,2,3.
\]

The equality case in the stability inequality now determines $K$.
By the identity \eqref{app:gauss},
\[
  |\II|^2+\Ric_g(\nu,\nu)=3-K.
\]
Let $f\in C^\infty(\Sigma)$ satisfy
$\int_\Sigma f\,\dd A_{g_\Sigma}=0$.
For every $t\in\mathbb R$, the function $\xi_i+tf$ has zero
mean and hence
\[
  \mathcal Q(\xi_i+tf)\geq0.
\]
Since $\mathcal Q(\xi_i)=0$, the function
$t\mapsto\mathcal Q(\xi_i+tf)$ attains its minimum at $t=0$.
Differentiating at $t=0$ and integrating by parts yield
\begin{align*}
  0
  &=\frac12\left.\frac{\dd}{\dd t}
  \mathcal Q(\xi_i+tf)\right|_{t=0}\\
  &=\int_\Sigma
  \bigl(
  \langle\nabla_\Sigma\xi_i,\nabla_\Sigma f\rangle
  +(K-3)\xi_i f
  \bigr)\,\dd A_{g_\Sigma}\\
  &=\int_\Sigma
  f(-\Delta_\Sigma+K-3)\xi_i\,\dd A_{g_\Sigma}.
\end{align*}
As this holds for every smooth function $f$ of zero mean,
it follows that
\[
  (-\Delta_\Sigma+K-3)\xi_i=\lambda_i
\]
for some constant $\lambda_i\in\mathbb R$.

Since $g_\Sigma=e^u g_0$, the conformal transformation law
for the Laplacian in dimension two gives
\[
  \Delta_\Sigma\xi_i
  =e^{-u}\Delta\xi_i
  =-2e^{-u}\xi_i.
\]
It follows that
\[
  (2e^{-u}+K-3)\xi=\boldsymbol{\lambda},
\]
where $\boldsymbol{\lambda}=(\lambda_1,\lambda_2,\lambda_3)\in\mathbb R^3$
is a constant vector.
As $\boldsymbol{\lambda}$ is parallel to every position vector on $\sph$,
we must have $\boldsymbol{\lambda}=0$. Since $|\xi|=1$, we conclude that
\begin{align}\label{app:curvature}
  K=3-2e^{-u}.
\end{align}

On the other hand, the conformal transformation law for
the Gaussian curvature gives
\begin{align}\label{app:conformal}
  K=e^{-u}\left(1-\frac12\Delta u\right).
\end{align}
Combining \eqref{app:curvature} with \eqref{app:conformal}, we obtain
\[
  e^{-u}\left(1-\frac12\Delta u\right)
  =3-2e^{-u},
\]
which yields the mean field equation
\[
  -\Delta u=6(e^u-1).
\]
The two integral identities in \eqref{center} follow from
$|\Sigma|=4\pi$ and \eqref{app:hersch}. Since
$|\II|^2+\Ric_g(\nu,\nu)=3-K=2e^{-u}$ and
$\dd A_{g_\Sigma}=4\pi e^u\,\dd\omega_{g_0}$, conformal invariance
of the Dirichlet energy reduces \eqref{stable} to \eqref{constraint}.
\end{proof}

\subsection{The lower bound for stable solutions}
We give a direct proof of the lower bound in
Proposition~\ref{general-lower} under the additional assumption
\eqref{constraint}.

\begin{lemma}\label{lower}
Let $u$ be a smooth stable solution of \eqref{pde}.
Then $\min_{\sph}e^u>1/20$.
\end{lemma}

\begin{proof}
Set
\[
 w=u-\int_{\sph}u\,\dd\omega_{g_0},\qquad
 s=\int_{\sph}we^u\,\dd\omega_{g_0}.
\]
Then $\int_{\sph}w\,\dd\omega_{g_0}=0$ and, by
\eqref{center},
\begin{equation}\label{normalized}
 e^u=\frac{e^w}{\displaystyle\int_{\sph}e^w\,\dd\omega_{g_0}}.
\end{equation}

\medskip
\noindent\textbf{Step 1. We prove that
$\displaystyle\int_{\sph}e^w\,\dd\omega_{g_0}<88/25$.}
By \eqref{center} and the definition of $s$, we have
\[
 \int_{\sph}(w-s)e^u\,\dd\omega_{g_0}=0.
\]
Multiplying \eqref{pde} by $w$, integrating by parts and applying
the stability inequality \eqref{constraint} to $f=w-s$, we obtain
\begin{align*}
 6s=\int_{\sph}|\nabla w|^2\,\dd\omega_{g_0}
 \ge 2\int_{\sph}(w-s)^2\,\dd\omega_{g_0}
 =2\int_{\sph}w^2\,\dd\omega_{g_0}+2s^2.
\end{align*}
Consequently,
\[
 0\le s\le3,\qquad
 \int_{\sph}w^2\,\dd\omega_{g_0}\le s(3-s).
\]

We now use the following elementary inequality
\begin{equation}\label{scalar}
 (9-2\tau)e^\tau\le9+7\tau+4\tau^2
 \quad\text{for all }\tau\in\mathbb R.
\end{equation}
For $\tau\ge 9/2$ the inequality is immediate. For $\tau<9/2$, set
\[
 G(\tau)=\frac{(9+7\tau+4\tau^2)e^{-\tau}}{9-2\tau}.
\]
Since
\[
 G'(\tau)=\frac{\tau(2\tau-3)(4\tau-9)e^{-\tau}}{(9-2\tau)^2},
\]
the minimum is attained at either $0$ or $9/4$.
Now $G(0)=1$ and $G(9/4)=10e^{-9/4}>1$, since
$e^2<37/5$ and $e^{1/4}<4/3$. Indeed, the exponential series gives
\[
 e^2<\sum_{j=0}^4\frac{2^j}{j!}
       +\frac{2^5}{5!}\frac{1}{1-1/3}
     =\frac{37}{5},
 \qquad
 e^{1/4}<\sum_{j=0}^{\infty}4^{-j}=\frac43.
\]
This proves the inequality \eqref{scalar}, with equality only at $\tau=0$.
By \eqref{normalized}, we have
\[
 \int_{\sph}we^w\,\dd\omega_{g_0}
 =s\int_{\sph}e^w\,\dd\omega_{g_0}.
\]
Applying \eqref{scalar} pointwise with $\tau=w$ and integrating
over $\sph$, we obtain
\begin{align*}
 (9-2s)\int_{\sph}e^w\,\dd\omega_{g_0}
 =\int_{\sph}(9-2w)e^w\,\dd\omega_{g_0}
 \le 9+4\int_{\sph}w^2\,\dd\omega_{g_0}
 \le 9+4s(3-s).
\end{align*}
Since $9-2s\ge3$ and
\[
 88(9-2s)-25\{9+4s(3-s)\}
 =\frac{(50s-119)^2+14}{25}>0,
\]
we conclude that
\[
 \int_{\sph}e^w\,\dd\omega_{g_0}
 \le\frac{9+4s(3-s)}{9-2s}
 <\frac{88}{25}.
\]

\medskip
\noindent\textbf{Step 2. We prove that $\min_{\sph}e^u>1/20$.}
Fix $x\in\sph$ and set
\[
 t:=x\cdot y,\qquad y\in\sph.
\]
With respect to the normalized area measure $\dd\omega_{g_0}$,
the function $t$ is uniformly distributed on $[-1,1]$.
In particular, for every integrable function $F$ on $[-1,1]$,
we have
\[
 \int_{\sph}F(t)\,\dd\omega_{g_0}(y)
 =\frac12\int_{-1}^1F(r)\,\dd r.
\]

Recall that $v=e^{-u/2}$ and $L=\int_{\sph}\log v\,\dd\omega_{g_0}$.
Since $w=-2(\log v-L)$, the Green representation formula
\eqref{eq:green-log} gives
\[
 w(x)=6\int_{\sph}\big[-\log(1-t)+\log 2-1\big]
 e^{u(y)}\,\dd\omega_{g_0}(y).
\]
Moreover, by \eqref{center},
\[
 \int_{\sph}te^{u(y)}\,\dd\omega_{g_0}(y)
 =x\cdot\int_{\sph}ye^{u(y)}\,\dd\omega_{g_0}(y)=0.
\]
We may therefore subtract $t$ from the Green kernel without
changing the value of the integral. Using again \eqref{center}, we obtain
\begin{equation}\label{green}
 w(x)=6(\log 2-1)
 +6\int_{\sph}e^{u(y)}
 \big[-\log(1-t)-t\big]\,\dd\omega_{g_0}(y).
\end{equation}

For $-1\le t<1$, the function $r\mapsto(1-rt)^{-1}$ is convex
on $[0,1]$. Since the probability measure $2r\,\dd r$ on
$[0,1]$ has mean $2/3$, Jensen's inequality gives
\begin{align*}
 -\log(1-t)-t
 =t^2\int_0^1\frac{r}{1-rt}\,\dd r
 =\frac{t^2}{2}\int_0^1\frac{1}{1-rt}\,2r\,\dd r
 \ge\frac{t^2}{2(1-2t/3)}.
\end{align*}
Consequently, by \eqref{green} and \eqref{normalized},
\begin{align}\label{app:green-bound}
 w(x)\ge6(\log 2-1)
 +\frac{3}{\displaystyle\int_{\sph}e^w\,\dd\omega_{g_0}}
 \int_{\sph}\frac{e^w t^2}{1-2t/3}\,\dd\omega_{g_0}.
\end{align}

On the other hand, we have
\[
 \int_{\sph}\log t^2\,\dd\omega_{g_0}
 =\frac12\int_{-1}^1\log r^2\,\dd r
 =-2.
\]
By the concavity of the logarithm and the fact that
$\int_{\sph}t\,\dd\omega_{g_0}=0$, we also have
\[
 \int_{\sph}\log(1-2t/3)\,\dd\omega_{g_0}
 \le\log\left(\int_{\sph}(1-2t/3)\,\dd\omega_{g_0}\right)
 =0.
\]
Since $w$ has zero mean, another application of Jensen's
inequality yields
\begin{align*}
 \int_{\sph}\frac{e^w t^2}{1-2t/3}\,\dd\omega_{g_0}
 &\ge\exp\left(\int_{\sph}
 \big[w+\log t^2-\log(1-2t/3)\big]
 \,\dd\omega_{g_0}\right)\\
 &\ge e^{-2}.
\end{align*}
Substituting this estimate and the bound from Step~1 into \eqref{app:green-bound}, we obtain
\begin{align*}
 w(x)
 \ge6(\log 2-1)
 +\frac{3e^{-2}}{\displaystyle\int_{\sph}e^w\,\dd\omega_{g_0}}>6(\log 2-1)+\frac{75}{88e^2}.
\end{align*}

Finally, since $e^2<37/5$, we have
\[
 \frac{75}{88e^2}>\frac{23}{200}.
\]
Using \eqref{normalized}, Step~1 and the elementary inequality
$e^\tau\ge1+\tau$, we conclude that
\begin{align*}
 e^{u(x)}
 &=\frac{e^{w(x)}}{\displaystyle\int_{\sph}e^w\,\dd\omega_{g_0}}
 >\frac{25}{88}\,64e^{-6}
 \exp\left(\frac{75}{88e^2}\right)\\
 &>\frac{200}{11}\left(\frac5{37}\right)^3
 \left(1+\frac{23}{200}\right)=\frac{27875}{557183}
 =\frac1{20}+\frac{317}{11143660}
 >\frac1{20}.
\end{align*}
Since $x\in\sph$ is arbitrary, this proves the lemma.
\end{proof}

\subsection{Rigidity of the sphere and the enclosed region}

\begin{proof}[Proof of Corollary~\ref{geom}]
Replacing $g$ by $\frac{4\pi}{|\Sigma|}g$,
we may assume that $|\Sigma|=4\pi$. This rescaling preserves
stability, the vanishing of the Hawking mass and the signs of
the scalar and mean curvatures. For simplicity, we continue
to denote the rescaled metric by $g$.

By Lemma~\ref{reduction}, we have
\[
 R_g=0,\qquad \II^\circ=0
 \quad\text{along }\Sigma.
\]
Moreover, in suitable conformal coordinates,
$g_\Sigma=e^u g_0$, where $u$ is a smooth stable solution of \eqref{pde}.
We can now apply Theorem~\ref{analytic}. In the stable case,
its conclusion also follows directly from Lemma~\ref{lower} and
the estimates in Sections~\ref{estimate} and~\ref{divergence}.
Indeed, $\min_{\sph}e^u>1/20$ gives $\max_{\sph}\Phi<32$ by
Lemma~\ref{positive}, so Proposition~\ref{key} implies that $u$
is constant. By \eqref{pde}, $u\equiv0$ and hence $g_\Sigma=g_0$.
Thus $\Sigma$ is totally umbilic and isometric
to the unit round sphere. In the original metric, the radius is $\sqrt{|\Sigma|/(4\pi)}$.
\end{proof}

\begin{proof}[Proof of Corollary~\ref{ball}]
Rescaling as above, we may assume that $|\Sigma|=4\pi$.
By Corollary~\ref{geom}, $\Sigma$ is totally umbilic
and isometric to the unit round sphere. In particular, $K\equiv1$.
Since $m_H(\Sigma)=0$ and $H$ is a positive constant, we have $H=2$.

Let $H_{\mathbb R^3}$ denote the mean curvature of the standard isometric
embedding of $(\Sigma,g_\Sigma)$ into $\mathbb R^3$ with respect
to the outward unit normal. Since the image is the unit round
sphere, we have $H_{\mathbb R^3}=2$. Consequently,
\[
 \int_\Sigma H\,\dd A_{g_\Sigma}
 =2|\Sigma|=8\pi
 =\int_\Sigma H_{\mathbb R^3}\,\dd A_{g_\Sigma}.
\]

We first show that $\Omega$ is orientable. Suppose, to the
contrary, that $\Omega$ is nonorientable. Consider its connected
orientation double cover
\[
 \varpi:\widetilde\Omega\longrightarrow\Omega
\]
equipped with the pullback metric $\widetilde g=\varpi^*g$.
Since $\Sigma$ is simply connected, the restriction of $\varpi$
to the boundary is a trivial double cover. In particular,
\[
 \partial\widetilde\Omega
 =\widetilde\Sigma_1\sqcup\widetilde\Sigma_2,
\]
where each $\widetilde\Sigma_i$ is mapped isometrically onto
$\Sigma$ by $\varpi$. Since $\varpi$ is a local isometry, the
lifted metric satisfies $R_{\widetilde g}\ge0$, and each
boundary component has Gaussian curvature $1$ and outward
mean curvature $2$. Hence equality holds in the boundary
inequality of Shi and Tam \cite[Theorem~1]{st} on each
boundary component. By the equality case of their theorem,
$\partial\widetilde\Omega$ must be connected, which is a
contradiction. Therefore $\Omega$ is orientable.

Applying the same theorem \cite[Theorem~1]{st} to $(\Omega,g)$, we conclude that
it is isometric to the closure of a bounded smooth domain
$E\subset\mathbb R^3$. It remains to show that $E$ is a
Euclidean ball.

Under this isometry, identify $\Sigma$ with $\partial E$.
Let $X:\Sigma\to\mathbb R^3$ be the position vector,
$\nu$ the outward unit normal to $\partial E$, and $\nabla^{\mathbb R^3}$
the Euclidean connection. Since $\Sigma$ is totally umbilic
and $H=2$, its second fundamental form with
respect to $\nu$ satisfies
\[
 \II=\frac12Hg_\Sigma=g_\Sigma.
\]
Thus, for any tangent vectors $V,W\in T\Sigma$, we have
\[
 \langle \nabla^{\mathbb R^3}_V\nu,W\rangle
 =\II(V,W)
 =g_\Sigma(V,W)
 =\langle V,W\rangle.
\]
On the other hand, since $|\nu|=1$, we have
\[
 \langle \nabla^{\mathbb R^3}_V\nu,\nu\rangle
 =\frac12V\langle\nu,\nu\rangle=0.
\]
It follows that $\nabla^{\mathbb R^3}_V\nu$ is tangent to $\Sigma$ and hence
\[
 \nabla^{\mathbb R^3}_V\nu=V=\nabla^{\mathbb R^3}_VX
\]
for every $V\in T\Sigma$. Consequently,
\[
 \nabla^{\mathbb R^3}_V(X-\nu)=0
 \qquad\text{for all }V\in T\Sigma.
\]
Since $\Sigma$ is connected, there exists a constant vector
$x_0\in\mathbb R^3$ such that
\[
 X-\nu=x_0.
\]
Taking the Euclidean norm, we obtain
\[
 |X-x_0|=|\nu|=1.
\]
Therefore $\partial E\subseteq\partial B_1(x_0)$.
Since $\partial E$ is a compact embedded surface of the same
dimension as $\partial B_1(x_0)$, its image is both open and
closed in $\partial B_1(x_0)$. The connectedness of
$\partial B_1(x_0)$ then implies that
\[
 \partial E=\partial B_1(x_0).
\]
By the Jordan--Brouwer separation theorem, $E$ must be the
bounded component of $\mathbb R^3\setminus\partial B_1(x_0)$.
Hence $E=B_1(x_0)$, and $(\Omega,g)$ is isometric to the closed
Euclidean unit ball.

Finally, going back to the original metric, we conclude that
$\Omega$ is isometric to the closed Euclidean ball of radius
$\sqrt{|\Sigma|/(4\pi)}$.
\end{proof}

\begin{remark}
The assumption $H>0$ in Corollary~\ref{ball} cannot be omitted. Remove an open metric
ball of radius $r$ less than the injectivity radius from a flat
three-torus. The remaining region has a round boundary with
$H=-2/r$ and $m_H=0$. Stability follows since $2/r^2$
is the first positive eigenvalue of $-\Delta_\Sigma$.
The region has nontrivial fundamental group.
\end{remark}

\section*{Acknowledgments}
Z. Chen is supported by National Key R\&D Program of China (No. 2023YFA1010002) and
NSFC (No. 12222109). C. Gui is supported by the Key Program of the National
Natural Science Foundation of China (Grant No. 12531010), research grants from the
University of Macau
(Grant Nos. CPG2024-00016-FST, CPG2025-00032-FST, SRG2023-00011-FST, and
MYRGGRG2023-00139-FST-UMDF), the UMDF Professorial Fellowship of Mathematics, and
the
Science and Technology Development Fund of the Macao SAR (Grant Nos. 0003/2023/RIA1
and 0024/2023/RIB1). A.~Moradifam is partially supported by NSF grant DMS-1953620.
S. Zhang is supported by the Postdoctoral Fellowship Program and China Postdoctoral
Science Foundation under Grant Numbers BX20250062 and 2026M793381.

\section*{AI use declaration}
We first observed that the stability inequality yields the sharper lower bound $e^u\geq 1/20$ (see Appendix~\ref{geometry}). For several months, we interacted with ChatGPT to explore possible proof strategies. Recently, we suggested that ChatGPT 6.2 try tensor methods, which particularly helped us construct the function $F$ in the proof of Theorem~\ref{tensor}. After we completed the first draft and verified its correctness, ChatGPT 6.3 Astra quite surprisingly suggested during our discussions that the stability assumption could be removed altogether. We also used LLM to improve the language and presentation. The authors assume full responsibility for the mathematical validity, accuracy, and integrity of the proofs presented in the manuscript.


\begin{thebibliography}{10}

\setlength{\itemsep}{2pt}

\bibitem{bartnik}
R.~Bartnik, \emph{Mass and 3-metrics of non-negative scalar curvature},
in \emph{Proceedings of the International Congress of Mathematicians}
(Beijing, 2002), Vol.~II, Higher Education Press, Beijing, 2002,
231--240. \arxiv{math/0304259}.

\bibitem{ChangYang1987}
S.-Y.~A.~Chang and P.~C.~Yang,
\emph{Prescribing Gaussian curvature on $\sph$},
Acta Math. \textbf{159} (1987), 215--259.
\doi{10.1007/BF02392560}.

\bibitem{ChangYang1988}
S.-Y.~A.~Chang and P.~C.~Yang,
\emph{Conformal deformation of metrics on $\sph$},
J. Differential Geom. \textbf{27} (1988), no.~2, 259--296.
\doi{10.4310/jdg/1214441783}.

\bibitem{ChenZhang}
X.~Chen and S.~Zhang,
\emph{Constrained Moser--Trudinger--Onofri inequality and a uniqueness
criterion for the mean field equation},
Calc. Var. Partial Differential Equations \textbf{64} (2025), no.~9,
Art.~296. \doi{10.1007/s00526-025-03095-2}.


\bibitem{cy}
D.~Christodoulou and S.-T.~Yau,
\emph{Some remarks on the quasi-local mass},
in \emph{Mathematics and General Relativity} (Santa Cruz, CA, 1986),
Contemp. Math. \textbf{71}, Amer. Math. Soc., Providence, RI, 1988,
9--14. \doi{10.1090/conm/071/954405}.

\bibitem{DEJ2015}
J.~Dolbeault, M.~J.~Esteban and G.~Jankowiak,
\emph{The Moser--Trudinger--Onofri inequality},
Chin. Ann. Math. Ser. B \textbf{36} (2015), no.~5, 777--802.
\doi{10.1007/s11401-015-0976-7}.

\bibitem{dej}
J.~Dolbeault, M.~J.~Esteban and G.~Jankowiak,
\emph{Onofri inequalities and rigidity results},
Discrete Contin. Dyn. Syst. \textbf{37} (2017), no.~6, 3059--3078.
\doi{10.3934/dcds.2017131}.

\bibitem{DET}
J.~Dolbeault, M.~J.~Esteban and G.~Tarantello,
\emph{Multiplicity results for the assigned Gauss curvature problem
in $\mathbb R^2$},
Nonlinear Anal. \textbf{70} (2009), no.~8, 2870--2881.
\doi{10.1016/j.na.2008.12.040}.

\bibitem{GhoussoubLin}
N.~Ghoussoub and C.-S.~Lin,
\emph{On the best constant in the Moser--Onofri--Aubin inequality},
Comm. Math. Phys. \textbf{298} (2010), no.~3, 869--878.
\doi{10.1007/s00220-010-1079-7}.

\bibitem{ghmw}
C.~Gui, F.~Hang, A.~Moradifam and X.~Wang,
\emph{Remarks on a mean field equation on $\sph$},
J. Math. Study \textbf{54} (2021), no.~1, 81--88.
\doi{10.4208/jms.v54n1.21.04}.

\bibitem{GuiMoradifam}
C.~Gui and A.~Moradifam,
\emph{The sphere covering inequality and its applications},
Invent. Math. \textbf{214} (2018), no.~3, 1169--1204.
\doi{10.1007/s00222-018-0820-2}.

\bibitem{gm}
C.~Gui and A.~Moradifam,
\emph{Symmetry and rigidity results for the mean field equation and
Hawking mass on $\sph$}, preprint (2026).
\arxiv{2605.15448v2}.

\bibitem{GuiWei}
C.~Gui and J.~Wei,
\emph{On a sharp Moser--Aubin--Onofri inequality for functions
on $\sph$ with symmetry},
Pacific J. Math. \textbf{194} (2000), no.~2, 349--358.
\doi{10.2140/pjm.2000.194.349}.

\bibitem{hersch}
J.~Hersch, \emph{Quatre propri\'et\'es isop\'erim\'etriques de
membranes sph\'eriques homog\`enes},
C. R. Acad. Sci. Paris S\'er. A-B \textbf{270} (1970), A1645--A1648.

\bibitem{JerisonLee1988}
D.~Jerison and J.~M.~Lee,
\emph{Extremals for the Sobolev inequality on the Heisenberg group
and the CR Yamabe problem},
J. Amer. Math. Soc. \textbf{1} (1988), no.~1, 1--13.
\doi{10.1090/S0894-0347-1988-0924699-9}.

\bibitem{KazdanWarner1974}
J.~L.~Kazdan and F.~W.~Warner,
\emph{Curvature functions for compact $2$-manifolds},
Ann. of Math. (2) \textbf{99} (1974), 14--47.

\bibitem{LinDegree}
C.-S.~Lin, \emph{Topological degree for mean field equations on $\sph$},
Duke Math. J. \textbf{104} (2000), no.~3, 501--536.
\doi{10.1215/S0012-7094-00-10437-1}.

\bibitem{LinOnsager}
C.-S.~Lin, \emph{Uniqueness of solutions to the mean field equations
for the spherical Onsager vortex},
Arch. Ration. Mech. Anal. \textbf{153} (2000), no.~2, 153--176.
\doi{10.1007/s002050000085}.

\bibitem{LinWeiYe2012}
C.-S.~Lin, J.~Wei and D.~Ye,
\emph{Classification and nondegeneracy of $SU(n+1)$ Toda system
with singular sources},
Invent. Math. \textbf{190} (2012), no.~1, 169--207.
\doi{10.1007/s00222-012-0378-3}.

\bibitem{MaOuWu2024}
X.-N.~Ma, Q.~Ou and T.~Wu,
\emph{Jerison--Lee identities and semi-linear subelliptic equations
on CR manifolds}, preprint (2024).
\arxiv{2311.16428v2}.

\bibitem{MaWu2024}
X.-N.~Ma and T.~Wu,
\emph{The application of the invariant tensor technique in the
classification of solutions to semilinear elliptic and sub-elliptic
partial differential equations},
Sci. Sin. Math. \textbf{54} (2024), no.~10, 1627--1648 (in Chinese).
\doi{10.1360/SSM-2024-0071}.

\bibitem{Obata1971}
M.~Obata, \emph{The conjectures on conformal transformations of
Riemannian manifolds},
J. Differential Geom. \textbf{6} (1971), no.~2, 247--258.
\doi{10.4310/jdg/1214430407}.

\bibitem{OsgoodStowe1992}
B.~Osgood and D.~Stowe,
\emph{The Schwarzian derivative and conformal mapping of Riemannian
manifolds},
Duke Math. J. \textbf{67} (1992), no.~1, 57--99.
\doi{10.1215/S0012-7094-92-06704-4}.

\bibitem{PSU2023}
G.~P.~Paternain, M.~Salo and G.~Uhlmann,
\emph{Geometric Inverse Problems: With Emphasis on Two Dimensions},
Cambridge Stud. Adv. Math. \textbf{204}, Cambridge University Press,
Cambridge, 2023. \doi{10.1017/9781009039901}.

\bibitem{pd}
A.~Pe\~nuela Diaz, \emph{Curvature inequalities and rigidity for
constant mean curvature and spacetime constant mean curvature surfaces},
preprint (2026). \arxiv{2603.16707v4}.

\bibitem{sstw}
Y.~Shi, J.~Sun, G.~Tian and D.~Wei,
\emph{Uniqueness of the mean field equation and rigidity of Hawking mass},
Calc. Var. Partial Differential Equations \textbf{58} (2019), no.~2,
Paper No.~41, 16~pp. \doi{10.1007/s00526-019-1496-1}.

\bibitem{st}
Y.~Shi and L.-F.~Tam, \emph{Positive mass theorem and the boundary
behaviors of compact manifolds with nonnegative scalar curvature},
J. Differential Geom. \textbf{62} (2002), no.~1, 79--125.
\doi{10.4310/jdg/1090425530}.

\bibitem{sun}
J.~Sun, \emph{Rigidity of Hawking mass for surfaces in three manifolds},
Pacific J. Math. \textbf{292} (2018), no.~2, 479--504.
\doi{10.2140/pjm.2018.292.479}.

\bibitem{Wang2022}
X.~Wang, \emph{Uniqueness results on a geometric PDE in Riemannian
and CR geometry revisited},
Math. Z. \textbf{301} (2022), no.~2, 1299--1314.
\doi{10.1007/s00209-021-02963-9}.

\end{thebibliography}
\end{document}